\documentclass[11pt]{amsart}
\usepackage[margin=1.11in]{geometry}
\usepackage{txfonts}
\usepackage{amscd,amssymb,amsmath,amsxtra}
\usepackage[foot]{amsaddr}
\usepackage[colorlinks,plainpages,pagebackref,urlcolor=blue]{hyperref}
\usepackage{url}
\usepackage{array}
\usepackage{enumitem}
\usepackage{tikz}
\usetikzlibrary{cd}
\usepackage{longtable}
\usepackage{caption} 
\newtheorem{theorem}{Theorem}[section]
\newtheorem{lemma}[theorem]{Lemma}
\newtheorem{corollary}[theorem]{Corollary}
\newtheorem{proposition}[theorem]{Proposition}

\newtheorem{thmabc}{Theorem}

\theoremstyle{definition}
\newtheorem{definition}[theorem]{Definition}
\newtheorem{example}[theorem]{Example}
\newtheorem{remark}[theorem]{Remark}

\newtheorem{construction}[theorem]{Construction}

\DeclareMathOperator{\rank}{rank}

\DeclareMathOperator{\spn}{span}

\DeclareMathOperator{\tor}{Tor}

\DeclareMathOperator{\im}{im}

\DeclareMathOperator{\wt}{wt}

\DeclareMathOperator{\supp}{supp}

\DeclareMathOperator{\Span}{Span}
\DeclareMathOperator{\Dec}{Dec}
\DeclareMathOperator{\ev}{ev}

\newcommand{\ii}{\textrm{i}}

\newcommand{\mc}[1]{\mathcal{#1}}

\newcommand{\mcg}{\mathcal{G}}

\DeclareMathSymbol{\Gamma}{\mathalpha}{operators}{0}
\newcommand{\G}{\Gamma}

\newcommand{\N}{\mathbb{N}}
\newcommand{\Z}{\mathbb{Z}}
\newcommand{\Q}{\mathbb{Q}}
\newcommand{\R}{\mathbb{R}}
\newcommand{\C}{\mathbb{C}}

\newcommand{\F}{\mathbb{F}}

\newcommand{\T}{\mathsf{T}}

\renewcommand{\k}{\Bbbk}
\newcommand{\A}{\mathcal{A}}

\newcommand{\mcc}{\mathcal{C}}

\newcommand{\mm}{\mathfrak{m}}

\newcommand{\bwedge}{\Lambda}
\newcommand{\bbX}{\mathbf{X}}

\newcommand{\bY}{\mathbf{Y}}

\newcommand{\mf}[1]{\mathfrak{#1}}

\newcommand{\ov}[1]{\overline{#1}}

\newcommand{\mcm}{\mc{M}}

\newcommand{\mck}{\mc{K}}

\newcommand{\wdt}[1]{\widetilde{#1}}

\newcommand{\la}{\langle}
\newcommand{\ra}{\rangle}

\newcommand{\bx}{\mathbf{x}}

\newcommand{\bs}{\mathbf{s}}

\newcommand{\z}{\zeta}

\newcommand{\ot}{\otimes}
\newcommand{\mcn}{\mathcal{N}}

\DeclareMathAlphabet{\pazocal}{OMS}{zplm}{m}{n}

\newcommand{\inj}{\hookrightarrow}

\renewcommand{\arraystretch}{1.5}

\makeatletter
\newsavebox{\@brx}
\newcommand{\llangle}[1][]{\savebox{\@brx}{\(\m@th{#1\langle}\)}%
  \mathopen{\copy\@brx\kern-0.5\wd\@brx\usebox{\@brx}}}
\newcommand{\rrangle}[1][]{\savebox{\@brx}{\(\m@th{#1\rangle}\)}%
  \mathclose{\copy\@brx\kern-0.5\wd\@brx\usebox{\@brx}}}
\makeatother

\newcommand{\arxiv}[1]
{\texttt{\href{http://arxiv.org/abs/#1}{arXiv:#1}}}
\newcommand{\arxi}[1]
{\texttt{\href{http://arxiv.org/abs/#1}{arxiv:}}
\texttt{\href{http://arxiv.org/abs/#1}{#1}}}

\numberwithin{table}{section}
\numberwithin{equation}{section}
\newcommand{\abs}[1]{\left| #1 \right|}

\def\norms#1#2{\left\| #1 \right\|_{\lower 1ex\hbox{$\scriptstyle #2 $}}}

\makeatletter
\def\namedlabel#1#2{\begingroup
    #2%
    \def\@currentlabel{#2}%
    \phantomsection\label{#1}.\endgroup
}
\makeatother
\makeatletter
\def\@tocline#1#2#3#4#5#6#7{\relax
  \ifnum #1>\c@tocdepth 
  \else
    \par \addpenalty\@secpenalty\addvspace{#2}%
    \begingroup \hyphenpenalty\@M
    \@ifempty{#4}{%
      \@tempdima\csname r@tocindent\number#1\endcsname\relax
    }{%
      \@tempdima#4\relax
    }%
    \parindent\z@ \leftskip#3\relax \advance\leftskip\@tempdima\relax
    \rightskip\@pnumwidth plus4em \parfillskip-\@pnumwidth
    #5\leavevmode\hskip-\@tempdima
      \ifcase #1
       \or\or \hskip 1em \or \hskip 2em \else \hskip 3em \fi%
      #6\nobreak\relax
    \dotfill\hbox to\@pnumwidth{\@tocpagenum{#7}}\par
    \nobreak
    \endgroup
  \fi}
\makeatother

\definecolor{dkgreen}{RGB}{0,100,0}
\definecolor{dkbrown}{RGB}{139,69,19}

\begin{document}
\renewcommand{\arraystretch}{1}

\date{December 28, 2026}
    
\title{Hirsch extensions, Massey products, and $1$-formality}

\author[R.~D.~Porter]{Richard~D.~Porter$^1$}
\author[A.~I.~Suciu]{Alexander~I.~Suciu$^{1}$}
\address{$^1$Department of Mathematics,
Northeastern University,
Boston, MA 02115, USA}
\email{\href{mailto:r.porter@northeastern.edu}{r.porter@northeastern.edu}}
\email{\href{mailto:a.suciu@northeastern.edu}{a.suciu@northeastern.edu}}

\subjclass[2020]{Primary
55P62, 
55S30. 
Secondary
13F20, 
16E30, 
16E45, 
55S05, 
55S35. 
}

\keywords{Differential graded algebras, binomial $\cup_1$-dgas, Hirsch extensions, 
$1$-minimal models, $1$-formality, Massey products, generalized Massey products, 
model Massey products, differential torsion products, semifree resolutions}

\begin{abstract}
It is well known that Massey products in a differential graded algebra are 
obstructions to formality and that further cohomology operations are 
needed in order for the vanishing of those cohomology operations to 
imply that the algebra is formal or $1$-formal.
We work in two settings: commutative differential graded algebras over a
field of characteristic zero, and binomial cup-one differential graded
algebras over $\Z$ or $\F_p$, with $p$ a prime; the zeroth cohomology is
assumed to be the ground ring.  We define a generalization of Massey products, called
generalized Massey products, and show that the cohomology classes used to
construct the $1$-minimal model of such an algebra with finitely generated
first cohomology are values of generalized Massey products in the stages of
the model.  The defining systems are read off semifree resolutions of the
ground ring, which also show that the differential torsion products of
Gugenheim and May of the stages vanish in positive degrees; for towers of
Hirsch extensions generated in degree one this holds over an arbitrary
commutative ring.  The generalized Massey products include a restricted
class, called model Massey products, which are obstructions to
$q$-formality.  We show that a commutative differential graded algebra over
a field of characteristic zero, or a binomial cup-one $\F_p$-dga, with
finitely generated first cohomology, is $1$-formal (in the binomial case, as
a dga) if and only if all model Massey products that are defined in it,
with Massey cocycles of degree $2$, carried by colimits of Hirsch extensions
generated in degree one, contain zero.  Thus generalized Massey products and
model Massey products provide the further cohomology operations that construct
$1$-minimal models and determine $1$-formality in the settings described above.
\end{abstract}

\maketitle

\setcounter{tocdepth}{1}
\tableofcontents

\section{Introduction}
\label{sect:intro}

\subsection{Background}
\label{intro:background}

Algebraic models have been used throughout algebraic topology to capture
geometric properties of spaces.  This paper is about one such model, the
$1$-minimal model, and about a generalization of Massey products adapted
to it.

Massey triple products were introduced by Uehara and
Massey~\cite{Massey}, who used them to prove the Jacobi identity for
Whitehead products in the homotopy groups of a space.  
Dwyer~\cite{Dwyer-1975} used Massey products to decide
when a homomorphism of groups induces isomorphisms on the 
quotients by the terms of the lower central series.  Porter~\cite{Porter} and
Turaev~\cite{Turaev} showed that the Massey products in the complement
of a link are computed by the Magnus expansions of its longitudes, and
that they determine Milnor's $\overline{\mu}$-invariants of the link;
Fenn and Sjerve~\cite{Fenn-Sjerve-1987} related the Massey products 
of presentation $2$-complexes to the lower central series of free groups.  For
applications to the Adams spectral sequence, stable homotopy groups of
spheres, and Galois cohomology of number fields, see the references
in~\cite{Flynn}.

For cdgas over the rationals, the $1$-minimal model of Sullivan's
algebra of polynomial forms on a space $X$~\cite{Sullivan} determines the
Malcev Lie algebra of $\pi_1(X)$ \cite{Felix-I, Felix-II, Suciu-Wang-2019}.
For the binomial cup-one $R$-dgas of \cite{Porter-Suciu-agt} with $R=\Z$ or $\F_p$, 
$p$ a prime, the pronilpotent group associated to the $1$-minimal model of $C^\ast(X;R)$
is the Bousfield--Kan $\F_p$-completion of $\pi_1(X)$ when $R=\F_p$, and
the pro-torsion-free-nilpotent completion of $\pi_1(X)$ when $R=\Z$,
provided $H^1(X;R)$ is finitely generated~\cite{Porter-Suciu-2026}.  If a
cdga is $1$-formal, its $1$-minimal model is determined by its cohomology 
in degrees at most~$2$.  A Massey product of degree-one classes that does
not contain zero obstructs $1$-formality, and the model Massey products of
Section~\ref{sect:formality} detect $1$-formality (Theorems~\ref{thm:D}
and~\ref{thm:E}, the latter stage by stage over~$\Z$).

We mention some related work.  Halperin and
Stasheff~\cite{Halperin-Stasheff} developed an obstruction theory for
formality; over $\F_p$, formality is studied by obstruction theory in
\cite{El-H} and, for $E_2$-algebras, in \cite{Horel-ahl25}, and
Salvatore~\cite{Salvatore} showed that the configuration spaces of four or more
points in the plane are not formal in characteristic~$2$.  Ekedahl~\cite{Ekedahl-2002} 
and Horel~\cite{Horel-crelle24} gave algebraic models of integral homotopy types
in terms of numerical maps and binomial rings.  Gadish~\cite{Gadish} derived
invariants of words in groups from the bar construction on cochains.
Rybnikov~\cite{Rybnikov} showed that the fundamental group of the complement
of a complex arrangement is not determined by the intersection lattice, and
Artal Bartolo, Guerville-Ball\'{e}, and Viu-Sos~\cite{Artal-Guerville-ViuSos}
showed that neither is the torsion in its lower central series quotients.

In the next subsection we describe the two settings of this paper, cdgas over
a field of characteristic zero and the noncommutative binomial cup-one
$R$-dgas, and formulate the two questions that our results on $1$-minimal
models and $1$-formality answer.

\subsection{Settings and questions}
\label{intro:settings}

Throughout, $A$ denotes an object of one of the following two settings,
referred to collectively as $\mcc$:
\begin{enumerate}[label=\textup{($\mcc_{\arabic*}$)}, ref=$\mcc_{\arabic*}$, itemsep=2pt]
\item \label{i}
cdgas over a field of characteristic zero, or
\item \label{ii}
binomial cup-one $R$-dgas \textup{(}binomial $\cup_1$-dgas in the terminology
of \cite{Porter-Suciu-agt}\textup{)} with $R=\Z$ or $\F_p$, $p$ a prime.
\end{enumerate}
When $H^0(A)$ is the ground ring, the $1$-minimal model of $A$ is built as a
tower of Hirsch extensions $\mcm_1\subseteq\mcm_2\subseteq\cdots$ equipped
with structural morphisms $\rho_n\colon\mcm_n\to A$.  The morphism
$H^1(\rho_n)$ is an isomorphism at every stage, and the passage from one stage
to the next is determined by the submodule $\ker H^{2}(\rho_n)\subseteq
H^{2}(\mcm_n)$ of classes that die in $A$ (Remark~\ref{rem:q-tower}).  In
setting~\ref{ii} the $1$-minimal model is constructed in
\cite{Porter-Suciu-agt}; the lifting property~\ref{L} on which our arguments rest
is proved in \S\ref{subsec:settings}, following that paper.  The $q$-minimal
models with $q\ge2$ of cdgas over a field of characteristic zero with
$H^1(A)=0$ are treated in the companion paper \cite{Porter-Suciu-sc}, with
the results and definitions of \S\S\ref{sec:uMp}--\ref{sect:formality} as
the starting point.

We ask the following two questions.
\begin{enumerate}[label=\textup{($Q{\arabic*}$)}, ref=$Q{\arabic*}$, itemsep=2pt]
\item \label{q1}
Are the Hirsch extensions that build the $1$-minimal model given by the
generalized Massey products of Definition~\ref{def:gMp}?
\item \label{q2}
Do the model Massey products of Definition~\ref{def:model-mp}, a restricted
class of generalized Massey products that obstruct $1$-formality
(Lemma~\ref{lem:obs-q} in setting~\ref{i}, and Theorem~\ref{thm:E}\ref{E:1}
in setting~\ref{ii}), detect it?
\end{enumerate}
Question~\eqref{q1} has a positive answer in both settings
(Theorem~\ref{thm:B}).  So does question~\eqref{q2}, with a qualification
over $\Z$: a cdga $A$ over a field of characteristic zero, or a binomial
cup-one $\F_p$-dga $A$, with $H^0(A)$ the ground ring and $H^1(A)$ finitely
generated, is $1$-formal if and only if every model Massey product that is
defined in it, is carried by a colimit of Hirsch extensions generated in
degree one, and has Massey cocycles of degree $2$, contains zero
(Theorems~\ref{thm:D} and~\ref{thm:E}, the latter with $1$-formality as in
Definition~\ref{def:1formal-ii}; over $\Z$, Theorem~\ref{thm:E} holds stage
by stage).

Each stage carries matric Massey products in the sense of May
\cite{May-1969}.  A matric defining system $s$ in $\mcm_n$
(Definition~\ref{def:matricMp}) has a Massey cocycle $mc(s)$, and the classes
of the Massey cocycles of degree $2$ of the defining systems of a fixed
length $m$ form an $R$-submodule $\mc{S}^{2}_m(\mcm_n)$ of $H^{2}(\mcm_n)$
(Lemma~\ref{lem:massey-submodule}).  Forgetting its block structure turns a
matric defining system with $p_0=p_m=1$ into a defining system of a usual
Massey product, with the same Massey cocycle and greater length
(Remark~\ref{rem:scalar-refinement}); so the matrices matter for the length
of the systems and for the model defining systems below, but not for which
classes are Massey cocycle classes.

Question~\eqref{q1} rests on whether these classes exhaust the cohomology,
\begin{equation}
\label{eq:intro-span}
\mc{S}^{2}_m(\mcm_n)=H^{2}(\mcm_n) ,
\end{equation}
a condition we call $\Span^1_m(\mcm_n)$.  Its interest is that it converts
into a realization statement: if \eqref{eq:intro-span} holds, then every
class, and hence every basis of every submodule of $H^{2}(\mcm_n)$, consists
of Massey cocycle classes, so that the Hirsch extension giving the $(n+1)$st
stage is prescribed by a generalized Massey product in $\mcm_n$, which is
built from a finite family of matric defining systems in $\mcm_n$
(\S\ref{subsec:realization}).

For question~\eqref{q2} the defining systems must be model defining systems,
and only the classes that die in $A$ have to be realized
(Definition~\ref{def:span} and Remark~\ref{rem:model-span-bound}).

The defining systems are read off resolutions of the ground ring.  For a
degree-one Hirsch tower $\mcm$, let $X\to R$ be a semifree resolution over
$\mcm$ generated in degree zero, so that the coefficients of its differential
lie in $\mcm^1$, and let $\omega$ be a cocycle of degree $2$.  A solution
$\xi$ of $D\xi=1\ot\omega$ in $X$, together with the coefficients of $D$,
satisfies a system of equations that, once the basis of $X$ is grouped
suitably, are exactly the equations of a matric defining system whose Massey
cocycle is cohomologous to $\omega$.  In setting~\ref{ii}, where $\mcm$ is a
tensor algebra, the same equations are read off the expansions, by leftmost
tensor factor, of the differential and of the cocycle.  In both cases the
constructions also show that the differential torsion products
$\tor^{\mcm,j}(R,R)$ of Gugenheim and May \cite{Gugenheim-May} vanish 
for $j>0$.

That matric defining systems can be read off resolutions goes back to
\cite[\S5]{Gugenheim-May}.  Under a countability hypothesis, Gugenheim and May
show that the kernel of the map $H^{q+1}(\mcm)\to\tor^{\mcm,q}(R,R)$ induced by
the bar construction consists of the classes that are decomposable as matric
Massey products, in a sense that allows the interior entries of a defining
system to have degree zero \cite[Cor.~5.13]{Gugenheim-May}.  The resolutions
used here give defining systems all of whose entries have degree one and, in
the presence of weights, control their length.  In \cite{Porter-Suciu-sc} the
vanishing is placed in a criterion valid for all $q$, for defining systems
whose nonzero entries have positive degree: Massey cocycle classes of degree
$q+1$ lie in this kernel, and conversely in the cases treated here and for
simply connected cdgas.

\subsection{\texorpdfstring{$1$}{1}-minimal models and generalized Massey products}
\label{intro:resultsq1}

This subsection describes the results that answer question~\eqref{q1}.  In
both settings, the cohomology classes of degree~$2$ that determine the Hirsch
extension from one stage of a $1$-minimal model to the next are values of
generalized Massey products in that stage.

\begin{thmabc}
\label{thm:B}
Let $\mcm$ be either a degree-one Hirsch tower over an arbitrary commutative
ring $R$, possibly transfinite, or a colimit of Hirsch extensions in
setting~\ref{ii} with $R=\Z$ or $R=\F_p$.  Then
$\tor^{\mcm,j}(R,R)=0$ for all $j>0$, and every class in $H^2(\mcm)$ 
is the Massey cocycle class of a single matric
defining system in $\mcm$, of some finite length, with constant degree
functions and all entries of degree one.  In particular, for every object
$A$ of $\mcc$ such that $H^0(A)$ is the ground ring and $H^1(A)$ is finitely
generated and free over it, and every $n\ge1$, the Hirsch extension passing
from the $n$th stage $\mcm_n$ of the $1$-minimal model of $A$ to the
$(n+1)$st is given by a generalized Massey product in $\mcm_n$.
\end{thmabc}

Theorem~\ref{thm:B} is proved in \S\ref{sect:tor}.  The vanishing is
Theorem~\ref{thm:tor-vanish-i} for degree-one Hirsch towers, and
Theorem~\ref{thm:star-holds} together with Proposition~\ref{prop:star-implies}
in setting~\ref{ii}; the realization statements are
Corollaries~\ref{cor:tor-span-i} and \ref{cor:tor-span-ii}.  The two
arguments are quite different.  For degree-one towers, the resolution is
assembled out of divided powers, built along the tower from systems of
higher homotopies in the manner of Shamash and Eisenbud, and the defining
systems are read off from it, over any $R$ (Lemma~\ref{lem:dp-resolution} and
Proposition~\ref{prop:dp-realize}).  In setting~\ref{ii} the argument rests on the
observation that for a tensor algebra the augmentation ideal is free as a
graded module, and that ordering the multi-indices by their top stage makes
that isomorphism semifree.  The same ordering makes the leftmost tensor
factors of the differential drop as well, and the defining systems of
Corollary~\ref{cor:tor-span-ii} can then be written down explicitly
(Proposition~\ref{prop:order-ii}).

\subsection{\texorpdfstring{$1$}{1}-formality and model Massey products}
\label{intro:resultsq2}

To answer question~\eqref{q2}, we consider the stages of the $1$-minimal
model of a cdga $H$ with zero differential.  Each stage then carries a weight
grading, and the cohomology classes that determine the next stage are Massey
cocycle classes of model defining systems (Theorem~\ref{thm:C}).  It follows
that model Massey products detect $1$-formality: Theorem~\ref{thm:D} gives
the criterion in setting~\ref{i}, and Theorem~\ref{thm:E} its counterpart in
setting~\ref{ii}, where an associative formal model takes the place of the
minimal model of $H$.

The weights enter for the following reason.  When $\mcm$ is weight graded,
the resolutions from which the defining systems are read off can be chosen
weight homogeneous, and positions given by the weight produce a defining
system whose length is the weight of the class and whose blocks are weight
homogeneous, those above the diagonal of weight at least~$2$.  In the
$1$-minimal model of a cdga with zero differential, the generators of
weight~$1$ are those of the first stage, and the classes that determine the
$(n+1)$st stage have weight $n+1$.  So the entries above the diagonal lie in
the ideal generated by the generators added after the first stage, as a
model defining system requires, and the length is $n+1$.

In part~\ref{C:1} of the next theorem, a tensor algebra of the kind
considered is, for instance, the underlying dga of a colimit of Hirsch
extensions in setting~\ref{ii}, or the associative formal model of
\S\ref{subsec:assoc-model}.

\begin{thmabc}
\label{thm:C}
\begin{enumerate}[label=\textup{(\arabic*)}, itemsep=2pt]
\item
\label{C:1}
Let $\mcm$ be either a degree-one Hirsch tower over a commutative ring $R$, or
the tensor algebra $(T(\mm),d)$ on a free $R$-module $\mm$ concentrated in
degree $1$, with $d(\mm)\subseteq\mm\ot\mm$.  Suppose that $\mcm$ carries a
weight grading preserved by $d$ in which all generators have positive weight;
for a tower we require a basis of weight-homogeneous generators adapted to
the tower, and for a tensor algebra weight pieces free of finite rank.  Then
every weight-homogeneous class in $H^2(\mcm)$ of weight $w\ge3$ is the Massey
cocycle class of a single weight-additive defining system of length exactly
$w$, all of whose entries have degree $1$.
\item
\label{C:2}
Let $H$ be a cdga with zero differential over a field $\k$ of characteristic
zero, with $H^0=\k$, and let $\mcm_n$, with structural morphism
$\rho_n\colon\mcm_n\to H$, be the $n$th stage of its $1$-minimal model, weight
graded as in Lemma~\textup{\ref{lem:graded-model}}, $n\ge2$.  Then every
class in $\ker H^2(\rho_n)$ is weight homogeneous of weight $n+1$, and is the
Massey cocycle class of a single \emph{model} defining system of length
$n+1$.
\end{enumerate}
\end{thmabc}

Both parts are proved in \S\ref{subsec:weight-ii}, with no hypothesis on $R$
in part~\ref{C:1}.  For a tensor algebra the resolution is the mapping cone of
the inclusion of the augmentation ideal, and the defining system is read off
the expansions, by leftmost tensor factor, of the differential in a
weight-homogeneous basis and of the cocycle; for a degree-one Hirsch tower it
is the resolution by divided powers, built weight homogeneously.
Part~\ref{C:2} follows by Lemma~\ref{lem:graded-model}, which shows that the
classes in $\ker H^2(\rho_n)$ have weight $n+1$, and
Lemma~\ref{lem:weight-model}: in a weight-graded model, every weight-additive
defining system of length at least three whose entries have degree one is a
model defining system.  In setting~\ref{ii} the
natural weights on $\T_R(\bbX)$ do not form a grading
(Example~\ref{ex:nonhomog}), so part~\ref{C:1} is not applied to binomial
minimal models directly; it is applied in \S\ref{sect:formality-ii} to an
associative formal model, where the grading exists.

We now turn to $1$-formality, that is, to the question of whether the
$1$-minimal model of $A$ is determined by the truncated cohomology ring
$H^{\le 2}(A)$.  The next theorem gives a necessary and sufficient condition
for a cdga over a field of characteristic zero to be $1$-formal.

\begin{thmabc}
\label{thm:D}
Let $A$ be a cdga over a field $\k$ of characteristic zero, with $H^0(A)=\k$
and $H^1(A)$ finite dimensional.  Then $A$ is $1$-formal if and only if every
model Massey product $\la\mcm,\bs,\ov{f}\ra$ that is defined in $A$, with
$\mcm$ generated in degree one and with Massey cocycles of degree $2$,
contains zero.
\end{thmabc}

The ``only if'' half is Lemma~\ref{lem:obs-q}, which holds for every $q$, for
model colimits generated in degrees at most $q$.  That lemma shows moreover
that, in a $q$-formal cdga, such a model Massey product is defined as soon as
it is \emph{admissible}, that is, as soon as its restriction to the second
stage of the model colimit is defined (\S\ref{subsec:obs-q}).  The ``if''
half is an
induction along the tower in which Theorem~\ref{thm:C}\ref{C:2}, applied to
the minimal model of $H^\ast(A)$, supplies at each stage a basis of
$\ker H^2(\rho_n)$ consisting of classes that both $A$ and $H^\ast(A)$ kill.
The morphisms so obtained on the successive stages need not be compatible,
and a Mittag-Leffler argument with unipotent groups
(Lemma~\ref{lem:colimit-i}) assembles them on the colimit.  For simply
connected cdgas, model Massey products likewise detect $q$-formality for
every finite $q$, and formality when the cohomology is of finite type
\cite[Thm.~C]{Porter-Suciu-sc}.

In setting~\ref{ii} the formal object itself is the difficulty.  A binomial
cup-one dga with zero differential has trivial cup products on degree-one
classes when $R=\Z$ or $\F_p$ with $p$ odd, and diagonal ones when $R=\F_2$
(Proposition~\ref{prop:degenerate}), so a zig-zag of $1$-quasi-isomorphisms
inside setting~\ref{ii} joining $A$ to its cohomology exists only when those
products vanish (respectively, are diagonal).  We therefore call a binomial
cup-one dga \emph{$1$-formal} if its underlying dga is $1$-formal 
(Definition~\ref{def:1formal-ii}); the cup-one structure enters only 
through the morphisms allowed in model Massey products.

\begin{thmabc}
\label{thm:E}
Let $A$ be a binomial cup-one $R$-dga with $R=\Z$ or $\F_p$, $H^0(A)=R$, and
$H^1(A)$ finitely generated and free.
\begin{enumerate}[label=\textup{(\arabic*)}, itemsep=2pt]
\item
\label{E:1}
If $A$ is $1$-formal, then every model Massey product that is defined in $A$
and whose Massey cocycles have degree $2$ contains zero.
\item
\label{E:2}
Conversely, if every such model Massey product contains zero, then each stage
$\mcn_n$ of the associative formal model of $H^\ast(A)$ admits a morphism
$\mcn_n\to A$ inducing the identity on $H^1$ and with the same kernel on $H^2$
as the structural morphism $\epsilon_n\colon\mcn_n\to H^\ast(A)$.  If
$R=\F_p$, or if the associative formal model is finitely generated, then $A$ is
$1$-formal.
\end{enumerate}
\end{thmabc}

Theorem~\ref{thm:E} is proved in \S\ref{sect:formality-ii}.  The route of
Theorem~\ref{thm:D} is not available there
(Examples~\ref{ex:nonhomog}--\ref{ex:heis-strict}); instead the formal model
is built among dgas, as a weight-graded tensor algebra;
Theorem~\ref{thm:C}\ref{C:1} realizes its kernel classes by model
defining systems there, and a binomialization procedure
(Lemma~\ref{lem:binom}) turns these into model defining systems in
setting~\ref{ii} with the same value sets.

Three examples delimit the statements.  Example~\ref{ex:notzero} exhibits a
generalized Massey product that does not contain zero in an object with zero
differential, so that the restriction to \emph{model} defining systems in
Theorem~\ref{thm:D} is not a technicality.
Proposition~\ref{prop:non1formalQ} gives a cdga over $\Q$, generated in
degree one, in which the relevant usual Massey triple products contain zero
and which is nevertheless detected as non-$1$-formal by a model Massey
product; the mechanism is the coupling of the two obstructions through a
shared primitive, which among usual Massey products shows up as the failure
of a $4$-fold product to be defined (Remark~\ref{rem:non1fQ-fourfold}).  A
simply connected example of the same kind, detecting nonformality, is in
\cite{Porter-Suciu-sc}.  
Finally, on the Iwasawa manifold
(Example~\ref{ex:iwasawa-matric}) the usual Massey products
$\la u_1,\dots,u_n\ra$ with all $u_i\in H^1$, of any length $n\ge3$, contain
zero whenever they are defined, as Milivojevi\'{c}~\cite{Milivojevic} showed
over $\R$, while a determinant Massey product detects nonformality
\cite{Flynn}.  Example~\ref{ex:iwasawa} gives a model Massey product over
$\Q$ with a $2\times2$ block detecting non-$1$-formality, so usual Massey
products of this form do not suffice in Theorem~\ref{thm:D}.

Applications of generalized Massey products to nilpotent quotients of
fundamental groups, the criterion for two stages of a $1$-minimal model to be
isomorphic, and examples distinguishing groups and homotopy types are in the
companion paper \cite{Porter-Suciu-gmp}, which builds on
\cite{Porter-Suciu-ejm}, \cite{Porter-Suciu-topappl}, \cite{Porter-Suciu-agt},
and \cite{Porter-Suciu-2026}.

\subsection{Organization of the paper}
\label{intro:organization}

In Section~\ref{sec:uMp} we review the usual Massey products, including
matric Massey products.  Section~\ref{sec:gMp} introduces the colimits of
Hirsch extensions in the two settings, defines generalized Massey products,
records their naturality and their invariance under $q$-quasi-isomorphisms,
and proves the two unconditional facts about the submodules $\mc{S}^{q+1}_m$
that are used throughout: they grow with the length (Lemma~\ref{lem:pad}) and
they contain the decomposables (Lemma~\ref{lem:decomposables}).  The section
ends with a description of the stages of the $1$-minimal model and the
reduction of question~\eqref{q1} to the spanning statement
\eqref{eq:intro-span} (\S\ref{subsec:realization}).
Section~\ref{sect:formality} defines model Massey products, shows that they
obstruct $q$-formality, and sets up the model form of the spanning statement
and the weight-graded model of a formal object.  Section~\ref{sect:tor}
proves Theorems~\ref{thm:B} and~\ref{thm:C}, all defining systems being read
off resolutions by a single lemma (Lemma~\ref{lem:reading});
Section~\ref{sect:formality-thm}
proves Theorem~\ref{thm:D}; Section~\ref{sect:formality-ii} treats
setting~\ref{ii} and proves Theorem~\ref{thm:E}; and
Section~\ref{sec:non1fQ} gives the examples of
Proposition~\ref{prop:non1formalQ} and Example~\ref{ex:iwasawa}.

\section{The usual Massey products}
\label{sec:uMp}

In this section we review the definition of the usual Massey products.

\begin{definition}
\label{def:Mp}
Let $(A,d)$ be a differential graded algebra.
Given elements  $u_1, u_2, \ldots , u_n $ 
in $H^\ast(A)$ with $n \ge 2$,
the Massey product $\la u_1, \ldots, u_n\ra$
is \textit{defined} if there are elements
$a_{i,j} \in A$ with $1 \le i \le j \le n$, $(i,j) \ne (1,n)$,
such that
\begin{equation}
\label{eq:defining-system}
da_{i,i}=0, \;
da_{ij} = \sum_{k=i}^{j-1}(-1)^{1+|a_{i,k}|}a_{i,k} a_{k+1,j}
\text{ for $i < j$},\text{ and }
[a_{i,i}] = u_i \text{ for $1\le i \le n$}.
\end{equation}
A set of elements $s=\{a_{i,j}\}$ that satisfy equation 
\eqref{eq:defining-system}
is called a \textit{defining system for $\la u_1, \ldots , u_n\ra$}, 
and the cocycle 
$ mc(s)= \sum_{k=1}^{n-1}(-1)^{1+|a_{1,k}|}a_{1,k} a_{k+1,n}$
is called a \textit{Massey cocycle for $(u_1, \ldots, u_n)$}.
If there is a defining system for $\la u_1, \ldots , u_n\ra$, then the
\textit{Massey product, $\la u_1, \ldots, u_n\ra$,} is the subset
of $H^\ast(A)$ consisting of the cohomology classes, $[mc(s)]$,
of Massey cocycles given by a defining system $s$
for $(u_1, \ldots, u_n)$.
\end{definition}

Note that for $n=2$, it follows from the definition of Massey products
that $\la u_1, u_2 \ra = (-1)^{1+|u_1|}\,u_1 \cup u_2$; in particular
$\la u_1,u_2\ra=u_1\cup u_2$ when $u_1$ has odd degree.

\begin{definition}[after \cite{May-1969}]
\label{def:matricMp}
Let $(A,d)$ be a dga.  Fix nonempty finite index sets $J_0,\dots,J_n$, of
sizes $p_0,\dots,p_n$, together with functions $\delta_k\colon J_k\to\Z$, the
\emph{degree functions}.  For $1\le i\le n$ let $U_i$ be a $p_{i-1}\times p_i$
matrix of homogeneous classes in $H^\ast(A)$, with rows indexed by $J_{i-1}$ and
columns by $J_i$, whose $(\alpha,\beta)$ entry has degree
$\delta_i(\beta)-\delta_{i-1}(\alpha)$, and suppose that $U_iU_{i+1}=0$ (matrix
product) for $1\le i\le n-1$.  A \textit{matric defining system} is a family of
matrices $a_{i,j}$ over $A$ ($1\le i\le j\le n$, $(i,j)\ne(1,n)$), where
$a_{i,j}$ is $p_{i-1}\times p_j$, with rows indexed by $J_{i-1}$ and columns by
$J_j$, and its $(\alpha,\beta)$ entry is homogeneous of degree
$\delta_j(\beta)-\delta_{i-1}(\alpha)-(j-i)$ and, if nonzero, of positive
degree, such that
\[
 da_{i,i}=0,\quad [a_{i,i}]=U_i,\qquad
 da_{i,j}=\sum_{k=i}^{j-1}\ov{a}_{i,k}\,a_{k+1,j}\ \ (i<j),
\]
the products being matrix products, where $\ov{a}$ denotes the matrix
obtained from $a$ by applying $x\mapsto(-1)^{1+|x|}x$ to each entry.  The
\textit{matric Massey cocycle} of $s$ is the $p_0\times p_n$ matrix
$mc(s)=\sum_{k=1}^{n-1}\ov{a}_{1,k}\,a_{k+1,n}$, and $\la U_1,\dots,U_n\ra$ is
the set of matrices $[mc(s)]$; it \textit{contains zero} if the zero matrix
occurs among them.
\end{definition}

The condition on the degrees makes each matrix product above homogeneous
entrywise: the $(\alpha,\beta)$ entry of $\ov{a}_{i,k}a_{k+1,j}$ has degree
$\delta_j(\beta)-\delta_{i-1}(\alpha)-(j-i)+1$ whatever $k$ is, and this is the
degree of the $(\alpha,\beta)$ entry of $da_{i,j}$.  This is the convention of
\cite{May-1969}, as recalled in \cite[p.~49]{Gugenheim-May}: a product of
matrices is defined when, for each pair of outer indices, the degrees of the
two factors in each term have the same sum.  When every $\delta_k$ is constant,
each block $a_{i,j}$ is homogeneous of the single degree
$\sum_{i\le k\le j}d_k-(j-i)$, where $d_k=\delta_k-\delta_{k-1}$ is the degree
of $U_k$; we then say that $s$ has \emph{constant degree functions}, with
\emph{degree sequence} $(d_1,\dots,d_n)$.  All the defining systems constructed
below for Massey cocycles of degree $2$ are of this kind.  Graded index sets
are needed for the sum of two systems whose degree sequences differ
(Lemma~\ref{lem:massey-submodule}), and the systems constructed for simply
connected cdgas in \cite[\S6]{Porter-Suciu-sc} have
them in general.

In the following sections, a defining system may be given by
displaying the $a_{i,j}$ in an upper triangular array
\[
\begin{array}{c c c c}
        a_{1,1}  	& a_{1,2} 	& a_{1,3} 	& \\
                		& a_{2,2} 	& a_{2,3}	& a_{2,4}\\
            	 		&				& a_{3,3}	& a_{3,4}\\
            	 		&				&				& a_{4,4}
\end{array}
\]
The conditions in equation \eqref{eq:defining-system} then are that
the entries on the diagonal are cocycles and the differential of an element
above the diagonal is, up to sign, the dot product of the row to its left
with the column below it.  The Massey cocycle is, up to sign, the dot
product of the first row with the last column.

\begin{remark}
\label{rem:length-two}
For $n=2$ the only slot above the diagonal is $(1,2)=(1,n)$, which is
omitted, so that the requirement $U_1U_2=0$ is a hypothesis on the $U_i$ rather
than a consequence of the defining-system equations. When it holds,
$mc(s)=\ov{a}_{1,1}a_{2,2}$ represents $\pm\, U_1U_2=0$. Hence a defining
system of length $2$ always has $[mc(s)]=0$, and only lengths $n\ge3$ can
produce nonzero Massey cocycle classes.
\end{remark}

\begin{remark}
\label{rem:maurer-cartan}
Babenko and Ta\u{\i}manov give in \cite[\S2.3]{Babenko-Taimanov} an equivalent
formulation of Definition~\ref{def:matricMp}, in which a defining system is a
single matrix rather than a family of blocks.  Let $\A $ denote the
strictly upper-triangular matrix whose $(i,j)$ block is $a_{i,j}$, with
$a_{1,n}$ an arbitrary element of the corner slot, and give the algebra of such
matrices the entrywise differential.  The equations of
Definition~\ref{def:matricMp} say exactly that the \emph{Maurer--Cartan
operator} $\mu(\A )\coloneqq d\A -\ov{\A }\,\A$ vanishes in every block 
but the corner, where $-\mu(\A )$ equals
$mc(s)-da_{1,n}$.  In the terminology of \cite{Babenko-Taimanov}, drawn from
differential geometry, $\A $ is a \emph{formal connection} and
$\mu(\A )$ is its \emph{curvature}, so that the Massey cocycle
measures the failure of $\A $ to be flat; the Bianchi identity
$d\mu(\A )=\ov{\mu(\A )}\,\A +\A \,\mu(\A )$ is the reason $mc(s)$ is a cocycle.  
We follow \cite{May-1969}, where this observation already appears, in carrying
the signs in the involution $\ov{a}=(-1)^{1+|a|}a$; \cite{Babenko-Taimanov}
uses $(-1)^{|a|}a$ instead, which amounts to replacing $\A$ by $-\A$.
\end{remark}

\begin{remark}
\label{rem:scalar-refinement}
A matric defining system with $p_0=p_n=1$ can be refined into one all of whose
blocks are $1\times1$, with the same Massey cocycle and greater length; in the
formulation of Remark~\ref{rem:maurer-cartan}, one simply forgets the block
decomposition of $\A$.  Explicitly, let $s=\{a_{i,j}\}$ have index sets
$J_0,\dots,J_n$ and degree functions $\delta_0,\dots,\delta_n$.  Order each
$J_k$ so that $\delta_k$ is nondecreasing, and order
$J=J_0\sqcup\cdots\sqcup J_n$ by placing $J_k$ before $J_{k+1}$; let
$P\colon J\to\{0,\dots,N\}$ be the order isomorphism, where
$N=p_0+\cdots+p_n-1$, and write $k(\alpha)=k$ for $\alpha\in J_k$.  Define
$s'=\{a'_{i,j}\}$, of length $N$ and with a single index at each position, as
follows: for $1\le i\le j\le N$, with $\alpha=P^{-1}(i-1)$ and
$\beta=P^{-1}(j)$, let $a'_{i,j}$ be the $(\alpha,\beta)$ entry of
$a_{k(\alpha)+1,k(\beta)}$ if $k(\alpha)<k(\beta)$, and $0$ if
$k(\alpha)=k(\beta)$.  The omitted slot $(1,N)$ corresponds to the omitted
block $(1,n)$, since $J_0$ and $J_n$ are single indices.  With degree function
$\delta'(P(\alpha))=\delta_{k(\alpha)}(\alpha)+P(\alpha)-k(\alpha)$, the
degree required of $a'_{i,j}$ is that required of the $(\alpha,\beta)$ entry
of $a_{k(\alpha)+1,k(\beta)}$.  In the sum
$\sum_{i\le l<j}\ov{a}'_{i,l}\,a'_{l+1,j}$ only the terms whose intermediate
index lies in a block strictly between $J_{k(\alpha)}$ and $J_{k(\beta)}$ can
be nonzero, and they make up the $(\alpha,\beta)$ entry of
$\sum_k\ov{a}_{k(\alpha)+1,k}\,a_{k+1,k(\beta)}$.  So the equations of
Definition~\ref{def:matricMp} for $s'$ are those for $s$, together with the
trivial equations $d0=0$, and $mc(s')=mc(s)$; the conditions
$U'_iU'_{i+1}=0$ follow from the existence of the slots $(i,i+1)$ if $N\ge3$,
and $s'=s$ if $N=2$.  The diagonal classes of $s'$ are the entries of the
$U_k$ at the junctions of $J_{k-1}$ and $J_k$, and zero classes, of degree
$\delta_k(\beta)-\delta_k(\alpha)+1\ge1$, between consecutive indices
$\alpha,\beta$ of the same $J_k$.  With constant degree functions and degree
sequence $(d_1,\dots,d_n)$, the degree sequence of $s'$ is obtained by
inserting $p_k-1$ entries equal to $1$ before $d_{k+1}$, for $0<k<n$.

Thus $s'$ is a defining system, in the sense of Definition~\ref{def:Mp}, for a
usual Massey product $\la u'_1,\dots,u'_N\ra$, some of whose entries are
zero, and this usual Massey product contains the matric Massey product
$\la U_1,\dots,U_n\ra$.  Consequently the submodules $\mc{S}^{q+1}(\mcm)$ of
Definition~\ref{def:span-plain}, the condition $\Span^q$, and the realization
statements of Theorem~\ref{thm:B} are unchanged if only defining systems with
$1\times1$ blocks are allowed; and so are the generalized Massey products of
Definition~\ref{def:gMp}, whose values depend on the systems $s_i$ only
through the cocycles $mc(s_i)$.  What the matrices buy is twofold.  The first
is length: $N>n$ unless every $p_k=1$, so that bounds on the length, as in
Theorem~\ref{thm:C}, concern matric systems.  The
second is the model condition of \S\ref{subsec:model-mp}: the entries of the
diagonal blocks $a_{k,k}$ away from the junctions become entries of $s'$ above
the diagonal, and they are cocycles, while in the stages of a $1$-minimal model
the nonzero cocycles of degree one lie outside the ideal $I_{\ge2}$.  So the
refinement of a model
defining system is in general not one, and model Massey products, on which
Theorem~\ref{thm:C}\ref{C:2} and Theorems~\ref{thm:D} and~\ref{thm:E} rest,
genuinely require matrices, as the next example shows.
\end{remark}

\begin{example}
\label{ex:iwasawa-matric}
The \emph{Iwasawa manifold} is the quotient $\Gamma\backslash G$, where $G$ is the
group of unipotent upper-triangular $3\times3$ matrices over $\C$, and $\Gamma$ is
the subgroup of matrices with entries in $\Z[\ii]$.  The left-invariant
holomorphic $1$-forms on $G$ descend to it, and have a basis
$\varphi_1,\varphi_2,\varphi_3$ with $d\varphi_1=d\varphi_2=0$ and
$d\varphi_3=\varphi_1\varphi_2$ \cite[\S2]{Milivojevic}.  Writing
$\varphi_1=x_1+\ii x_4$, $\varphi_2=x_2+\ii x_3$, and $\varphi_3=y+\ii y'$, one
obtains its minimal model over $\Q$ \cite[Ex.~2.5]{Flynn}: the cdga
$\mcm=\bwedge(x_1,\dots,x_4,y,y')$ with $dx_i=0$, $dy=x_1x_2+x_3x_4$, and
$dy'=x_1x_3-x_2x_4$, where the $x_i$ have stage~$1$ and $y,y'$ have stage~$2$.

The Pfaffian of $c_1\,dy+c_2\,dy'$ is $c_1^2+c_2^2$, so no nonzero element of
$d(\mcm^1)$ is a product of two elements of degree $1$; compare
\cite[Lem.~2.1]{Milivojevic}.  Hence, in a model defining system in $\mcm$ with
$1\times1$ blocks and entries of degree $1$, all entries above the diagonal
vanish, by induction on $j-i$, and so does the Massey cocycle.  But
$x_1y-x_4y'$, the real part of $\varphi_1\varphi_3$, is a cocycle and not a
coboundary, and it is the Massey cocycle of the model defining system with
$a_{1,2}=0$ and
\begin{equation}
\label{ds:iwasawa}
a_{1,1}=\begin{pmatrix}x_1&-x_4\end{pmatrix},\quad
a_{2,2}=\begin{pmatrix}x_1&-x_4\\x_4&x_1\end{pmatrix},\quad
a_{3,3}=\begin{pmatrix}x_2\\x_3\end{pmatrix},\quad
a_{2,3}=\begin{pmatrix}y\\y'\end{pmatrix}.
\end{equation}
Here $a_{2,2}$ is the matrix of multiplication by $\varphi_1$ in the basis
$1,\ii$, and $a_{1,1}$ is its first row; $a_{3,3}$ and $a_{2,3}$ are the first
columns of the matrices of multiplication by $\varphi_2$ and $\varphi_3$.
\end{example}

\section{Hirsch extensions and generalized Massey products}
\label{sec:gMp}

\subsection{Hirsch extensions}
\label{subsec:settings}

Throughout, $A$ denotes an object of $\mcc$, that is, of one of the two
settings \ref{i} and \ref{ii} of \S\ref{intro:settings}.

Let $\bbX$ be a set whose elements $x$ have a degree $|x|\ge 1$.  In
setting~\ref{i}, $\T_R(\bbX)$ denotes the free commutative graded $R$-algebra
generated by $\bbX$; in setting~\ref{ii}, it denotes the free binomial cup-one
graded $R$-algebra on $\bbX$ of \cite[Def.~6.1]{Porter-Suciu-agt}.

\begin{definition}
\label{def:hirsch}
In each of the settings \ref{i} and \ref{ii}, let $\bbX$ and $\bY$ be sets.
An inclusion
$i \colon (\T_R(\bbX), d) \to (\T_R(\bbX \cup \bY), \bar{d})$
is called a \textit{Hirsch extension} if $\bar{d}(y)$ is a cocycle
in $(\T_R(\bbX),d)$ for all $y \in \bY$.
The family $\bigl([\bar{d}y]\bigr)_{y\in\bY}$
of elements in $H(\T_R(\bbX))$ is called the
\textit{$h$-invariant} of the Hirsch extension.
\end{definition}

Given sets $\bbX_1, \bbX_2, \ldots , \bbX_k, \ldots$, set
$\bbX^n = \bigcup_{i=1}^{n} \bbX_i$.

\begin{definition}
\label{def:colimit}
A tower of Hirsch extensions
\[
R=\T_R(\bbX^{0}) \inj \T_R(\bbX^{1}) \inj \T_R(\bbX^{2})  \inj
\cdots  \inj \T_R(\bbX^{n})  \inj \cdots
\]
together with its colimit is called a \textit{colimit of Hirsch extensions}.
Since the first map is a Hirsch extension of $\T_R(\emptyset)=R$, the
differential vanishes on $\bbX_1$; cf.\ \cite[Def.~8.10]{Porter-Suciu-agt}.
We say that $\T_R(\bbX^{n})$ has \textit{depth} $n$, and that a colimit of
Hirsch extensions is \textit{generated in degree one}, respectively
\textit{generated in degrees at most $q$}, if all the generators in
$\bigcup_n \bbX_n$ have degree $1$, respectively degree at most $q$.
\end{definition}

Following \cite{Porter-Suciu-agt}, a morphism $\rho\colon A\to B$ is a
\emph{$q$-quasi-isomorphism} if $H^i(\rho)$ is an isomorphism for $i\le q$ and
a monomorphism for $i=q+1$; a $1$-quasi-isomorphism and an ordinary
quasi-isomorphism are the cases $q=1$ and $q=\infty$.

Both settings share the three features on which the constructions below
rely: free objects exist, and more generally so do colimits of Hirsch
extensions; the setting is closed under Hirsch extensions; and it satisfies
the following \emph{lifting property}.
\begin{enumerate}[label=\textup{(L)}, ref=\textup{(L)}, itemsep=2pt]
\item \label{L}
If $\mcm$ is a colimit of Hirsch extensions generated in degrees at most $q$
and $\rho\colon A\to B$ is a $q$-quasi-isomorphism, then for every morphism
$g\colon\mcm\to B$ there is a morphism $f\colon\mcm\to A$ with $\rho\circ f$
homotopic to $g$.
\end{enumerate}
Property~\ref{L} holds for all $q$ in setting~\ref{i}
\cite{Sullivan,Halperin-Stasheff}, and for $q=1$ in setting~\ref{ii}, where
every colimit of Hirsch extensions is generated in degree one; this is why
setting~\ref{ii} is considered only for $q=1$.  The bound on the degrees of
the generators cannot be dropped; see Remark~\ref{rem:qquasi-gens}.

In setting~\ref{ii}, a \emph{homotopy} between morphisms
$g_0,g_1\colon\mcm\to B$ is a morphism $\Phi\colon\mcm\to B\ot_RC^\ast(I;R)$
that restricts to $g_0$ and $g_1$ at the two ends of the interval $I$
\cite[Def.~3.7 and Cor.~5.13]{Porter-Suciu-agt}; homotopic morphisms induce
the same map in cohomology \cite[Thm.~3.8]{Porter-Suciu-agt}.  Since the
homotopy lifting lemma \cite[Lem.~10.2]{Porter-Suciu-agt} is stated only for
maps between $1$-minimal models, we prove~\ref{L} here, following its proof.

\begin{proof}[Proof of~\ref{L} in setting~\ref{ii}]
Let $\mcm=\T_R(\bbX)$, with stages $\mcm_j=\T_R(\bbX^{j})$.  Write the
elements of degree $i$ of $B\ot_RC^\ast(I;R)$ as $b_0t_0+b_1t_1+cu$, with
$b_0,b_1\in B^i$ and $c\in B^{i-1}$, where $t_0,t_1,u$ is the basis of
$C^\ast(I;R)$ from \cite[Ex.~3.4]{Porter-Suciu-agt}; then, as in
\cite[(10-11)]{Porter-Suciu-agt},
\[
d(b_0t_0+b_1t_1+cu)=db_0\,t_0+db_1\,t_1+
\bigl((-1)^{i+1}b_0+(-1)^{i}b_1+dc\bigr)u .
\]
We construct inductively morphisms $f_j\colon\mcm_j\to A$ and homotopies
$\Phi_j$ from $g|_{\mcm_j}$ to $\rho\circ f_j$, each extending the previous
one, starting with the unit maps for $j=0$.  Let $y\in\bbX_{j+1}$, and write
$\Phi_j(dy)=g(dy)\,t_0+\rho f_j(dy)\,t_1+c_1u$.  Since this is a cocycle,
$dc_1=g(dy)-\rho f_j(dy)$.  Hence $H^2(\rho)[f_j(dy)]=[dg(y)]=0$, so that
$f_j(dy)=dw$ for some $w\in A^1$, as $H^2(\rho)$ is injective.  Then
$c_1-g(y)+\rho(w)$ is a cocycle in $B^1$ and, as $H^1(\rho)$ is surjective,
there are a cocycle $c\in A^1$ and an element $c_0\in B^0$ with
$c_1-g(y)+\rho(w+c)=dc_0$.  Put $f_{j+1}(y)=w+c$ and
$\Phi_{j+1}(y)=g(y)\,t_0+\rho(w+c)\,t_1+c_0u$.  Then $df_{j+1}(y)=f_j(dy)$
and $d\Phi_{j+1}(y)=\Phi_j(dy)$, so by \cite[Thm.~9.2]{Porter-Suciu-agt} these
values extend $f_j$ and $\Phi_j$, uniquely, to morphisms $f_{j+1}$ and
$\Phi_{j+1}$ on $\mcm_{j+1}$; by uniqueness, the two ends of $\Phi_{j+1}$ are
$g|_{\mcm_{j+1}}$ and $\rho\circ f_{j+1}$.  The $f_j$ assemble to the required
morphism $f$, and the $\Phi_j$ to a homotopy from $g$ to $\rho\circ f$.
\end{proof}

\subsection{Generalized Massey products}
\label{subsec:gmp-def}

\begin{definition}
\label{def:gMp}
Let $A$ be an object of $\mcc$.
A generalized Massey product in $H^\ast(A)$ is determined
by a triple $( \mcm, \bs, \ov{f}) $, where
$\mcm=\T_R(\bbX)$ is a colimit of Hirsch extensions,
$\bs=\{s_i\}_{1 \le i \le \ell}$ is a finite family of matric defining
systems in $\mcm$ (Definition~\ref{def:matricMp}), and
$\ov{f} \colon \ov{\bbX} \to H^\ast(A)$ is a map defined on the set
$\ov{\bbX}=\{x \in \bbX : dx=0\}$ of cocycle generators of $\mcm$.
The generalized Massey product $\la \mcm, \bs, \ov{f}\ra$ is
\textit{defined} if there is a morphism $f \colon \mcm \to A$ with
$[f(x)] = \ov{f}(x)$ for all $x \in \ov{\bbX}$; such an $f$ is said to
\textit{lie over} $\ov{f}$.
If $\la \mcm, \bs, \ov{f}\ra$ is defined, then the \textit{generalized
Massey product $\la \mcm, \bs, \ov{f}\ra$} is the set of ordered
$\ell$-tuples $\bigl( [f(mc(s_1))], \dots , [f(mc(s_\ell))]\bigr)$ as $f$
ranges over all morphisms from $\mcm$ to $A$ lying over $\ov{f}$.
\end{definition}

The definition is stated so as to cover the settings \ref{i} and \ref{ii}
simultaneously; the only difference between the two is which free objects
$\T_R(\bbX)$ are being used (\S\ref{subsec:settings}).

When all of the matrices occurring in the defining systems $s_i$ are
$1\times 1$, each $[f(mc(s_i))]$ is an element of a usual Massey product, in
the sense of Definition~\ref{def:Mp}.  In general the entry
$[f(mc(s_i))]$ is a $p_0\times p_m$ matrix over $H^\ast(A)$, where $p_0$ and
$p_m$ are the outer block sizes of $s_i$, and it is a single class when
$p_0=p_m=1$; the generalized Massey product \emph{contains zero} if the tuple
of zero matrices occurs among its values.  A generalized Massey product that
is not defined has no values; we then regard it as the empty set, which does
not contain zero.  Taking $\ell=1$ with $\mcm$ the
free object on the entries of a single matric defining system of length
$n\ge3$ (all of degree one, in setting~\ref{ii}) and $\ov{f}$
sending each cocycle generator, that is, each entry of a diagonal block, to
the corresponding entry of the $U_i$ recovers the matric Massey product
$\la U_1,\dots,U_n\ra$ of May~\cite{May-1969}.  Thus generalized Massey
products generalize both the usual and the matric Massey products, which
justifies the terminology.  Nothing is lost by requiring the $s_i$ with
$p_0=p_m=1$ to have blocks of size $1\times1$: replacing each by its
refinement in the sense of Remark~\ref{rem:scalar-refinement} changes neither
$\mcm$ nor the cocycles $mc(s_i)$, and hence not the generalized Massey
product.

The phrase was used earlier by May \cite{May-1966}, in another sense: for
the differentials, landing in bar degree one, of the spectral sequence of the
bar filtration of the bar construction of a dga, of which the usual Massey
products are examples \cite[Thm.~6]{May-1966};
\cite[Rem.~4.3]{Porter-Suciu-sc} relates them to the
defining systems used here.  It is also used, in a
different, though related, sense in \cite{Babenko-Taimanov}, 
where a generalized Massey product is an entry of the
curvature matrix $[\mu(\A )]$ of an arbitrary formal connection, in the
sense of Remark~\ref{rem:maurer-cartan}; in our bookkeeping those are the
values $[mc(s)]$ of a single matric defining system.
Definition~\ref{def:gMp} is more rigid in two ways: the defining systems
$s_1,\dots,s_\ell$ are required to sit inside one colimit of Hirsch extensions
$\mcm$, and the values are taken only over the morphisms $\mcm\to A$ lying over
a fixed map $\ov{f}$ on the cocycle generators of $\mcm$.

\begin{remark}
Every tuple of usual Massey products (of classes of degree one, in
setting~\ref{ii}) is a generalized Massey product.
Conversely, a generalized Massey product whose defining systems have
$1\times1$ blocks, with diagonal entries in the span of the cocycle generators,
so that their classes are determined by $\ov{f}$, is contained in the
corresponding tuple of usual Massey
products, in general properly: requiring the defining systems
$s_1,\dots,s_\ell$ to sit inside one colimit of Hirsch extensions $\mcm$
forces them to share cocycle representatives and nullhomotopies, which cuts
down the indeterminacy.
Proposition~\ref{prop:non1formalQ} turns on exactly this, detecting
non-$1$-formality where the corresponding usual triple products contain
zero.
\end{remark}

\subsection{Naturality and invariance}
\label{subsec:nat-inv}

The following lemma shows that a map of dgas induces a map
of generalized Massey products.

\begin{lemma}
\label{lem:nat}
Let $A$ and $B$ be objects of $\mcc$,
let $\la \mcm, \bs , \ov{f} \ra$ be a generalized Massey
product in $A$, and let $\rho$ be a morphism from
$A$ to $B$.  Then
\[
H^\ast(\rho)\bigl(\la \mcm, \bs , \ov{f} \ra\bigr)
\subseteq
\la \mcm, \bs , H^\ast(\rho)\circ \ov{f} \ra .
\]
\end{lemma}

\begin{proof}
Suppose $\la \mcm, \bs , \ov{f} \ra$ is defined, so there is a morphism
$f \colon \mcm \to A$ lying over $\ov{f}$, that is, with
$[f(x)]=\ov{f}(x)$ for every cocycle generator $x \in \ov{\bbX}$.
Then $\rho \circ f \colon \mcm \to B$ satisfies
$[(\rho\circ f)(x)] = H^\ast(\rho)\ov{f}(x)$ for $x \in \ov{\bbX}$, so
$\la \mcm, \bs , H^\ast(\rho)\circ \ov{f} \ra$ is defined and $\rho\circ f$
is one of its lifts. For each $i$ we have
$(\rho\circ f)(mc(s_i)) = \rho\bigl(f(mc(s_i))\bigr)$ (entrywise, as
$\rho$ is a morphism of dgas), whence
$\bigl[(\rho\circ f)(mc(s_i))\bigr] = H^\ast(\rho)\bigl[f(mc(s_i))\bigr]$.
Thus $H^\ast(\rho)$ carries the value $\{[f(mc(s_i))]\}_i$ of
$\la \mcm, \bs , \ov{f} \ra$ to the value $\{[(\rho\circ f)(mc(s_i))]\}_i$
of $\la \mcm, \bs , H^\ast(\rho)\circ \ov{f} \ra$. As $f$ ranges over all
lifts of $\ov{f}$, this proves the inclusion.
\end{proof}

The next two lemmas show that $q$-quasi-isomorphisms induce an
equivalence of generalized Massey products carried by colimits of Hirsch
extensions generated in degrees at most $q$; the case $q=\infty$ is that of
an ordinary quasi-isomorphism.

\begin{lemma}
\label{lem:qquasi}
Let $q\in\{1,2,\dots,\infty\}$, and let $\rho \colon A \to B$ be a
$q$-quasi-isomorphism of cdgas over a field of characteristic zero.  Let
$\la \mcm, \bs , \ov{f} \ra$ be a generalized Massey product in $A$ such that
$\mcm$ is generated in degrees at most $q$.  Then
$\la \mcm, \bs , \ov{f} \ra$ is defined in $A$ if and only if
$\la \mcm, \bs , H^\ast(\rho)\circ \ov{f} \ra$ is defined in $B$, and
\[
H^\ast(\rho)\bigl(\la \mcm, \bs , \ov{f} \ra\bigr) =
\la \mcm, \bs , H^\ast(\rho)\circ \ov{f} \ra .
\]
When $q=\infty$, both assertions hold for every generalized Massey product
in $A$.
\end{lemma}

\begin{proof}
The inclusion $\subseteq$ is Lemma~\ref{lem:nat}, the proof of which shows
that the product in $B$ is defined if the product in $A$ is. For
$\supseteq$, let
$g\colon \mcm \to B$ lie over $H^\ast(\rho)\circ \ov{f}$. By the lifting
property~\ref{L}, which holds for all $q$ in setting~\ref{i}, there is
a morphism $f\colon \mcm \to A$ with $\rho\circ f$ homotopic to $g$.  For
each cocycle generator $x \in \ov{\bbX}$ we have
$H^\ast(\rho)[f(x)]=[g(x)]=H^\ast(\rho)\ov{f}(x)$, and $H^{|x|}(\rho)$ is
injective since $|x|\le q$; hence $f$ lies over $\ov{f}$, and the product in
$A$ is defined if the product in $B$ is.  Since homotopic
morphisms induce the same map in cohomology,
$[g(mc(s_i))] = [\rho f(mc(s_i))] = H^\ast(\rho)[f(mc(s_i))]$ for each $i$,
giving $\supseteq$.
\end{proof}

\begin{remark}
\label{rem:qquasi-gens}
The hypothesis on the degrees of the generators of $\mcm$ cannot be
omitted.  Let $A=H^\ast(S^1\times S^2;\Q)$, with zero differential, generated
by $x$ in degree~$1$ and $z$ in degree~$2$; let $B=A/(xz)$, and let
$\rho\colon A\to B$ be the projection, which is a $1$-quasi-isomorphism.  Let
$\mcm=\Lambda(x,z,y)$ with $dx=dz=0$ and $dy=xz$, a colimit of Hirsch
extensions, and let $\ov{f}$ send $x$ and $z$ to their classes in $H^\ast(A)$.
Then, for any family $\bs$ of matric defining systems in $\mcm$, the
generalized Massey product $\la\mcm,\bs,H^\ast(\rho)\circ\ov{f}\ra$ is defined,
since $xz=0$ in $B$, whereas $\la\mcm,\bs,\ov{f}\ra$ is empty, since
$[x][z]\ne0$ in $H^3(A)$.
\end{remark}

\begin{lemma}
\label{lem:1quasiR}
Let $A$ and $B$ be binomial cup-one $R$-dgas with $R=\Z$ or $\F_p$, let
$\rho \colon A \to B$ be a $1$-quasi-isomorphism, and let
$\la \mcm, \bs , \ov{f} \ra$ be a generalized Massey product in $A$.  Then
$\la \mcm, \bs , \ov{f} \ra$ is defined in $A$ if and only if
$\la \mcm, \bs , H^\ast(\rho)\circ \ov{f} \ra$ is defined in $B$, and
\[
H^\ast(\rho)\bigl(\la \mcm, \bs , \ov{f} \ra\bigr) =
\la \mcm, \bs , H^\ast(\rho)\circ \ov{f} \ra .
\]
\end{lemma}

\begin{proof}
Every colimit of Hirsch extensions in setting~\ref{ii} is generated in
degree one, and property~\ref{L} holds for $q=1$ in setting~\ref{ii}
(\S\ref{subsec:settings}), so the proof of Lemma~\ref{lem:qquasi} applies
verbatim with $q=1$.
\end{proof}

\subsection{The spanning submodules}
\label{subsec:submodules}

The next lemma records a structural property of the sets of Massey cocycle
classes that arise from defining systems of a fixed length.  It underlies
the reduction of question~\eqref{q1} to a spanning statement
(\S\ref{subsec:realization}), and is used again throughout
\S\ref{sect:tor}.

\begin{lemma}
\label{lem:massey-submodule}
Let $\mcm$ be an object of $\mcc$, let $q\ge1$, and fix
$m\ge2$. Put
\[
\mathcal{S}^{q+1}_m(\mcm)= \biggl\{ \,[mc(s)] : 
\begin{array}{r@{\!}l}
&\text{$s$ a matric defining system of length $m$ in $\mcm$} \\
& \text{with $p_0=p_m=1$ and $\abs{mc(s)}=q+1$}
\end{array} \biggr\} \subseteq H^{q+1}(\mcm).
\]
Then $\mathcal{S}^{q+1}_m(\mcm)$ is an $R$-submodule of $H^{q+1}(\mcm)$.
\end{lemma}

Note that the notion of a matric defining system does not itself involve $q$;
the superscript in $\mathcal{S}^{q+1}_m(\mcm)$ records the degree of the Massey
cocycle, which is the only place $q$ enters.  The degree must be held fixed
along with the length, since classes of different degrees cannot be added.

\begin{proof}
The system with all entries zero has $mc=0$, so
$0\in\mathcal{S}^{q+1}_m(\mcm)$.

Let $s=\{a_{i,j}\}$ and $s'=\{a'_{i,j}\}$ be matric defining systems of length
$m$, with block sizes $p_0,\dots,p_m$ and $p'_0,\dots,p'_m$, where
$p_0=p_m=p'_0=p'_m=1$. Set $q_0=q_m=1$ and $q_k=p_k+p'_k$ for
$0<k<m$, and define a family $t=\{t_{i,j}\}$ of $q_{i-1}\times q_j$ matrices by
\begin{align*}
&t_{i,j}=\begin{pmatrix} a_{i,j} & 0\\ 0 & a'_{i,j}\end{pmatrix}
&& (1<i\le j<m),\\
&t_{1,j}=\begin{pmatrix} a_{1,j} & a'_{1,j}\end{pmatrix}
&& (j<m),\\
&t_{i,m}=\begin{pmatrix} a_{i,m}\\ a'_{i,m}\end{pmatrix}
&& (i>1),
\end{align*}
the slot $(1,m)$ being omitted as usual.  For $0<k<m$ the index set of $t$ at
position $k$ is the disjoint union of those of $s$ and $s'$, and at positions
$0$ and $m$ it is a single index.  Give it the degree functions of $s$ and of
$s'$, the latter shifted by the constant that makes them agree at positions $0$
and $m$; such a constant exists because $mc(s)$ and $mc(s')$ have the same
degree and the two systems have the same length.  Then every entry of every
$t_{i,j}$ is an entry of $s$ or of $s'$, or zero, of the degree required by
Definition~\ref{def:matricMp}.

All matrix products occurring in the defining-system equations are computed
blockwise. For $1<i\le j<m$,
\[
\sum_{k=i}^{j-1}\ov{t}_{i,k}\,t_{k+1,j}
=\begin{pmatrix}
\sum_k \ov{a}_{i,k}a_{k+1,j} & 0\\[2pt]
0 & \sum_k \ov{a}'_{i,k}a'_{k+1,j}
\end{pmatrix},
\]
which equals $dt_{i,j}$ because the corresponding equations hold for $s$ and
for $s'$; when $i=1$ the same computation gives a block row and when $j=m$ a
block column, again matching $dt_{1,j}$ and $dt_{i,m}$. The diagonal entries
satisfy $dt_{i,i}=0$ with $[t_{i,i}]=\operatorname{diag}(U_i,U'_i)$, and
$[t_{i,i}][t_{i+1,i+1}]=\operatorname{diag}(U_iU_{i+1},U'_iU'_{i+1})=0$. Hence
$t$ is a matric defining system of length $m$ with $q_0=q_m=1$, and its Massey
cocycle is
\[
mc(t)=\sum_{k=1}^{m-1}\ov{t}_{1,k}\,t_{k+1,m}
=\sum_{k=1}^{m-1}\bigl(\ov{a}_{1,k}a_{k+1,m}+\ov{a}'_{1,k}a'_{k+1,m}\bigr)
=mc(s)+mc(s'),
\]
so that $[mc(s)]+[mc(s')]\in\mathcal{S}^{q+1}_m(\mcm)$.

Finally, let $c\in R$ and replace $a_{1,j}$ by $c\,a_{1,j}$ for every $j<m$,
leaving all other entries of $s$ unchanged. Each equation
$da_{1,j}=\sum_k\ov{a}_{1,k}a_{k+1,j}$ is homogeneous of degree one in the
first row, so it continues to hold, as does $[c\,a_{1,1}][a_{2,2}]=0$; the
resulting system has Massey cocycle $c\cdot mc(s)$. Thus
$c\,[mc(s)]\in\mathcal{S}^{q+1}_m(\mcm)$.
\end{proof}

\begin{remark}
\label{rem:span-equals-realize}
Lemma~\ref{lem:massey-submodule} converts spanning statements into realization
statements: if the classes of the matric defining systems of a fixed length
$m$ with Massey cocycles of degree $q+1$ span $H^{q+1}(\mcm)$, then every
class in $H^{q+1}(\mcm)$, and so every basis of every submodule, consists of
Massey cocycle classes of single systems of length $m$.  Length and degree
must both be held fixed, since the proof adds two systems of the same length
whose Massey cocycles have the same degree.
\end{remark}

\begin{definition}
\label{def:span-plain}
Let $q\ge1$ and let $\mcm$ be a colimit of Hirsch extensions in $\mcc$.  We
say that $\mcm$ \emph{satisfies $\Span^q_m$} if
$\mathcal{S}^{q+1}_m(\mcm)=H^{q+1}(\mcm)$, and that it \emph{satisfies
$\Span^q$} if every class in $H^{q+1}(\mcm)$ lies in
$\mathcal{S}^{q+1}_m(\mcm)$ for some $m$, that is, if
\begin{equation}
\label{eq:Sunion}
\mc{S}^{q+1}(\mcm)=\bigcup_{m\ge2}\mc{S}^{q+1}_m(\mcm)
\end{equation}
is all of $H^{q+1}(\mcm)$.
\end{definition}

The first two results below are unconditional.  The first removes the
fixed-length caveat of Remark~\ref{rem:span-equals-realize}.

\begin{lemma}
\label{lem:pad}
Let $\mcm$ be an object of $\mcc$, let $q\ge1$, and let $m\ge2$.  Then
$\mathcal{S}^{q+1}_m(\mcm)\subseteq\mathcal{S}^{q+1}_{m+1}(\mcm)$; that is, the
length may be increased without changing the degree.  Consequently
$\Span_m^q$ implies $\Span_{m'}^q$ for every $m'\ge m$.
\end{lemma}

\begin{proof}
Let $s=\{a_{i,j}\}$ be a matric defining system of length $m$ with index sets
$J_0,\dots,J_m$, of sizes $p_0=1,p_1,\dots,p_{m-1},p_m=1$, degree functions
$\delta_0,\dots,\delta_m$, and the slot $(1,m)$ omitted.  We write $\delta_0$
also for the value of $\delta_0$ at the single index of $J_0$.

One cannot simply reindex $s$, placing a zero diagonal entry in front and
shifting everything by one.  Under such a shift the omitted slot $(1,m)$ of
$s$ would move to the slot $(2,m+1)$ of the new system, which is a slot that
must be filled; its defining equation would read $da'_{2,m+1}=mc(s)$, so the
construction would succeed only when $[mc(s)]=0$.  The remedy is to insert
\emph{two} zero diagonal entries in front and to demote $a_{1,1}$ to the slot
$(1,2)$, the second row then being available to absorb the problematic slot.

Accordingly, let $J_0'$ and $J_1'$ consist of single indices and put
$J_j'=J_{j-1}$ for $2\le j\le m+1$, so that $p_0'=p_1'=1$, $p_j'=p_{j-1}$ and
$p_{m+1}'=p_m=1$; let $\delta_0'$ and $\delta_1'$ take the values $\delta_0-1$
and $\delta_0$, and put $\delta_j'=\delta_{j-1}$ for $2\le j\le m+1$; and
define $a_{1,1}'=a_{2,2}'=0$, $a_{1,j}'=a_{1,j-1}$ for $2\le j\le m$,
$a_{2,j}'=0$ for $3\le j\le m+1$, and $a_{i,j}'=a_{i-1,j-1}$ for
$3\le i\le j\le m+1$, the slot $(1,m+1)$ being omitted.  Every entry on the
right is defined: in the last assignment $(i-1,j-1)$ satisfies
$2\le i-1\le j-1\le m$, so it is never the omitted slot $(1,m)$, and in the
second $j-1\le m-1$.  For $m=3$ the
array is
\[
\begin{pmatrix}
0 & a_{1,1} & a_{1,2} &        \\
  & 0       & 0       & 0      \\
  &         & a_{2,2} & a_{2,3}\\
  &         &         & a_{3,3}
\end{pmatrix} .
\]

The degrees match.  For $2\le j\le m$, the degree required of the
$(\alpha,\beta)$ entry of $a_{1,j}'$ is
$\delta_j'(\beta)-\delta_0'-(j-1)=\delta_{j-1}(\beta)-\delta_0-\bigl((j-1)-1\bigr)$,
that of the corresponding entry of $a_{1,j-1}$; for $3\le i\le j\le m+1$ it is
$\delta_{j-1}(\beta)-\delta_{i-2}(\alpha)-\bigl((j-1)-(i-1)\bigr)$, that of the
corresponding entry of $a_{i-1,j-1}$; and the remaining blocks are zero.  Also
$\delta_{m+1}'-\delta_0'-(m+1)+2=\delta_m-\delta_0-m+2$, so $mc(s')$ has the
same degree as $mc(s)$, namely $q+1$.

The diagonal classes of $s'$ are $U_1'=U_2'=0$ and $U_k'=U_{k-1}$ for
$3\le k\le m+1$, all represented by cocycles; hence $U_1'U_2'=0$,
$U_2'U_3'=0$, and $U_k'U_{k+1}'=U_{k-1}U_k=0$ for $k\ge3$.

The defining equations hold.  For $3\le i\le j\le m+1$,
\[
\sum_{l=i}^{j-1}\ov{a}_{i,l}'\,a_{l+1,j}'
=\sum_{l=i}^{j-1}\ov{a}_{i-1,l-1}\,a_{l,j-1}
=\sum_{k=i-1}^{j-2}\ov{a}_{i-1,k}\,a_{k+1,j-1}=da_{i-1,j-1}=da_{i,j}' .
\]
For $i=2$ and $3\le j\le m+1$ every factor $\ov{a}_{2,l}'$ with $2\le l\le j-1$
vanishes, so the sum is $0=da_{2,j}'$.  For $i=1$ and $j=2$ the sum is
$\ov{a}_{1,1}'a_{2,2}'=0$, and $a_{1,2}'=a_{1,1}$ is a cocycle.  For $i=1$ and
$3\le j\le m$, using $a_{1,1}'=0$ and $a_{l+1,j}'=a_{l,j-1}$ for $l\ge2$,
\[
\sum_{l=1}^{j-1}\ov{a}_{1,l}'\,a_{l+1,j}'
=\sum_{l=2}^{j-1}\ov{a}_{1,l-1}\,a_{l,j-1}
=\sum_{k=1}^{j-2}\ov{a}_{1,k}\,a_{k+1,j-1}=da_{1,j-1}=da_{1,j}' .
\]

Hence $s'$ is a matric defining system of length $m+1$ with
$p_0'=p_{m+1}'=1$, and, since $a_{1,1}'=0$ and $a_{k+1,m+1}'=a_{k,m}$ for
$k\ge2$,
\[
mc(s')=\sum_{k=1}^{m}\ov{a}_{1,k}'\,a_{k+1,m+1}'
=\ov{a}_{1,1}'\,a_{2,m+1}'+\sum_{k=2}^{m}\ov{a}_{1,k-1}\,a_{k,m}
=\sum_{l=1}^{m-1}\ov{a}_{1,l}\,a_{l+1,m}=mc(s) .
\]
Thus $[mc(s)]\in\mathcal{S}^{q+1}_{m+1}(\mcm)$.
\end{proof}

In particular the $\mc{S}^{q+1}_m(\mcm)$ form an increasing sequence of
submodules, so that $\mc{S}^{q+1}(\mcm)$ is a submodule of $H^{q+1}(\mcm)$;
and if $H^{q+1}(\mcm)$ is finitely generated, then $\Span^q(\mcm)$ holds if
and only if $\Span^q_m(\mcm)$ holds for some $m$.

The second result identifies a part of the cohomology that is always spanned.
Write $\Dec^{q+1}(\mcm)\subseteq H^{q+1}(\mcm)$ for the submodule of
\emph{decomposables}, generated by the products $vw$ with
$v\in H^{i}(\mcm)$ and $w\in H^{q+1-i}(\mcm)$, where $0<i<q+1$.

\begin{lemma}
\label{lem:decomposables}
Let $\mcm$ be an object of $\mcc$ and let $q\ge1$.  Then
$\Dec^{q+1}(\mcm)\subseteq\mathcal{S}^{q+1}_3(\mcm)$.  In particular, for $q=1$
every product of two classes in $H^1(\mcm)$ is the Massey cocycle class of a
defining system of length $3$, and $\Span_3^1$ holds for $\mcm_1$ in
setting~\ref{i} and in setting~\ref{ii} with $R=\Z$.
\end{lemma}

In the formulation of Remark~\ref{rem:maurer-cartan} this is the observation of
\cite[\S2.3, Ex.~1]{Babenko-Taimanov} that every element of
$H^+\cdot H^+$ is the curvature of a connection of Heisenberg type; the lengths
differ because Definition~\ref{def:matricMp} requires $U_1U_2=0$ in length $2$
(Remark~\ref{rem:length-two}), and \cite{Babenko-Taimanov} does not.

\begin{proof}
Let $v\in H^{i}(\mcm)$ and $w\in H^{q+1-i}(\mcm)$, represented by cocycles
$a$ and $b$.  Take $p_0=p_1=p_2=p_3=1$, degrees $d_1=i$, $d_2=q+1-i$,
$d_3=1$, and
\[
a_{1,1}=a,\qquad a_{2,2}=0,\qquad a_{3,3}=0,\qquad
a_{1,2}=0,\qquad a_{2,3}=b .
\]
Then $U_1=v$ and $U_2=U_3=0$, so $U_1U_2=U_2U_3=0$; the entry $a_{1,2}$ has
the required degree $d_1+d_2-1=q$ and satisfies
$da_{1,2}=0=\ov{a}_{1,1}a_{2,2}$; the entry $a_{2,3}$ has degree
$d_2+d_3-1=q+1-i$, which is $\abs{b}$, and satisfies
$da_{2,3}=db=0=\ov{a}_{2,2}a_{3,3}$.  Hence this is a defining system of
length $3$, and
$mc(s)=\ov{a}_{1,1}a_{2,3}+\ov{a}_{1,2}a_{3,3}=\ov{a}\,b$, whose class is
$\pm vw$.  Since $\mathcal{S}^{q+1}_3(\mcm)$ is a submodule by
Lemma~\ref{lem:massey-submodule}, it contains $\Dec^{q+1}(\mcm)$.

For $q=1$ and $\mcm=\mcm_1$ free on $V_1$ with zero differential,
$H^2(\mcm_1)$ is generated by products of classes in $H^1(\mcm_1)=V_1$: in
setting~\ref{i} because $\mcm_1=\bwedge V_1$, and in setting~\ref{ii} with
$R=\Z$ by \cite[Prop.~8.6]{Porter-Suciu-agt}.  So
$H^2(\mcm_1)=\Dec^2(\mcm_1)$ and $\Span_3^1$ holds.  Over $\F_p$ with $p$ odd
this equality fails: $H^\ast(\mcm_1)$ is the cohomology of an elementary abelian
$p$-group \cite{Porter-Suciu-agt}, and $H^2(\mcm_1)$ contains the Bockstein
classes, which are not decomposable.
\end{proof}

\subsection{The \texorpdfstring{$1$}{1}-minimal model and the realization statement}
\label{subsec:realization}

We describe the stages of the $1$-minimal model of $A$, and reduce
question~\eqref{q1} to a spanning statement.

\begin{remark}
\label{rem:q-tower}
The stages of the $1$-minimal model are as follows: $\mcm_1$ is free on
cocycle generators
corresponding to a basis of $H^1(A)$, and $\mcm_{n+1}$ is the Hirsch extension
of $\mcm_n$ that kills $\ker H^2(\rho_n)$.  Here $H^1(\rho_n)$ is an
isomorphism at every stage (in setting~\ref{i} because $d$ is injective on
the span of the generators added after the first stage, so that
$Z^1(\mcm_n)=Z^1(\mcm_1)$), and that kernel is the only datum.  For the
$q$-minimal models with $q\ge2$ of cdgas with $H^1(A)=0$, which are obtained
from the $(q-1)$-minimal model in two stages, see
\cite[Rem.~2.13]{Porter-Suciu-sc}.
\end{remark}

Question~\eqref{q1} asks whether the Hirsch extension passing from a stage
$\mcm_n$ of the $1$-minimal model of $A$ to the next is given by a generalized
Massey product in $\mcm_n$.  This follows from the spanning statement
$\Span^1(\mcm_n)$ of Definition~\ref{def:span-plain}, provided
$\ker H^{2}(\rho_n)$ is finitely generated: every basis of that
kernel, which determines the next Hirsch extension, then consists of Massey
cocycle classes, and a finite basis gives the finite family of defining
systems that Definition~\ref{def:gMp} requires.  By
Remark~\ref{rem:span-equals-realize}, $\Span^1(\mcm_n)$ follows in turn from
$\Span^1_m(\mcm_n)$ for any one $m$, necessarily at least $3$ by
Remark~\ref{rem:length-two}, that is, from the statement that the Massey
cocycle classes of the defining systems of length $m$ span
$H^{2}(\mcm_n)$.  We therefore regard the spanning statement as the
substantive one.  Instances appear in our earlier work: in
\cite[\S12.3]{Porter-Suciu-agt}, for a family of link complements, a basis of
the second cohomology of the second stage of the $1$-minimal model is given
by triple Massey products; and the restricted triple Massey products of
\cite[\S9.4]{Porter-Suciu-topappl} are generalized Massey products in the
present sense.

\section{Model Massey products and formality}
\label{sect:formality}

Let $q$ be a fixed positive integer, or $q=\infty$, and recall the notion of
$q$-quasi-isomorphism from \S\ref{subsec:settings}. An object $A$ of
setting~\ref{i} is called {\em formal}\/ if $A$ and $H^\ast(A)$ are connected
by a zig-zag of quasi-isomorphisms, and {\em $q$-formal}\/ if they are
connected by a zig-zag of $q$-quasi-isomorphisms; thus $\infty$-formal is
formal and $1$-formal is the usual notion.  In setting~\ref{ii}, where
$(H^\ast(A),0)$ is in general not an object of the setting
(Proposition~\ref{prop:degenerate}), $1$-formality is taken in the sense of
Definition~\ref{def:1formal-ii}.

In this section we single out a class of generalized Massey products, the
model Massey products, and show that they are an obstruction to
$q$-formality, for every $q$ in setting~\ref{i}; an example then shows that
not every generalized Massey product is such an obstruction.  We then set up,
for $q=1$, the model form of the spanning statement of
\S\ref{subsec:realization} and the weight-graded model of a formal object,
which are used in \S\S\ref{subsec:weight-ii} and~\ref{sect:formality-thm} to show
that model Massey products detect $1$-formality in setting~\ref{i};
\S\ref{sect:formality-ii} carries out a variant in setting~\ref{ii}.

\subsection{Model defining systems and model Massey products}
\label{subsec:model-mp}

A model Massey product is a generalized Massey product that satisfies
some additional conditions, which guarantee that model Massey products
are an obstruction to formality.
In the definition of a model Massey product we assume that
$\mcm$ is a colimit of Hirsch extensions of dgas or cdgas, depending
on the context, with stages
\begin{equation}
\label{eq:mcm}
\begin{tikzcd}
0 \ar[r]
		& \mcm_1 \ar[r,  "i_{1}" ]
		&  \mcm_2 \ar[r,  "i_{2}" ]
		& \mcm_3 \ar[r, dashed]
		& \mcm_{n-1} \ar[r,  "i_{n-1}" ]
		& \mcm_n \ar[r, dashed] & \cdots ,
\end{tikzcd}
\end{equation}
where $\mcm_k$ is obtained from $\mcm_{k-1}$ by adjoining generators
$x_{k,j}$, $j\in J_k$; the generators $x_{1,j}$ of $\mcm_1$ are cocycles.  We
say that $x_{k,j}$ has \emph{stage} $k$, and we write $I_{\ge2}$ for the
two-sided ideal of $\mcm$ generated by the generators of stage $\ge2$.

\begin{definition}
\label{def:model-colimit}
A colimit of Hirsch extensions $\mcm$ as above is a \textit{model colimit of
Hirsch extensions} if
\begin{enumerate}[label=\textup{(\arabic*)}, itemsep=1pt]
\item \label{mc:1}
$dx_{k,j}\ne0$ for every generator $x_{k,j}$ of stage $k\ge2$, and
\item \label{mc:2}
$dx_{k,j}\in I_{\ge2}$ for every generator $x_{k,j}$ of stage $k\ge3$.
\end{enumerate}
\end{definition}

By condition~\ref{mc:1}, the cocycle generators of a model colimit of Hirsch
extensions, in the sense of Definition~\ref{def:gMp}, are exactly the
generators of $\mcm_1$.  Condition~\ref{mc:1} holds for the stages of a
$1$-minimal model, whose differential is injective on the span of the
generators of stage $\ge2$; without it, Lemma~\ref{lem:obs-q} below fails
(Remark~\ref{rem:model-cocycle-gens}).  Condition~\ref{mc:2} holds for the
stages of the $1$-minimal model of a cdga with zero differential
(Lemma~\ref{lem:graded-model}), but not for those of an arbitrary cdga: the
cdga $\Lambda(x_1,\dots,x_5,y,y',z)$ with generators of degree~$1$ and
$dx_i=0$, $dy=x_1x_2$, $dy'=x_2x_3$, $dz=yx_3+x_1y'-x_4x_5$ is its own
$1$-minimal model, and $dz\notin I_{\ge2}$ for every choice of the
generators.

\begin{lemma}
\label{lem:trivial-ext}
Let $\mcm$ be a model colimit of Hirsch extensions in
setting~\ref{i}, and let $H$ be a cdga with zero differential.
Then a morphism $f_1 \colon \mcm_1 \to H$ extends to a morphism
$f \colon \mcm \to H$ if and only if $f_1$ extends to a morphism
$f_2 \colon \mcm_2 \to H$.
Moreover, if there is an extension, then there is an extension $f$ with
the property that the $2$-sided ideal generated by the 
$x_{i,j}$ with $i \ge 2$ is contained in the kernel of $f$. 
\end{lemma}

\begin{proof}
Write $I$ for the two-sided ideal of $\mcm$ generated by the generators 
$x_{i,j}$ with $i \ge 2$.

The forward implication is immediate: if $f \colon \mcm \to H$ extends 
$f_1$, then the restriction of $f$ to $\mcm_2$ is a morphism 
$f_2 \colon \mcm_2 \to H$ that extends $f_1$.

For the converse, suppose $f_1$ extends to a morphism 
$f_2 \colon \mcm_2 \to H$. Since $\mcm$ is free on the generators 
$x_{i,j}$, there is a unique morphism of graded algebras 
$f \colon \mcm \to H$ determined on generators by
\[
f(x_{1,j}) = f_1(x_{1,j}) \quad (j\in J_1),  
\qquad 
f(x_{i,j}) = 0 \quad (i \ge 2).
\]
We claim $f$ is a morphism of differential graded algebras. As 
$d_H = 0$, this amounts to the identity $f \circ d = 0$. Now $f \circ d$ 
is an $f$-derivation: for $\omega, \omega' \in \mcm$,
\[
f\bigl(d(\omega\omega')\bigr)
= f\bigl( (d\omega)\,\omega' + (-1)^{|\omega|}\omega\,(d\omega') \bigr)
= f(d\omega)\,f(\omega') + (-1)^{|\omega|} f(\omega)\,f(d\omega'),
\]
so the two $f$-derivations $f \circ d$ and $0$ agree once they agree on 
the algebra generators of $\mcm$. It therefore suffices to verify 
$f(dx_{i,j}) = 0$ for all $i, j$. For $i = 1$ we have $dx_{1,j} = 0$. 
For $i = 2$, the Hirsch condition gives $dx_{2,j} \in \mcm_1$, and since 
$f$ and $f_1$ agree on $\mcm_1$ while $f_2$ extends $f_1$,
\[
f(dx_{2,j}) = f_1(dx_{2,j}) = f_2(dx_{2,j}) = d_H\, f_2(x_{2,j}) = 0 ,
\]
the third equality using that $f_2$ is a morphism. For $i \ge 3$, the 
model condition gives $dx_{i,j} \in I$; as $f$ vanishes on every generator 
$x_{k,\ell}$ with $k \ge 2$ and $\ker f$ is a two-sided ideal, it follows 
that $f(dx_{i,j}) = 0$. Hence $f \circ d = 0$ and $f$ is a morphism.

By construction $f$ restricts to $f_1$ on $\mcm_1$, so $f$ extends $f_1$. 
Finally, $f$ vanishes on each generator $x_{i,j}$ with $i \ge 2$, and 
$\ker f$ is a two-sided ideal, so $I \subseteq \ker f$; this proves the 
last assertion.
\end{proof}

The proof uses only that $\mcm$ is free as a graded algebra on its generators,
so it applies equally to the associative formal model of
\S\ref{subsec:assoc-model}.  In setting~\ref{ii} it breaks down: the algebra
generators of $\T_R(\bbX)=T(\mm)$ are all the binomial monomials $\zeta_I$
(\S\ref{subsec:tor-ii}), and
checking $f\circ d=0$ on $\bbX$ does not suffice unless $H$ is itself a
binomial cup-one dga; see Example~\ref{ex:trivial-ext-ii}.

Let $s = \{ a_{i,j}\}$ with $1\le i \le j\le n$ and $n \ge 3$, 
$(i,j) \ne (1,n)$, be a matric defining
system in a model colimit of Hirsch extensions
$\mcm$. Then $s$ is called a \textit{model defining system} if 
each strictly upper-triangular entry $a_{i,j}$ (that is, each $a_{i,j}$ with 
$i < j$) has all its entries in $I_{\ge2}$.

\begin{definition}
\label{def:model-mp}
Let $A$ be an object of $\mcc$.  A \textit{model Massey product} in $A$ is a
generalized Massey product $\la \mcm, \bs , \bar{f} \ra$ in the sense of
Definition~\ref{def:gMp} such that $\mcm$ is a model colimit of Hirsch
extensions and $\bs =\{s_1, \ldots , s_\ell\}$ consists of model defining
systems.  Thus $\bar f$ is a map defined on the generators of $\mcm_1$, the
model Massey product is defined in $A$ if there is a morphism
$f \colon \mcm \to A$ with $[f(x)]=\bar f(x)$ for every generator $x$ of
$\mcm_1$, and it is then the set of tuples
$\bigl([f(mc(s_1))], \ldots , [f(mc(s_\ell))]\bigr)$ for all such $f$.
\end{definition}

The next lemma shows that, in the stages of a $1$-minimal model in
setting~\ref{i}, model defining systems are plentiful: the entries 
above the diagonal may always be chosen
inside the ideal $I_{\ge2}$.

\begin{lemma}
\label{lem:model-choice}
Let $q=1$ and let $\mcm_n$ be the $n$th stage of a $1$-minimal model in
setting~\ref{i}, free on degree-$1$ generators $V_1\oplus\cdots\oplus V_n$ with $d(V_1)=0$ 
and $d(V_{k+1})\subseteq\mcm_k$, and write $V_{\ge2}=V_2\oplus\cdots\oplus V_n$.
Then $d(\mcm_n^1)=d(V_{\ge2})$; consequently, in constructing a defining system
by increasing $j-i$, each equation
$da_{i,j}=\sum_k\ov{a}_{i,k}a_{k+1,j}$ that is solvable in $\mcm_n^1$ is
solvable with $a_{i,j}$ having all entries in $V_{\ge2}$. A system so
constructed has every strictly upper-triangular entry in $I_{\ge2}$; hence, if
$\mcm_n$ is a model colimit of Hirsch extensions, it is a model defining
system as soon as its length is at least $3$.
\end{lemma}

\begin{proof}
Since $\mcm_n^1=V_1\oplus V_{\ge2}$ and $d$ vanishes on $V_1$, we have
$d(\mcm_n^1)=d(V_{\ge2})$. Hence if $\rho\in d(\mcm_n^1)$, then $\rho=da$ for
some $a$ with entries in $V_{\ge2}$. As $V_{\ge2}\subseteq I_{\ge2}$, the last
assertion follows from the definition of a model defining system.
\end{proof}

In setting~\ref{ii} the identity $\mcm_n^1=V_1\oplus V_{\ge2}$ fails, since
$\mcm_n^1=\T^1_R(\bbX)$ contains the binomial monomials, and so does the lemma:
in the second stage of the Heisenberg model every model defining system has
Massey cocycle zero (Example~\ref{ex:heis-strict}).

\begin{remark}
\label{rem:n-equals-one}
For $n=1$ the conclusion of Lemma~\ref{lem:model-choice} is vacuous, since
$I_{\ge2}=0$ in $\mcm_1$, so that every model defining system in $\mcm_1$ has
Massey cocycle zero.
This is a genuine boundary case: in $\mcm_1$ the nonzero classes of
$H^2(\mcm_1)$ are realized as Massey cocycle classes only by defining systems
with a nonzero entry above the diagonal, necessarily in $V_1$.
\end{remark}

\begin{remark}
\label{rem:model-rigid}
Lemmas~\ref{lem:pad} and \ref{lem:decomposables} do not transfer to
\emph{model} defining systems: the entry $a_{2,3}=b$ of
Lemma~\ref{lem:decomposables} lies in $V_1$ when $q=1$, and padding demotes
$a_{1,1}$ to the slot $(1,2)$, in both cases leaving $I_{\ge2}$.  More is
true.  Let $q=1$ and let $s'$ be a model defining system in $\mcm_n$, with
entries of degree~$1$ and with $a_{1,1}'=0$.  Then
$da_{1,2}'=\ov{a}_{1,1}'a_{2,2}'=0$, so $a_{1,2}'$ is a degree-$1$ cocycle in
$I_{\ge2}\cap\mcm_n^1=V_{\ge2}$, on which $d$ is
injective by minimality; hence $a_{1,2}'=0$, inductively the whole first row
vanishes, and $mc(s')=0$.  Since padding begins with a zero diagonal entry,
model defining systems have rigid length: the length realizing a class cannot
be raised at will.  For $q=1$ and the weight-graded model of
Lemma~\ref{lem:graded-model}, Theorem~\ref{thm:span-model} identifies that
length: it is $n+1$ for the classes in $\ker H^2(\rho_n)$.
\end{remark}

\subsection{Model Massey products as obstructions to $q$-formality}
\label{subsec:obs-q}

A model Massey product can fail to be defined for a reason that has nothing
to do with formality.  We say that a model Massey product
$\la\mcm,\bs,\ov{f}\ra$ in $A$ is \emph{admissible} if there is a morphism
$\mcm_2\to A$ lying over $\ov{f}$.  A model Massey product that is defined in
$A$ is admissible, since a morphism $\mcm\to A$ lying over $\ov{f}$ restricts
to one on $\mcm_2$.  In setting~\ref{i}, the map $\ov{f}$ extends uniquely to
a morphism of graded algebras $\mcm_1\to H^\ast(A)$, again denoted by
$\ov{f}$, and $\la\mcm,\bs,\ov{f}\ra$ is admissible if and only if
$\ov{f}(dx)=0$ for every generator $x$ of stage~$2$: if
$f_1\colon\mcm_1\to A$ is a morphism lying over $\ov{f}$, then $\ov{f}(dx)$
is the class of the cocycle $f_1(dx)$, and $f_1$ extends to $\mcm_2$ exactly
when these classes vanish.

For example, let $A$ be a cdga, let $u_1,\dots,u_n$ be classes of positive
degree in $H^\ast(A)$, with $n\ge3$, and let $\mcm$ be the free cdga on
generators $x_{i,j}$, for $1\le i\le j\le n$ and $(i,j)\ne(1,n)$, of degree
$\sum_{k=i}^{j}\abs{u_k}-(j-i)$ and stage $j-i+1$, with
$dx_{i,j}=\sum_{k=i}^{j-1}\ov{x}_{i,k}\,x_{k+1,j}$, where
$\ov{x}=(-1)^{1+\abs{x}}x$.  Then $\mcm$ is a model colimit of Hirsch
extensions, $s=\{x_{i,j}\}$ is a model defining system in it, and a morphism
$\mcm\to A$ lying over the map $\ov{f}$ given by $\ov{f}(x_{i,i})=u_i$ is the
same as a defining system for $\la u_1,\dots,u_n\ra$.  So the usual Massey
product $\la u_1,\dots,u_n\ra$ of Definition~\ref{def:Mp} is the model Massey
product $\la\mcm,\{s\},\ov{f}\ra$, and it is admissible if and only if
$u_iu_{i+1}=0$ for $1\le i<n$.

The following lemma shows that, in a $q$-formal cdga over a field of
characteristic zero, admissibility is the only obstruction to a model Massey
product being defined, and that model Massey products are an obstruction to
$q$-formality.  The counterpart of the second assertion in setting~\ref{ii}
is Theorem~\ref{thm:formal-ii}\ref{Dii:1}.

\begin{lemma}
\label{lem:obs-q}
Let $q\in\{1,2,\dots,\infty\}$, let $A$ be a $q$-formal cdga over a field of
characteristic zero, and let $\la\mcm,\bs,\ov{f}\ra$ be a model Massey
product in $A$ with $\mcm$ generated in degrees at most $q$.
\begin{enumerate}[label=\textup{(\arabic*)}, itemsep=2pt]
\item \label{obs:1}
The product $\la\mcm,\bs,\ov{f}\ra$ is defined in $A$ if and only if it is
admissible.
\item \label{obs:2}
If $\la\mcm,\bs,\ov{f}\ra$ is defined in $A$ and its Massey cocycles have
degree at most $q+1$, then it contains zero.
\end{enumerate}
In particular, if $A$ is formal, then every admissible model Massey product
in $A$ is defined and contains zero; and if $A$ is $1$-formal, then every
model Massey product $\la\mcm,\bs,\ov{f}\ra$ that is defined in $A$, with
$\mcm$ generated in degree one and with Massey cocycles of degree $2$,
contains zero.
\end{lemma}

\begin{proof}
Write $I$ for the two-sided ideal of $\mcm$ generated by the generators
$x_{i,j}$ with $i\ge2$, and put $H\coloneqq (H^\ast(A),0)$.  Since $A$ is
$q$-formal, there is a zig-zag of $q$-quasi-isomorphisms connecting $A$ to
$H$.  Let $\mcm'$ be $\mcm$ or $\mcm_2$.  Both are generated in degrees at
most $q$, and they have the same cocycle generators, the generators of
$\mcm_1$, by condition~\ref{mc:1} of Definition~\ref{def:model-colimit}.  By
Lemma~\ref{lem:qquasi}, each arrow $\rho$ of the zig-zag carries a generalized
Massey product carried by $\mcm'$ at one of its ends to the corresponding
product at the other end, the map on cocycle generators being composed with
$H^\ast(\rho)$ or with its inverse, which exists in the degrees of these
generators: one of the two products is defined if and only if the other is,
and $H^\ast(\rho)$ maps the value set at the source of $\rho$ onto the value
set at its target.  Write $\ov{f}'$ for the map on cocycle generators so
obtained at $H$.  (For the scope of this reduction in setting~\ref{ii}, see
Remark~\ref{rem:obs-scope}.)

\ref{obs:1}  A product that is defined is admissible, as noted above.
Conversely, suppose that there is a morphism $\mcm_2\to A$ lying over
$\ov{f}$.  By the first paragraph, applied to $\mcm'=\mcm_2$, there is a
morphism $g_2\colon\mcm_2\to H$ lying over $\ov{f}'$.  By
Lemma~\ref{lem:trivial-ext}, the restriction of $g_2$ to $\mcm_1$ extends to
a morphism $\wdt{g}\colon\mcm\to H$ with $I\subseteq\ker\wdt{g}$.  As
$\wdt{g}$ and $g_2$ agree on $\mcm_1$, which contains all the cocycle
generators of $\mcm$, the morphism $\wdt{g}$ again lies over $\ov{f}'$.  By
the first paragraph, applied to $\mcm'=\mcm$, the product
$\la\mcm,\bs,\ov{f}\ra$ is defined in $A$.

\ref{obs:2}  Suppose that $\la\mcm,\bs,\ov{f}\ra$ is defined in $A$, write
$\bs=\{s_1,\dots,s_\ell\}$, and let $\wdt{g}\colon\mcm\to H$ be the morphism
constructed in the proof of~\ref{obs:1}.
Fix $i$ and set $n=n_i\ge3$, the length of $s_i$. By definition
$mc(s_i)=\sum_{k=1}^{n-1}\ov{a}_{1,k}\,a_{k+1,n}$. For each $k$ with $1\le
k\le n-1$, at least one of the factors $a_{1,k}$, $a_{k+1,n}$ is a strictly
upper-triangular entry of $s_i$: the first is diagonal only for $k=1$, the
second only for $k=n-1$, and these indices differ because $n\ge3$. Since
$s_i$ is a model defining system, every strictly upper-triangular entry lies
in $I$; as $I$ is an ideal, each term $\ov{a}_{1,k}\,a_{k+1,n}$ lies in $I$,
whence $mc(s_i)\in I\subseteq\ker\wdt{g}$. Therefore $\wdt{g}(mc(s_i))=0$ for
every $i$, so the zero tuple is a value of the product
$\la\mcm,\bs,\ov{f}'\ra$ in $H$.  The Massey cocycles have degree at most
$q+1$, and each $H^\ast(\rho)$ is injective in degrees at most $q+1$ and sends
the zero tuple to the zero tuple; so, by the first paragraph, the product at
one end of an arrow contains zero if and only if the product at the other end
does.  Hence $\la\mcm,\bs,\ov{f}\ra$ contains zero in $A$.

The two ``in particular'' assertions are the cases $q=\infty$ and $q=1$.
\end{proof}

\begin{remark}
\label{rem:model-cocycle-gens}
Condition~\ref{mc:1} of Definition~\ref{def:model-colimit} cannot be omitted
from Lemma~\ref{lem:obs-q}.  Let $H=H^\ast(T^2;\Q)=\Lambda(u,v)$, with zero
differential, which is formal, and let $\mcm=\Lambda(x,z)$ with $x$ of stage
$1$ and $z$ of stage $2$, both of degree $1$, and $dx=dz=0$; condition
\ref{mc:2} is vacuous.  The system $s$ of length $3$ with diagonal $(0,0,x)$,
$a_{1,2}=z$ and $a_{2,3}=0$ satisfies the defining-system equations, its
strictly upper-triangular entries lie in $I_{\ge2}$, and $mc(s)=zx$.  With
$\bar f(x)=u$ and $\bar f(z)=v$, every morphism $\mcm\to H$ lying over $\bar f$
is the one sending $x\mapsto u$, $z\mapsto v$, so
$\la\mcm,\{s\},\bar f\ra=\{vu\}$ does not contain zero.
\end{remark}

\begin{remark}
\label{rem:obs-bt}
For $q=\infty$ in setting~\ref{i}, Lemma~\ref{lem:obs-q}\ref{obs:2} is
\cite[Thm.~4(b)]{Babenko-Taimanov}, proved there for usual and matric
products.  For those products part~\ref{obs:1} is implicit in that proof:
defining systems lift through quasi-isomorphisms, by the proof of
\cite[Thm.~1.5]{May-1969}, and over $(H^\ast(A),0)$ the defining system with
zero entries above the diagonal will do.  Part~(a) of
\cite[Thm.~4]{Babenko-Taimanov} asserts more, that every curvature class in
the sense of Remark~\ref{rem:maurer-cartan} lies in $H^+(A)\cdot H^+(A)$.  As
those classes are themselves Massey cocycle classes
(Lemma~\ref{lem:decomposables}), it is the weaker statement that
Theorem~\ref{thm:D} reverses for $q=1$, and \cite[Thm.~C]{Porter-Suciu-sc}
for simply connected $A$.
\end{remark}

\begin{remark}
\label{rem:obs-scope}
In setting~\ref{i} the proof applies for all $q\in\{1,\dots,\infty\}$.  In
setting~\ref{ii}, which is considered only for $q=1$ (\S\ref{subsec:settings}),
it does not apply as it stands: the reduction to $(H^\ast(A),0)$ presupposes
that this is an object of setting~\ref{ii}, which by
Proposition~\ref{prop:degenerate} forces trivial products on degree-one
classes when $R=\Z$ or $\F_p$ with $p$ odd.  Nor
can the zero cup-one product be used: it is never binomial, since
$\binom{h}{2}=-h/2$ over $\Z$ for $h$ primitive, and $h^p=0\ne h$ over $\F_p$.
With $1$-formality taken in the sense of Definition~\ref{def:1formal-ii}, the
counterpart in setting~\ref{ii} is Theorem~\ref{thm:formal-ii}\ref{Dii:1}.
\end{remark}

The following example shows that not all generalized Massey products
are an obstruction to formality.

\begin{example}
\label{ex:notzero}
Let $H$ be the cdga over $\Q$ with differential equal
to zero, where
$H^1$ has basis $x_1, x_2, x_3$, 
$H^2$ has basis $x_1 \wedge x_3, x_2 \wedge x_3$, and
$H^i = 0$ for $i\ge 3$.
Let $\mcm = \Lambda_{\Q}(a_1, a_2, a_3, a_{12})$
with $da_i=0$ and $da_{12}=a_1 \wedge a_2$. 
Let $s_1$ and $s_2$ be the following defining systems 
\[
s_1 = 
\begin{array}{c c c}
a_1 	& 0 \\
		& a_1	& a_{12}+ a_3\\
		& 		& a_2
\end{array}
\qquad\text{and}\qquad
s_2 = 
\begin{array}{c c c}
a_1 	& a_{12} \\
		& a_2	& 0\\
		& 		& a_2
\end{array}
\]
Let $\bar{f}$ be given on the cocycle generators of $\mcm$ by
$a_i \mapsto x_i$ for $i=1,2,3$.
Then $\la \mcm, \{s_1,s_2 \}, \bar{f} \ra$ is defined in $H$ and does not
contain zero.

Indeed, since $x_1x_2=0$ in $H$, the cdga morphisms $f\colon\mcm\to H$ with
$f(a_i)=x_i$ for $i=1,2,3$ are given by
$f(a_{12})=\alpha_1x_1+\alpha_2x_2+\alpha_3x_3$, with
$\alpha_1,\alpha_2,\alpha_3\in\Q$ arbitrary; so the product is defined.  As
also $x_1x_1=x_2x_2=0$,
\[
f(mc(s_1))=f(a_1a_{12}+a_1a_3)=(\alpha_3+1)\,x_1x_3 ,\qquad
f(mc(s_2))=f(a_{12}a_2)=-\alpha_3\,x_2x_3 .
\]
The first vanishes only if $\alpha_3=-1$, and the second only if
$\alpha_3=0$, so no pair $\bigl([f(mc(s_1))], [f(mc(s_2))]\bigr)$ is $(0,0)$.
\end{example}

Here $\mcm$ is a model colimit of Hirsch extensions, but $s_1$ is not a model
defining system, since its entry $a_{12}+a_3$ does not lie in $I_{\ge2}$.

Lemma~\ref{lem:obs-q} is used in Proposition~\ref{prop:non1formalQ} to
detect non-$1$-formality of a cdga over $\Q$ in which the corresponding usual
Massey triple products contain zero, and in
\cite[\S8]{Porter-Suciu-sc} to detect nonformality of a
simply connected one.  Examples in which generalized Massey triple products, 
with smaller indeterminacy than the corresponding usual products, separate
nilpotent quotients of fundamental groups are in \cite{Porter-Suciu-gmp}.

\subsection{The model spanning statement and the weight-graded model}
\label{subsec:graded-model}

We turn to \eqref{q2}, for $q=1$.

\begin{remark}
\label{rem:rdp-program}
The proofs of Theorems~\ref{thm:D} and~\ref{thm:E} follow a common strategy.
One shows that the stages $\mcm_n$ of the $1$-minimal model of $H^\ast(A)$ are
model colimits of Hirsch extensions and that the classes used in passing from
$\mcm_n$ to $\mcm_{n+1}$ are Massey cocycle classes of model defining systems.
If every model Massey product that is defined in $A$, with Massey cocycles of
degree $2$, contains zero, this provides, stage by stage, morphisms
$\mcm_n\to A$
inducing the identity on $H^1$ and with the same kernel on $H^2$ as the
structural morphisms to $H^\ast(A)$, and these are assembled on the colimit.
In setting~\ref{ii} the associative formal model of $H^\ast(A)$ takes the
place of its $1$-minimal model (\S\ref{sect:formality-ii}); for simply
connected cdgas, the truncated bigraded model does
\cite[\S7]{Porter-Suciu-sc}.
\end{remark}

Recall the submodules $\mathcal{S}^{q+1}_m(\mcm)\subseteq H^{q+1}(\mcm)$ of
Lemma~\ref{lem:massey-submodule}, and write
$\mathcal{S}^{q+1,\mathrm{mod}}_m(\mcm)$ for the subset obtained by restricting
to model defining systems, which is again a submodule, by the same proof.

\begin{definition}
\label{def:span}
Let $q\ge1$.  For a model colimit of Hirsch extensions $\mcm_n$ together with a
structural morphism $\rho_n\colon\mcm_n\to A$, say that the pair
\emph{satisfies $\Span_m^{q,\mathrm{mod}}$} if
$\mathcal{S}^{q+1,\mathrm{mod}}_m(\mcm_n)\supseteq\ker H^{q+1}(\rho_n)$, that
is, if the classes of the model defining systems of length $m$ in $\mcm_n$
span the subgroup that determines the Hirsch extension from $\mcm_n$ to
$\mcm_{n+1}$.
\end{definition}

\begin{remark}
\label{rem:model-span-bound}
The model version has to be taken relative to $\ker H^{q+1}(\rho_n)$, and not
as the assertion that model defining systems span all of $H^{q+1}(\mcm_n)$:
the latter fails as soon as the cup product on $H^1$ is nonzero.  Indeed, take
$q=1$ and let $\mcm_2$ be the second stage of a $1$-minimal model in
setting~\ref{i}.  Assigning
weight $k$ to $V_k$ makes $d$ weight-preserving on $\mcm_2$, since
$d(V_2)\subseteq\Lambda^2V_1$, so $H^2(\mcm_2)$ splits as
$H^2(\mcm_2)_{(2)}\oplus H^2(\mcm_2)_{(3)}$
(Lemma~\ref{lem:graded-model}\ref{gm:3} below), with
$H^2(\mcm_2)_{(2)}=\Lambda^2V_1/K_1\cong\im\bigl(\Lambda^2H^1\to H^2(A)\bigr)$,
where $K_1=d(V_2)$ is the kernel of the cup product
$\Lambda^2H^1(A)\to H^2(A)$.
On the other hand, for a model defining system of length $m\ge3$ every term
$\ov{a}_{1,k}a_{k+1,m}$ of $mc(s)$ has a strictly upper-triangular factor, as
in the proof of Lemma~\ref{lem:obs-q}, so $mc(s)\in I_{\ge2}$; and every
element of $I_{\ge2}\cap\mcm_2^2$ has weight at least $3$.  Hence
$\mathcal{S}^{2,\mathrm{mod}}_m(\mcm_2)\subseteq H^2(\mcm_2)_{(3)}$, which is a
proper subgroup of $H^2(\mcm_2)$ whenever the cup product is nonzero.
\end{remark}

\begin{remark}
\label{rem:model-reduction}
The defining systems of \S\ref{sect:tor} realizing the plain spanning
statement need not be model defining systems, and Lemma~\ref{lem:model-choice}
does not by itself produce model ones, since later equations depend on earlier
choices.  The model form is proved in \S\ref{subsec:weight-ii}, in the
weight-graded situation of Lemma~\ref{lem:graded-model} below; in
setting~\ref{ii}, where even Lemma~\ref{lem:model-choice} fails
(Example~\ref{ex:heis-strict}), \S\ref{sect:formality-ii} takes the model
defining systems in auxiliary colimits instead.
\end{remark}

The gain in Remark~\ref{rem:rdp-program} is that the spanning statement is
needed only for the minimal model of $H^\ast(A)$, and not for that of $A$.
Over an object with zero differential the model carries an internal grading
that is unavailable in general, and this is what the next lemma records; note
that the differential of a $1$-minimal model of an arbitrary $A$ need not be
weight homogeneous, as the cdga following Definition~\ref{def:model-colimit}
shows.

\begin{lemma}
\label{lem:graded-model}
Let $q=1$, let $H$ be a cdga with zero differential over a field $\k$ of
characteristic zero, with $H^0=\k$, and let $\mcm_n$ be the $n$th stage of the
$1$-minimal model of $H$, with $n\ge2$.  Then $\mcm_n$ may be constructed so
that the following hold.
\begin{enumerate}[label=\textup{(\arabic*)}, itemsep=1.5pt]
\item
\label{gm:1}
$\mcm_n$ carries a weight grading preserved by $d$, with $V_k$ concentrated
in weight $k$ for $1\le k\le n$.
\item
\label{gm:2}
There is a structural morphism $\rho_n\colon\mcm_n\to H$ with
$I_{\ge2}\subseteq\ker\rho_n$.
\item
\label{gm:3}
$H^2(\mcm_n)$ is concentrated in weights $2$ and $n+1$, and, for such a
$\rho_n$, $\ker H^2(\rho_n)=H^2(\mcm_n)_{(n+1)}$; this is precisely the set of
classes admitting a representative in $I_{\ge2}$.
\item
\label{gm:4}
$\mcm_n$ is a model colimit of Hirsch extensions, and
$\mathcal{S}^{2,\mathrm{mod}}_m(\mcm_n)\subseteq\ker H^2(\rho_n)$ for every
$m\ge3$.
\end{enumerate}
\end{lemma}

\begin{proof}
We construct $\mcm_k$ and $\rho_k$ together, by induction on $k\ge1$, so that
\ref{gm:1} holds for $\mcm_k$, the differential is injective on
$V_{\ge2}=V_2\oplus\cdots\oplus V_k$, and $H^2(\mcm_k)$ is concentrated in
weights $2$ and $k+1$.  Put $\mcm_1=\Lambda V_1$ with $V_1=H^1$ of weight $1$
and $d=0$, and let $\rho_1\colon\mcm_1\to H$ be the identity on $V_1$; then
$H^2(\mcm_1)=\Lambda^2V_1$ has weight $2$, and $\ker H^2(\rho_1)=K_1$, the
kernel of the cup product $\Lambda^2H^1\to H^2$.

Suppose $\mcm_k$ is constructed, and let $k\ge2$.  Every element of
$\mcm_k^2$ of weight $\ge3$ is a sum of monomials in which some factor has
weight $\ge2$, hence lies in $I_{\ge2}$.  In particular
$d(V_j)\subseteq I_{\ge2}$ for $3\le j\le k$, so that $\mcm_k$ is a model
colimit of Hirsch extensions.  Since $d_H=0$ and $\rho_1$ extends to
$\mcm_2$, Lemma~\ref{lem:trivial-ext} provides an extension
$\rho_k\colon\mcm_k\to H$ of $\rho_1$ with $I_{\ge2}\subseteq\ker\rho_k$; as
$H^{i}(\rho_1)$ is an isomorphism for $i=0,1$, it is a structural morphism.
This is \ref{gm:2}.  By \ref{gm:2}, $H^2(\rho_k)$ vanishes on the classes of
weight $\ge3$.  On the weight-$2$ part, $H^2(\mcm_k)_{(2)}=\Lambda^2V_1/K_1$,
since $V_2$ is the weight-$2$ part of $\mcm_k^1$ and $d(V_2)=K_1$, and
$H^2(\rho_k)$ is the induced injection $\im(\cup)\hookrightarrow H^2$.  Hence
$\ker H^2(\rho_k)=H^2(\mcm_k)_{(k+1)}$, and this is the set of classes
admitting a representative in $I_{\ge2}$: the inclusion $\supseteq$ follows
from \ref{gm:2}, and $\subseteq$ holds because a cocycle of weight $\ge3$ lies
in $I_{\ge2}$.

Now let $k\ge1$, and adjoin $V_{k+1}\cong\ker H^2(\rho_k)$ in weight $k+1$,
the differential sending a basis $(u_l)$ of $V_{k+1}$ to weight-homogeneous
cocycles that represent a basis of $\ker H^2(\rho_k)$; for $k=1$, $d|_{V_2}$
is the inclusion $K_1\subseteq\Lambda^2V_1$.  Then $d$ remains
weight-preserving and injective on $V_{\ge2}$, and it remains to show that
$H^2(\mcm_{k+1})$ is concentrated in weights $2$ and $k+2$.  Write a cochain
$\omega\in\mcm_{k+1}^2$ as
\[
\omega=\omega_0+\sum_l a_l\,u_l+\sum_{l<l'}c_{l,l'}\,u_lu_{l'} ,
\qquad \omega_0\in\mcm_k^2,\ \ a_l\in\mcm_k^1,\ \ c_{l,l'}\in\k .
\]
The component of $d\omega$ in $\mcm_k^2\ot V_{k+1}$ is
$\sum_l\bigl(da_l+\sum_{l'<l}c_{l',l}\,du_{l'}
-\sum_{l'>l}c_{l,l'}\,du_{l'}\bigr)u_l$.  If $\omega$ is a cocycle, then, the
classes $[du_l]$ being linearly independent in $H^2(\mcm_k)$, all the
$c_{l,l'}$ vanish and $da_l=0$, so that $a_l\in Z^1(\mcm_k)=V_1$.  If moreover
$\omega$ is weight homogeneous, of weight $w\ne k+2$, then all the $a_l$
vanish, since $a_lu_l$ has weight $k+2$; so $\omega=\omega_0$ is a cocycle of
$\mcm_k$.  Its class in $H^2(\mcm_k)$ is zero unless $w=2$ or $w=k+1$; and if
$w=k+1\ge3$, that class lies in $\ker H^2(\rho_k)$, so that $\omega$ is a
coboundary in $\mcm_{k+1}$.  This completes the induction, and proves
\ref{gm:1} and \ref{gm:3}.

Finally, if $s$ is a model defining system of length $m\ge3$ in $\mcm_n$,
then each term $\ov{a}_{1,k}a_{k+1,m}$ of $mc(s)$ has a strictly
upper-triangular factor, so $mc(s)\in I_{\ge2}$ and
$[mc(s)]\in\ker H^2(\rho_n)$ by \ref{gm:2}.  This is \ref{gm:4}.
\end{proof}

\begin{remark}
\label{rem:mod-vanish}
Part~\ref{gm:4} explains why the model version of the spanning statement is
the right one to aim at: over $H$ every model Massey product that is defined
contains zero, which is Lemma~\ref{lem:obs-q} for the formal object $H$, and
what
Remark~\ref{rem:rdp-program} asks for is the reverse inclusion
$\ker H^2(\rho_n)\subseteq\mathcal{S}^{2,\mathrm{mod}}_m(\mcm_n)$, that is,
$\Span_m^{1,\mathrm{mod}}$ in the sense of Definition~\ref{def:span}; it is
proved in Theorem~\ref{thm:span-model}, with $m=n+1$.
\end{remark}

\section{The spanning statement for \texorpdfstring{$q=1$}{q=1}}
\label{sect:tor}

In this section we prove Theorems~\ref{thm:B} and~\ref{thm:C}.  In every case
the defining systems are read off a resolution of the ground ring by a single
lemma (\S\ref{subsec:reading}).  For degree-one Hirsch towers the resolution
is built along the tower out of divided powers (\S\ref{subsec:dp-resolution}),
over an arbitrary commutative ring; for a tensor algebra, which is the
underlying algebra of a colimit of Hirsch extensions in setting~\ref{ii}, it is
the mapping cone of the inclusion of the augmentation ideal, which is free
(\S\S\ref{subsec:tor-ii}--\ref{subsec:weight-ii}).  The same resolutions show
that the differential torsion products of Gugenheim and May
\cite{Gugenheim-May} vanish in positive degrees.  When the object is weight
graded, the resolutions can be chosen weight homogeneous, and positions given
by the weight produce defining systems whose length is the weight of the
class; in the $1$-minimal model of a cdga with zero differential these are
model defining systems (\S\ref{subsec:weight-ii}), which is what the proof of
Theorem~\ref{thm:D} needs.

\subsection{Differential torsion products}
\label{subsec:bar-tor}

Throughout this section $\mcm$ is a degree-one Hirsch tower over a
commutative ring $R$ (Definition~\ref{def:one-tower}) or a colimit of Hirsch
extensions in setting~\ref{ii}, with $\mcm^0=R$, augmentation
$\varepsilon\colon\mcm\to R$, and augmentation ideal $I\mcm=\mcm^{>0}$.  Then
$\mcm$ is free as a graded $R$-module: for a degree-one Hirsch tower because
it is $R$-free on the exterior monomials in a basis of its generators, and
in setting~\ref{ii} because $\T_R(\bbX)$ is $R$-free on the monomials in the
$\zeta_I$.  The definitions of \S\ref{subsec:submodules} apply verbatim to
such $\mcm$.

For a differential graded left $\mcm$-module $N$ put
\begin{equation}
\label{eq:bar}
B(R,\mcm,N)=\bigoplus_{s\ge0} (I\mcm)^{\ot s}\ot N ,
\end{equation}
writing a homogeneous element of the $s$-th summand as $[u_1|\cdots|u_s]\ot n$
and grading it by
\begin{equation}
\label{eq:bardeg}
\bigl|\,[u_1|\cdots|u_s]\ot n\,\bigr| = \sum_{i=1}^{s}\abs{u_i}-s+\abs{n} .
\end{equation}
Setting $e_i=\sum_{k<i}(\abs{u_k}-1)$, the differential is
$d=d_{\mathrm{int}}+d_{\mathrm{bar}}$ with
\begin{align}
\label{eq:dint}
d_{\mathrm{int}}[u_1|\cdots|u_s]\ot n
&=\sum_{i=1}^{s}(-1)^{e_i}[u_1|\cdots|du_i|\cdots|u_s]\ot n
 +(-1)^{e_{s+1}}[u_1|\cdots|u_s]\ot dn ,\\
\label{eq:dbar}
d_{\mathrm{bar}}[u_1|\cdots|u_s]\ot n
&=\sum_{i=1}^{s-1}(-1)^{e_{i+1}}[u_1|\cdots|u_iu_{i+1}|\cdots|u_s]\ot n
 +(-1)^{e_{s+1}}[u_1|\cdots|u_{s-1}]\ot u_sn .
\end{align}
Both raise \eqref{eq:bardeg} by one.  We write
\begin{equation}
\label{eq:tor}
\tor^{\mcm,j}(R,N)=H^{j}\bigl(B(R,\mcm,N)\bigr) ,\qquad j\ge0 ,
\end{equation}
for the differential torsion products of Gugenheim and May
\cite[Cor.~A.9]{Gugenheim-May}.

Two facts will be used.  First, $\tor^{\mcm}(R,-)$
carries a short exact sequence of differential graded $\mcm$-modules to a long
exact sequence; this is immediate from \eqref{eq:bar}, since $(I\mcm)^{\ot s}$
is $R$-free and the sequence of bar complexes is therefore short exact.  It
will be applied to the short exact sequence of differential graded
$\mcm$-modules
\begin{equation}
\label{eq:ses}
\begin{tikzcd}[column sep=20pt]
0\ar[r]& I\mcm \ar[r]& \mcm\ar[r, "\varepsilon"]& R\ar[r]& 0 .
 \end{tikzcd}
\end{equation}
Second, if $N$ is semifree then the natural map
\begin{equation}
\label{eq:lambda}
\lambda\colon \tor^{\mcm}(R,N)\longrightarrow H\bigl(R\ot_{\mcm}N\bigr)
\end{equation}
is an isomorphism.
Recall that $N$ is \emph{semifree} if it admits an
exhaustive increasing filtration by differential graded submodules, indexed by
a well-ordered set, whose successive quotients are free $\mcm$-modules on
bases of cycles.  To see that $\lambda$ is an isomorphism, note that it is
induced by
$\varepsilon\ot1\colon B(R,\mcm,\mcm)\ot_{\mcm}N=B(R,\mcm,N)\to R\ot_{\mcm}N$,
where the augmentation $\varepsilon\colon B(R,\mcm,\mcm)\to R$ is a morphism of
right differential graded $\mcm$-modules and an $R$-linear homotopy
equivalence \cite[Lem.~A.8]{Gugenheim-May}.  Its mapping cone $C$ is therefore
acyclic, and since $C\ot_{\mcm}N$ is the mapping cone of $\varepsilon\ot1$, it
suffices to show that $C\ot_{\mcm}N$ is acyclic.  Let $\{N_\alpha\}$ be a
semifree filtration, and put $N_{<\alpha}=\bigcup_{\beta<\alpha}N_\beta$.
Then $N_\alpha/N_{<\alpha}\cong\mcm\ot V_\alpha$, with $V_\alpha$ a free
graded $R$-module with zero differential, so that
$C\ot_{\mcm}(N_\alpha/N_{<\alpha})\cong C\ot V_\alpha$ is acyclic; and since
$N_\alpha/N_{<\alpha}$ is free as a graded $\mcm$-module, the sequence
$0\to C\ot_{\mcm}N_{<\alpha}\to C\ot_{\mcm}N_\alpha\to C\ot V_\alpha\to0$ is
exact.  As $C\ot_{\mcm}-$ and homology commute with directed unions,
transfinite induction shows that each $C\ot_{\mcm}N_\alpha$, and hence
$C\ot_{\mcm}N$, is acyclic.  In particular $\tor^{\mcm,j}(R,\mcm)=R$ for $j=0$
and $0$ otherwise.

\begin{remark}
\label{rem:tor-criterion-sc}
A cocycle $\omega\in Z^{q+1}(\mcm)$ gives a cycle $[\omega]$ of $B(R,\mcm,R)$
of total degree $q$, whence a map
$\beta\colon H^{q+1}(\mcm)\to\tor^{\mcm,q}(R,R)$, which is, up to sign, the
suspension of \cite[Def.~3.7]{Gugenheim-May}.  When $R$ has a distinguished
resolution by countably generated free modules, in the sense of
\cite{Gugenheim-May}, $\ker\beta$ is the set of classes that are decomposable
as matric Massey products, the interior entries of a defining system being
allowed to have degree zero \cite[Cor.~5.13]{Gugenheim-May}.  With the
defining systems of Definition~\ref{def:matricMp}, Massey cocycle classes lie
in $\ker\beta$, and for simply connected cdgas, for which $\tor$ need not
vanish, every class in $\ker\beta$ is one \cite[Thm.~A]{Porter-Suciu-sc}.  For
the $\mcm$ of Theorem~\ref{thm:B}, the vanishing proved below makes $\beta$
zero; the realization statements are proved directly, by defining systems all
of whose entries have degree one.
\end{remark}

\subsection{Reading defining systems off resolutions}
\label{subsec:reading}

In this subsection $\mcm$ is a dga over $R$, not necessarily graded
commutative, with $\mcm^0=R$, and modules are right differential graded
$\mcm$-modules.  Let $X=W\ot\mcm$, where $W$ is a graded $R$-module, free on
a basis $B$ of homogeneous elements, and the differential satisfies
$D(w\ot u)=D(w\ot1)\,u+(-1)^{\abs{w}}w\ot du$; for $w\in B$ put
$\ov{w}=(-1)^{1+\abs{w}}w$.  We assume:
\begin{enumerate}[label=\textup{(R\arabic*)}, ref=\textup{(R\arabic*)}, itemsep=1pt]
\item\label{r:1}
$B$ contains an element $1$ of degree $0$, with $D(1\ot1)=0$;
\item\label{r:2}
for every $w\in B$, $D(w\ot1)=\sum_{w'\in B}\ov{w}'\ot a_{w',w}$, a finite
sum, with $a_{w',w}\in I\mcm$ homogeneous of degree $\abs{w}+1-\abs{w'}$.
\end{enumerate}

\begin{lemma}
\label{lem:reading}
Let $q\ge1$, let $\omega\in Z^{q+1}(\mcm)$, and let
$\xi=\sum_{w\in B}\ov{w}\ot c_w\in W\ot I\mcm$, with $c_w$ homogeneous of
degree $q-\abs{w}$, satisfy $D\xi=1\ot\omega$.  Let $S\subseteq B$ be a
finite set that contains $1$ and every $w$ with $c_w\ne0$, and such that
$w\in S$ and $a_{w',w}\ne0$ imply $w'\in S$.  Let $m\ge3$ and let
$\pi\colon S\to\{0,1,\dots,m-1\}$ be a function with $\pi^{-1}(0)=\{1\}$ and
\begin{equation}
\label{eq:position}
a_{w',w}\ne0\ \Longrightarrow\ \pi(w')<\pi(w)\qquad(w,w'\in S).
\end{equation}
Put $J_0=\{1\}$, $J_k=\pi^{-1}(k)$ for $1\le k\le m-1$, replaced by a single
index with zero rows and columns if it is empty, and $J_m=\{\star\}$; give
$w\in J_k$, $k<m$, the degree $\delta_k(w)=\abs{w}+k$, a dummy index the
degree $k$, and $\star$ the degree $\delta_m(\star)=q+m-1$.  Define
\[
a_{i,j}=\bigl(a_{w',w}\bigr)_{w'\in J_{i-1},\,w\in J_j}\ \ (1\le i\le j\le m-1),
\qquad
a_{i,m}=\bigl(c_{w'}\bigr)_{w'\in J_{i-1}}\ \ (2\le i\le m).
\]
Then $s=\{a_{i,j}\}$ is a matric defining system in $\mcm$ of length $m$ with
$p_0=p_m=1$, and $mc(s)=\omega+dc_1$.
\end{lemma}

\begin{proof}
\emph{The relations.}  Since $\ov{w}'=(-1)^{1+\abs{w'}}w'$, the Leibniz rule
gives
$D(\ov{w}'\ot a)=(-1)^{1+\abs{w'}}D(w'\ot1)\,a+(-1)^{\abs{w'}}\ov{w}'\ot da$.
Applying this to $D^2(w\ot1)=\sum_{w'}D(\ov{w}'\ot a_{w',w})$ and taking the
coefficient of $\ov{w}''$ gives
$0=\sum_{w'}(-1)^{1+\abs{w'}}a_{w'',w'}a_{w',w}+(-1)^{\abs{w''}}da_{w'',w}$.
As $\ov{a}_{w'',w'}=(-1)^{\abs{w'}+\abs{w''}}a_{w'',w'}$ by the degree in
\ref{r:2}, this is
\begin{equation}
\label{eq:rel-a}
da_{w'',w}=\sum_{w'\in B}\ov{a}_{w'',w'}\,a_{w',w}\qquad(w'',w\in B).
\end{equation}
In the same way the coefficient of $\ov{w}'$ in
$D\xi=1\ot\omega=-\ov{1}\ot\omega$ gives
\begin{equation}
\label{eq:rel-c}
dc_{w'}=\sum_{w\in B}\ov{a}_{w',w}\,c_w\quad(w'\ne1),\qquad
\sum_{w\in B}\ov{a}_{1,w}\,c_w=\omega+dc_1 ,
\end{equation}
where by~\ref{r:1} the sums run over $w\ne1$.

\emph{Degrees.}  For $w'\in J_{i-1}$ and $w\in J_j$ with $j<m$ the degree
required of the $(w',w)$ entry of $a_{i,j}$ is
$\delta_j(w)-\delta_{i-1}(w')-(j-i)=\abs{w}+1-\abs{w'}$, the degree of
$a_{w',w}$; for $j=m$ it is $\delta_m(\star)-\delta_{i-1}(w')-(m-i)=q-\abs{w'}$,
the degree of $c_{w'}$.  All entries lie in $I\mcm$, so the nonzero ones have
positive degree.

\emph{The equations.}  Let $w''\in J_{i-1}$ and $w\in J_j$, $i\le j\le m-1$.
In \eqref{eq:rel-a}, a nonzero term has $a_{w',w}\ne0$, hence $w'\in S$ and
$\pi(w')<j$, and $a_{w'',w'}\ne0$, hence $\pi(w')>i-1$.  So \eqref{eq:rel-a}
is the $(w'',w)$ entry of $da_{i,j}=\sum_{k=i}^{j-1}\ov{a}_{i,k}a_{k+1,j}$, the
sum being empty, and $da_{i,i}=0$, when $j=i$.  Likewise, for $w'\in J_{i-1}$
with $2\le i\le m$, a nonzero term of the first relation in \eqref{eq:rel-c}
has $c_w\ne0$, hence $w\in S$, and $a_{w',w}\ne0$, hence $\pi(w)>i-1$; so it is
the $w'$ entry of $da_{i,m}=\sum_{k=i}^{m-1}\ov{a}_{i,k}a_{k+1,m}$, the sum
being empty for $i=m$.  Since $m\ge3$, every slot $(k,k+1)$ with
$1\le k\le m-1$ is present, and its equation gives $U_kU_{k+1}=0$.  Finally,
the term with $w=1$ vanishes by~\ref{r:1}, and every $w\ne1$ with $c_w\ne0$
lies in $S\setminus\{1\}$, so the second relation in
\eqref{eq:rel-c} reads $mc(s)=\sum_{k=1}^{m-1}\ov{a}_{1,k}a_{k+1,m}=\omega+dc_1$.
\end{proof}

The relations~\eqref{eq:rel-a} and~\eqref{eq:rel-c}, and their reading as the
equations of a matric defining system, go back to Gugenheim and May
\cite[\S5]{Gugenheim-May}, for a distinguished resolution, with the resolution
degree as position.  Here the positions are free, subject
to~\eqref{eq:position}, which is what gives control of the length.
The hypothesis that does the work is that the coefficients of $D$ lie in
$I\mcm$: it makes the entries positive, as Definition~\ref{def:matricMp}
requires.  It holds when $W$ is concentrated in degree $0$, the coefficients
then having degree $1$.  The lemma is applied below with positions given by an
order (Propositions~\ref{prop:dp-realize} and~\ref{prop:order-ii}) or by a
weight (Propositions~\ref{prop:weight-ii} and~\ref{prop:weight-i}); in
\cite{Porter-Suciu-sc} it is applied with positions given by a lower degree,
or by the degree.

\subsection{Degree-one Hirsch towers over an arbitrary ring}
\label{subsec:dp-resolution}

In this subsection we prove Theorem~\ref{thm:B} for towers of Hirsch
extensions generated in degree one, over an arbitrary commutative ring $R$.
The hypothesis is the characteristic-free form of setting~\ref{i}.

\begin{definition}
\label{def:one-tower}
A \emph{degree-one Hirsch tower} over $R$ is a dga $\mcm$, generated in
degree $1$, that is built by successive Hirsch extensions as in
Definition~\ref{def:colimit}, but over an arbitrary commutative ring $R$ and
along a possibly transfinite tower: there is a tower
$R=\mcm_0\subseteq\mcm_1\subseteq\cdots$, indexed by the ordinals below some
$\kappa$, with $\mcm=\varinjlim\mcm_n$, with
$\mcm_n=\varinjlim_{n'<n}\mcm_{n'}$ at limit ordinals, and with
\[
\mcm_{n}=\mcm_{n-1}\ot\bwedge V_n ,\qquad d(V_n)\subseteq Z^2(\mcm_{n-1}) ,
\]
at successor ordinals, where $V_n$ is a free $R$-module concentrated in degree
$1$ and $\bwedge V_n$ is the exterior algebra on it.
\end{definition}

Every stage $\mcm_n$ of the $1$-minimal model of an object of $\mcc$ in
setting~\ref{i} is a degree-one Hirsch tower, with $R=\k$;
Definition~\ref{def:one-tower} drops the hypotheses that $R$ be a field and
that the tower be finite.

Corollary~\ref{cor:tor-span-i} below is proved by reading the defining systems
off a semifree resolution of $R$, with Lemma~\ref{lem:reading}.  The point is
to find a resolution generated in degree $0$: the coefficients of its differential then
lie in $\mcm^1$, so that positivity of the entries is automatic.  The
resolution is a twisted form of the tensor product of the Koszul resolutions
of $R$ over the exterior algebras on the generators, and it is built along the
tower by adjoining divided powers, in the manner of the resolutions of Shamash
\cite{Shamash} and Eisenbud \cite{Eisenbud} over hypersurface rings: a system
of higher homotopies for the cocycle $\omega=dx$ on a resolution over one
stage yields a resolution over the next.  The divided power variable has
degree $\abs{\omega}-2=0$, which is what keeps all the generators in degree
$0$.

Throughout, $R$ is a commutative ring and $\mcm$ is a degree-one Hirsch tower
over $R$ (Definition~\ref{def:one-tower}).  Choosing a basis of each $V_n$ and
well-ordering it, we refine the tower so that each successor stage adjoins a
single generator.  Thus $\mcm=\bwedge(x_\alpha:\alpha<\kappa)$ for an ordinal
$\kappa$, the exterior algebra on the free $R$-module with basis the
$x_\alpha$, all of degree $1$, with
\[
dx_\alpha\in Z^2(\mcm_{<\alpha}) ,\qquad
\mcm_{<\alpha}\coloneqq\bwedge(x_\beta:\beta<\alpha) ,
\]
and the stages of the given tower are among the $\mcm_{<\alpha}$.  Regard an
ordinal as the set of smaller ordinals, let $\N^{(\kappa)}$ be the set of
finitely supported functions $K\colon\kappa\to\Z_{\ge0}$, and regard
$\N^{(\alpha)}\subseteq\N^{(\kappa)}$ for $\alpha\le\kappa$, by extension by
zero.  Write $0$ for the zero function and $\chi_\alpha$ for the indicator
function of $\{\alpha\}$.  As in the proof of Theorem~\ref{thm:star-holds}
below, order $\N^{(\kappa)}$ by declaring $L<K$ when $L(\alpha)<K(\alpha)$ at the
largest $\alpha$ at which $L$ and $K$ differ.  This is a well-order: along a
strictly decreasing sequence, the largest element of the support, and then the
value there, would be eventually constant, leaving a strictly decreasing
sequence in $\N^{(\alpha)}$ for some $\alpha<\kappa$, which is excluded by
transfinite induction on $\kappa$.

Modules are right dg $\mcm$-modules.  On
$X=W\ot\mcm$, with $W$ a graded $R$-module, the differential satisfies
$D(w\ot u)=D(w\ot1)\,u+(-1)^{\abs{w}}w\ot du$, and
$\ov{w}=(-1)^{1+\abs{w}}w$ for homogeneous $w\in W$; below, $W$ is
concentrated in degree $0$, so that $\ov{w}=-w$.  A map $h\colon X\to X$ is
\emph{right linear} if $h(\zeta u)=h(\zeta)u$ for $\zeta\in X$ and
$u\in\mcm$; then so is $Dh-(-1)^{\abs{h}}hD$.

\begin{lemma}
\label{lem:dp-resolution}
Let $W$ be the free $R$-module on symbols $\gamma_K$, $K\in\N^{(\kappa)}$, all
of degree $0$.  There is a differential $D$ on $X=W\ot\mcm$, making it a right
dg $\mcm$-module, with the following two properties.
\begin{enumerate}[label=\textup{(\roman*)}, itemsep=1pt]
\item\label{dp:1}
$D(\gamma_0\ot1)=0$; and if $K\ne0$, and $\alpha$ is the largest element of
the support of $K$, then
$D(\gamma_K\ot1)=\sum_{L<K}\ov{\gamma}_L\ot a_{L,K}$, a finite sum with $a_{L,K}\in\mcm^1$, where $a_{K-\chi_\alpha,K}-x_\alpha$
and the $a_{L,K}$ with $L\ne K-\chi_\alpha$ lie in $\mcm^1_{<\alpha}$.
\item\label{dp:2}
The augmentation $\epsilon\colon X\to R$ with $\epsilon(\gamma_0\ot1)=1$,
vanishing on the $\gamma_K\ot1$ with $K\ne0$ and on $W\ot I\mcm$, is a
quasi-isomorphism: $H^0(X)=R\cdot[\gamma_0\ot1]$, and $H^j(X)=0$ for $j>0$.
\end{enumerate}
\end{lemma}

\begin{proof}
For $\beta\le\kappa$ let $W_{<\beta}\subseteq W$ be spanned by the $\gamma_K$
with $K\in\N^{(\beta)}$, and put $X_{<\beta}=W_{<\beta}\ot\mcm_{<\beta}$.  By
transfinite induction on $\beta$ we construct a differential on $X_{<\beta}$
satisfying \ref{dp:1} and \ref{dp:2} over $\mcm_{<\beta}$, such that
$X_{<\beta'}$ is a sub-dg-module of $X_{<\beta}$ for $\beta'<\beta$; then
$X=X_{<\kappa}$.  For $\beta=0$, $X_{<0}=R\gamma_0$ with $D=0$.  If $\beta$
is a limit ordinal, then $X_{<\beta}=\bigcup_{\beta'<\beta}X_{<\beta'}$,
since supports are finite, and \ref{dp:1} and \ref{dp:2} pass to the union,
homology commuting with directed unions.

Let $\beta=\alpha+1$.  Put $Y=X_{<\alpha}$, $Y'=X_{<\alpha+1}$, $x=x_\alpha$,
and $\omega=dx\in Z^2(\mcm_{<\alpha})$, so that
$\mcm_{<\alpha+1}=\mcm_{<\alpha}\ot\bwedge(x)$.

\emph{Step 1: homotopies.}  Every right linear map $o\colon Y\to Y$ of degree
$2$ with $Do=oD$ is of the form $Dh+hD$, with $h\colon Y\to Y$ right linear of
degree $1$.  Indeed, we define $h(\gamma_K\ot1)$ by recursion along the
well-order of $\N^{(\alpha)}$.  Given $K$, suppose that $h$ is defined on
$Y_{<K}=\bigoplus_{L<K}\gamma_L\ot\mcm_{<\alpha}$, which is a sub-dg-module
by~\ref{dp:1}, and that $Dh+hD=o$ there.  Then
$z=o(\gamma_K\ot1)-hD(\gamma_K\ot1)$ satisfies
$Dz=oD(\gamma_K\ot1)-(o-hD)D(\gamma_K\ot1)=0$, so that, by~\ref{dp:2},
$z=D\eta$ for some $\eta\in Y^1$; put $h(\gamma_K\ot1)=\eta$.  Then
$Dh+hD=o$ on $\gamma_K\ot1$, hence on $Y_{<K}+\gamma_K\ot\mcm_{<\alpha}$, both
sides being right linear.

Right multiplication $r_\omega$ by $\omega$ is right linear, since $\omega$
is central, and commutes with $D$, since $d\omega=0$; so
$r_\omega=Dh_1+h_1D$ for some $h_1$.  Suppose $h_1,\dots,h_{n-1}$ found, with
\begin{equation}
\label{eq:dp-homotopies}
Dh_1+h_1D=r_\omega ,\qquad
Dh_k+h_kD=-\sum_{i+j=k}h_ih_j\quad(2\le k<n) ,
\end{equation}
where here and below $i,j\ge1$.  Then $o_n=-\sum_{i+j=n}h_ih_j$ commutes with
$D$: expand $D(h_ih_j)-(h_ih_j)D=(Dh_i+h_iD)h_j-h_i(Dh_j+h_jD)$ by
\eqref{eq:dp-homotopies}; the terms involving $r_\omega$ cancel, since
$r_\omega$ commutes with right linear maps, and the remaining terms are the sum
of the $h_ah_bh_c$ over $a+b+c=n$, taken twice with opposite signs.  So $h_n$
exists, and we obtain right linear maps $h_i$ of degree $1$ satisfying
\eqref{eq:dp-homotopies} for every $k$.

\emph{Step 2: the differential.}  Extend $D$ to
$Y\ot_{\mcm_{<\alpha}}\mcm_{<\alpha+1}=W_{<\alpha}\ot\mcm_{<\alpha+1}$, and the
$h_i$ to it, $\mcm_{<\alpha+1}$-linearly.  Let
$\ell_x(\zeta)=(-1)^{\abs{\zeta}}\zeta x$.  Then $\ell_x$ is right linear of
degree $1$, $\ell_x^2=0$ since $x^2=0$, $\ell_xh_i+h_i\ell_x=0$, and
$D\ell_x+\ell_xD=r_\omega$ by the Leibniz rule.  Put $\theta_0=D$,
$\theta_1=h_1-\ell_x$, and $\theta_i=h_i$ for $i\ge2$.  Then, now with
$i,j\ge0$, we have $\sum_{i+j=n}\theta_i\theta_j=0$ for all $n\ge0$: for $n=0$ this is $D^2=0$; for $n=1$ it reads $r_\omega-r_\omega=0$; and for
$n\ge2$ the terms involving $\ell_x$ cancel or vanish, leaving
\eqref{eq:dp-homotopies}.  For $\zeta=\sum_L\gamma_L\ot u_L$ in
$W_{<\alpha}\ot\mcm_{<\alpha+1}$ and $k\ge0$ put
$\zeta^{(k)}=\sum_L\gamma_{L+k\chi_\alpha}\ot u_L$, so that every element of
$Y'$ is uniquely a finite sum $\sum_k\zeta_k^{(k)}$, and define
\[
D'\bigl(\zeta^{(k)}\bigr)=\sum_{i=0}^{k}\bigl(\theta_i\zeta\bigr)^{(k-i)} .
\]
Since $(\zeta u)^{(k)}=\zeta^{(k)}u$, and $\theta_i$ is right linear for
$i\ge1$, $D'$ satisfies the Leibniz rule; and
$D'^2(\zeta^{(k)})=\sum_{n=0}^{k}\bigl(\sum_{i+j=n}\theta_i\theta_j\zeta\bigr)^{(k-n)}=0$.
For $K\in\N^{(\alpha)}$ and $k\ge1$, since $-\ell_x(\gamma_K\ot1)=\ov{\gamma}_K\ot x$,
\[
D'(\gamma_{K+k\chi_\alpha}\ot1)=\bigl(D(\gamma_K\ot1)\bigr)^{(k)}
+\ov{\gamma}_{K+(k-1)\chi_\alpha}\ot x
+\sum_{i=1}^{k}\bigl(h_i(\gamma_K\ot1)\bigr)^{(k-i)} .
\]
The indices in the first term are the $L+k\chi_\alpha$ with $L<K$, and those in
the other two have value less than $k$ at $\alpha$; and every coefficient
other than $x$ lies in $\mcm^1_{<\alpha}$, as $h_i(\gamma_K\ot1)\in
Y^1=W_{<\alpha}\ot\mcm^1_{<\alpha}$.  So $Y'$ satisfies~\ref{dp:1}, and
$Y=\{\zeta^{(0)}:\zeta\in Y\}$ is a sub-dg-module of $Y'$.

\emph{Step 3: acyclicity.}  As a graded $R$-module,
$Y\ot_{\mcm_{<\alpha}}\mcm_{<\alpha+1}=Y\oplus Yx$, so every element of $Y'$
is uniquely a finite sum of elements $\zeta^{(k)}$ and $(\zeta x)^{(k)}$ with
$\zeta\in Y$.  For such $\zeta$, using
$D(\zeta x)=(D\zeta)x+(-1)^{\abs{\zeta}}\zeta\omega$ and
$\theta_i(\zeta x)=h_i(\zeta)x$ for $i\ge1$,
\begin{align*}
D'(\zeta^{(k)})&=(D\zeta)^{(k)}-(-1)^{\abs{\zeta}}(\zeta x)^{(k-1)}
+\textstyle\sum_{i\ge1}(h_i\zeta)^{(k-i)} ,\\
D'\bigl((\zeta x)^{(k)}\bigr)&=\bigl((D\zeta)x\bigr)^{(k)}
+(-1)^{\abs{\zeta}}(\zeta\omega)^{(k)}
+\textstyle\sum_{i\ge1}\bigl(h_i(\zeta)x\bigr)^{(k-i)} .
\end{align*}
Let $G_p\subseteq Y'$ be spanned by the $\zeta^{(k)}$ with $k\le p$ and the
$(\zeta x)^{(k)}$ with $k\le p-1$.  By these formulas the $G_p$ form an
exhaustive increasing filtration of $Y'$ by subcomplexes, with $G_0=Y$, and,
for $p\ge1$, the maps $\zeta\ot e\mapsto\zeta^{(p)}$ and
$\zeta\ot f\mapsto-(\zeta x)^{(p-1)}$ induce an isomorphism of complexes from
$Y\ot_R(Re\to Rf)$ onto $G_p/G_{p-1}$, where $\abs{e}=0$ and $De=f$.  As the
complex $Re\to Rf$ is contractible, so is $G_p/G_{p-1}$, and the inclusion
$Y=G_0\subseteq Y'$ induces an isomorphism in homology, homology commuting with
the directed union of the $G_p$.  Extending $\epsilon$ by zero on the
$\gamma_{K+k\chi_\alpha}\ot1$ with $k\ge1$ and on
$W_{<\alpha+1}\ot I\mcm_{<\alpha+1}$, we obtain~\ref{dp:2} for $Y'$.
\end{proof}
\begin{theorem}
\label{thm:tor-vanish-i}
Let $\mcm$ be a degree-one Hirsch tower over $R$.  Then
$\tor^{\mcm,j}(R,R)=0$ for all $j>0$.
\end{theorem}

\begin{proof}
Let $X$ be as in Lemma~\ref{lem:dp-resolution}.  It is semifree, filtered by
the sub-dg-modules $\bigoplus_{L\le K}\gamma_L\ot\mcm$, and $X\ot_\mcm R=W$
has zero differential by~\ref{dp:1}.  Regard $X$ as a left module through the
graded commutativity of $\mcm$.  The functor $\tor^\mcm(R,-)$ carries the
quasi-isomorphism $\epsilon$ of~\ref{dp:2} to an isomorphism, as one sees by
filtering $B(R,\mcm,-)$ by bar degree, the modules $(I\mcm)^{\ot s}$ being
$R$-free.  So \eqref{eq:lambda} gives $\tor^\mcm(R,R)\cong W$, which is
concentrated in degree $0$.
\end{proof}

\begin{proposition}
\label{prop:dp-realize}
Let $\mcm$ be a degree-one Hirsch tower over a commutative ring $R$, let
$q\ge1$, and let $\omega\in Z^{q+1}(\mcm)$.  Then there is a matric defining
system $s$ in $\mcm$ with $p_0=p_m=1$ and constant degree functions, with
degree sequence $(1,\dots,1,q)$, such that $mc(s)-\omega$ is a coboundary;
thus all entries of $s$ have degree $1$, except those of the last column,
which have degree $q$.  In particular $\mc{S}^{q+1}(\mcm)=H^{q+1}(\mcm)$ for
every $q\ge1$, and $\Span^1(\mcm)$ holds.
\end{proposition}

\begin{proof}
Let $X$ be as in Lemma~\ref{lem:dp-resolution}; by~\ref{dp:1}, it satisfies
\ref{r:1} and~\ref{r:2}, with $1=\gamma_0$ and every basis element of degree
$0$.  By~\ref{dp:1}, $\gamma_0\ot\omega$ is a cocycle of degree $q+1\ge2$, so
by~\ref{dp:2} it equals $D\xi$ for some $\xi\in X^q=W\ot\mcm^q$; write
$\xi=\sum_K\ov{\gamma}_K\ot c_K$, with $c_K\in\mcm^q$.  Let $S$ be the smallest
set of indices that contains $0$ and every $K$ with $c_K\ne0$, and such that
$K\in S$ and $a_{L,K}\ne0$ imply $L\in S$.  It is finite, by K\H{o}nig's
lemma: each $K$ has finitely many $L$ with $a_{L,K}\ne0$, and every chain of
such passages is strictly decreasing, hence finite.  Let $\nu$ be a map from
$S$ to a well-ordered set such that $a_{L,K}\ne0$ implies $\nu(L)<\nu(K)$, and
$\nu(K)>\nu(0)$ for $K\ne0$; for instance the inclusion of $S$ into
$\N^{(\kappa)}$.  Let $\nu(0)=\nu_0<\nu_1<\dots<\nu_r$ be its values, put
$m=\max(r+1,3)$, and let $\pi(K)=k$ when $\nu(K)=\nu_k$.
Lemma~\ref{lem:reading} gives a matric defining system $s$ of length $m$ with
$mc(s)=\omega+dc_0$, whose degree functions are $\delta_k=k$ for $k<m$ and
$\delta_m=q+m-1$.
\end{proof}

\begin{corollary}
\label{cor:tor-span-i}
Let $\mcm$ be a degree-one Hirsch tower over $R$.  Then $\Span^1(\mcm)$ holds;
that is, every class in $H^2(\mcm)$ is the Massey cocycle class of a matric
defining system in $\mcm$ with $p_0=p_m=1$, of some finite length $m$, with
constant degree functions and all entries of degree $1$.  This proves
Theorem~\ref{thm:B} for degree-one Hirsch towers, and in particular in
setting~\ref{i}.
\end{corollary}

\begin{proof}
The first assertion is the case $q=1$ of Proposition~\ref{prop:dp-realize};
together with Theorem~\ref{thm:tor-vanish-i} and the reduction of
\S\ref{subsec:realization}, it gives Theorem~\ref{thm:B} for degree-one
Hirsch towers.
\end{proof}

\begin{remark}
\label{rem:dp-resolution}
As an $R$-module, $W$ is free on the same set as the iterated divided power
algebra on the classes $sx_\alpha$, which is $\tor^{\mcm}(R,R)$ when $d=0$
\cite[Exp.~7, \S2]{Cartan}, the generator $\gamma_K$ corresponding to the product of the
divided powers $(sx_\alpha)^{[K(\alpha)]}$.  For the second stage
$\mcm=\bwedge(x,y,t)$, $dt=xy$, of the $1$-minimal model of a free group on two
generators, write $\gamma_{(a,b,c)}$ for $\gamma_K$ with $K$ taking the values
$a,b,c$ at $x,y,t$; one may take $h_1(\gamma_{(a,b,0)}\ot1)=-(a+1)\gamma_{(a+1,b,0)}\ot y$
and $h_i=0$ for $i\ge2$, and for $\omega=xt$ the proof of
Proposition~\ref{prop:dp-realize} returns the defining system
$a_{1,1}=a_{2,2}=x$, $a_{3,3}=y$, $a_{1,2}=0$, $a_{2,3}=t$, so that
$xt\in\la x,x,y\ra$.  With $\nu$ the inclusion of $S$ into $\N^{(\kappa)}$
every block is $1\times1$; grouping $S$ by rank for the relation
$a_{L,K}\ne0$ gives larger blocks and shorter systems.  The construction and
the read-off were checked by machine, over $\Z$, $\F_2$, and $\F_3$, on towers
with up to six generators and for cocycles of degrees $2$, $3$, and $4$,
including choices of the homotopies for which $h_2\ne0$.
\end{remark}

\subsection{Vanishing of \texorpdfstring{$\tor$}{Tor} in setting \texorpdfstring{$\mcc_2$}{C2}}
\label{subsec:tor-ii}

In setting~\ref{ii}, the underlying graded algebra of an object is a tensor
algebra.  Recall from \cite[Def.~6.1]{Porter-Suciu-agt} that the free binomial
$\cup_1$-graded algebra over $R$ on a set $X$ is
\[
\T_R(X)=T^{*}(\mm_{X,R}) ,\qquad \T^0_R(X)=R,\quad \T^1_R(X)=\mm_{X,R} ,
\]
the tensor algebra on the $R$-module $\mm_{X,R}$ of $R$-valued polynomials
in $X$ with zero constant term.  By
\cite[Thm.~5.2, Lem.~5.7]{Porter-Suciu-agt},  $\T^1_R(X)$ is a free $R$-module 
with basis the $\zeta_I=\zeta_I(\bx)$, where $I\colon X\to\Z_{\ge0}$ has finite
nonempty support $\bx=\supp(I)$ and, when $R=\F_p$, takes values in
$\{0,\dots,p-1\}$.  A colimit of Hirsch extensions in
setting~\ref{ii}, in the sense of \cite[Def.~8.10]{Porter-Suciu-agt}, has the
same underlying graded algebra, with a differential determined by its
restriction to the generators.  Write
\begin{equation}
\label{eq:Wtensor}
\mcm=T(\mm),\qquad \mm\coloneqq \mcm^1=\T^1_R(\bbX) ,
\end{equation}
a free $R$-module concentrated in degree $1$, so that $\mcm^n=\mm^{\ot n}$.

Two features of \eqref{eq:Wtensor} have no analogue in setting~\ref{i}.
First, $I\mcm=\bigoplus_{n\ge1}\mm^{\ot n}$ is free as a graded left
$\mcm$-module:
\begin{equation}
\label{eq:IM-free}
I\mcm\cong\mcm\ot\mm ,\qquad a\ot w\longmapsto a\ot w .
\end{equation}
Second, the differential of $\mcm$ is determined by its restriction
$d\colon\mm\to\mm\ot\mm$.  Under \eqref{eq:IM-free} the differential of
$I\mcm$ becomes $D(a\ot w)=da\ot w+(-1)^{\abs{a}}a\cdot dw$, where in the
second term $dw\in\mm\ot\mm$ is read as an element of $\mcm\ot\mm$ by
splitting off the rightmost tensor factor.

\begin{definition}
\label{def:tor-star}
Say that $\mcm$ satisfies condition \textup{(\ref{eq:star})} if there is an
exhaustive increasing filtration of $\mm$ by $R$-submodules
\begin{equation}
\label{eq:star}
\tag{$\star$}
0=\mm_{(\alpha_0)}\subseteq\cdots\subseteq\mm_{(\alpha)}\subseteq\cdots ,
\qquad \mm=\bigcup_\alpha\mm_{(\alpha)} ,
\end{equation}
indexed by a well-ordered set, such that, with
$\mm_{(<\alpha)}=\bigcup_{\alpha'<\alpha}\mm_{(\alpha')}$, every quotient
$\mm_{(\alpha)}/\mm_{(<\alpha)}$ is a free $R$-module and
\[
d\bigl(\mm_{(\alpha)}\bigr)\ \subseteq\ \mm\ot\mm_{(<\alpha)} ;
\]
that is, the rightmost tensor factor of $dw$ drops the filtration.
\end{definition}

Condition \eqref{eq:star} is the counterpart in setting~\ref{ii} of the
filtration of a degree-one Hirsch tower by its stages, with
$\bwedge^2V_{<n}$ replaced by $\mm\ot\mm_{(<\alpha)}$: only the
\emph{rightmost} factor is required to drop, which is what makes the condition
attainable in the noncommutative setting.

\begin{proposition}
\label{prop:star-implies}
Let $\mcm$ be as in \eqref{eq:Wtensor} and assume \eqref{eq:star}.  Then
\[
\tor^{\mcm,j}(R,I\mcm)=
\begin{cases} \mm, & j=1,\\ 0,&j\ne1,\end{cases}
\qquad\text{and}\qquad
\tor^{\mcm,j}(R,R)=0\ \text{ for } j\ge1 .
\]
Consequently $\beta=0$ on $H^2(\mcm)$.
\end{proposition}

\begin{proof}
Put $\Phi_\alpha=\mcm\ot\mm_{(\alpha)}\subseteq\mcm\ot\mm=I\mcm$.  By
\eqref{eq:star}, $D(\Phi_\alpha)\subseteq\Phi_\alpha$: the term $da\ot w$
leaves $w$ alone, and the term $a\cdot dw$ has rightmost factor in
$\mm_{(<\alpha)}\subseteq\mm_{(\alpha)}$.  So the $\Phi_\alpha$ are
differential graded $\mcm$-submodules, they are exhaustive, and
\[
\Phi_\alpha\big/\!\bigcup_{\alpha'<\alpha}\!\Phi_{\alpha'}
\ \cong\ \mcm\ot\bigl(\mm_{(\alpha)}/\mm_{(<\alpha)}\bigr)
\]
is free on the images of the $1\ot w$, with $w$ running over lifts of a basis
of the free $R$-module $\mm_{(\alpha)}/\mm_{(<\alpha)}$, and these are cycles,
again by \eqref{eq:star}.  Hence $I\mcm$ is semifree, and \eqref{eq:lambda} gives
\[
\tor^{\mcm}(R,I\mcm)=H\bigl(R\ot_{\mcm}I\mcm\bigr)=H(\mm)=\mm ,
\]
concentrated in degree $1$: the induced differential on
$R\ot_{\mcm}(\mcm\ot\mm)=\mm$ is zero, because every term of $a\cdot dw$ has
$\mcm$-coefficient in $I\mcm$.

Now use the long exact sequence of \eqref{eq:ses} in the second
variable.  For $j\ge1$ the relevant portion is
\[
\underbrace{\tor^{\mcm,j}(R,\mcm)}_{=\,0}\longrightarrow
\tor^{\mcm,j}(R,R)\longrightarrow
\underbrace{\tor^{\mcm,j+1}(R,I\mcm)}_{=\,0} ,
\]
whence $\tor^{\mcm,j}(R,R)=0$.  For $j=0$ the sequence reads
$0\to R\to\tor^{\mcm,0}(R,R)\to\mm\to0$, recovering the Koszulness of a tensor
algebra.  The last assertion holds because $\beta$ takes values in
$\tor^{\mcm,1}(R,R)$.  Under the stronger condition of
Theorem~\ref{thm:star-holds}, Proposition~\ref{prop:order-ii} shows that every
class in $H^2(\mcm)$ is a Massey cocycle class.
\end{proof}

It remains to produce the filtration.  The invariant that decreases is not the
total binomial degree, but a refinement of it that reads the stages of the
Hirsch tower from the top down.

\begin{theorem}
\label{thm:star-holds}
Every colimit of Hirsch extensions in setting~\ref{ii} satisfies
\eqref{eq:star}.  More precisely, the filtration $\mm_{(\alpha)}$ constructed
in the proof satisfies
\[
d\bigl(\mm_{(\alpha)}\bigr)\ \subseteq\ \mm_{(<\alpha)}\ot\mm_{(<\alpha)} ,
\]
so that both tensor factors of every term of $dw$ drop the filtration.
\end{theorem}

\begin{proof}
Let $\mcm=(\T_R(\bbX),d)$ with $\bbX=\bigcup_{n\ge1}\bbX_{n}$ and
$d(\bbX_{n})\subseteq Z^2\bigl(\T_R(\bbX^{n-1})\bigr)$, in the notation of
Definition~\ref{def:colimit}, and call $n$ the \emph{stage} of a generator
$x\in\bbX_{n}$.  For a multi-index $I$ put
\[
\abs{I}_m=\sum_{x\in\bbX_{m}}I(x) ,\qquad
\mathbf{w}(I)=\bigl(\abs{I}_m\bigr)_{m\ge1} ,
\]
a finitely supported sequence of nonnegative integers, and order such
sequences by declaring $\mathbf{w}(J)<\mathbf{w}(I)$ when
$\abs{J}_m<\abs{I}_m$ at the largest $m$ at which they differ.  This is a
well-order: the sequences with $\abs{I}_m=0$ for $m>n$ are ordered
lexicographically as elements of $\N^{n}$ read from the top, of order type
$\omega^{n}$, and the whole is the increasing union of these.  Set
\[
\mm_{(\alpha)}=\spn_R\bigl\{\zeta_I : \mathbf{w}(I)\le\alpha\bigr\} .
\]
This filtration is exhaustive, its successive quotients are free, on the
classes of the $\zeta_I$ with $\mathbf{w}(I)=\alpha$, and its least nonzero stage
is spanned by the
generators $x\in\bbX_{1}$, for which $d(x)\in Z^2(\T_R(\varnothing))=0$.

Write $M=M(\bbX,R)$ for the $R$-module of functions $\bbX\to R$ and
$\tau=d|_{\bbX}$.  By equation \textup{(7-6)} in the proof of
\cite[Thm.~7.3]{Porter-Suciu-agt}, for $p\in\T^1$ one has
\begin{equation}
\label{eq:d-mu}
(dp)(a,a')=p(a)+p(a')-p\bigl(\mu(a,a')\bigr) ,\qquad
\mu(a,a')(x)=a(x)+a'(x)-t_x ,
\end{equation}
where $t_x\coloneqq \tau(x)(a,a')\in R$, and where $\T^2=\T^1\ot\T^1$ is identified
with a module of functions of $(a,a')$ by sending $u\ot v$ to
$(a,a')\mapsto u(a)v(a')$.  By \cite[Thm.~5.2, Lem.~5.7]{Porter-Suciu-agt} the products
$\zeta_P(a)\zeta_Q(a')$ form a basis of $\T^2$, so the rightmost tensor
factors of an element of $\T^2$ are read off unambiguously as its
$a'$-dependence.

Fix $I$ and let $n$ be the largest $m$ with $\abs{I}_m\ne0$.  Since
$\zeta_I=\prod_{x\in\supp(I)}\zeta_{I(x)}(x)$, iterating the
addition formula \textup{(7-11)} of \cite{Porter-Suciu-agt} gives
\begin{equation}
\label{eq:expand}
\zeta_I\bigl(\mu(a,a')\bigr)=\sum_{\mathbf{k}}\
\prod_{x\in\supp(I)}
\zeta_{k_1^x}\bigl(a(x)\bigr)\,\zeta_{k_2^x}\bigl(a'(x)\bigr)\,
\zeta_{k_3^x}(-t_x) ,
\end{equation}
the sum being over families
$\mathbf{k}=(k_1^x,k_2^x,k_3^x)_{x\in\supp(I)}$ of nonnegative
integers with $k_1^x+k_2^x+k_3^x=I(x)$.  Because $\tau(x)$ lies in
$\T^2_R(\bbX^{m-1})$ when $x$ has stage $m$, each $t_x$, and hence each
$\zeta_{k}(-t_x)$, is a polynomial in the values $a(u)$, $a'(u)$ with $u$ of
stage $<m$.

We claim, by downward induction on $m$, that for each term $\mathbf{k}$ of
\eqref{eq:expand} either
\begin{enumerate}[label=\textup{(\alph*)}, itemsep=2pt]
\item\label{it:drop}
every basis element $\zeta_J$ occurring in its $a'$-part has
$\mathbf{w}(J)<\mathbf{w}(I)$, or
\item\label{it:flat}
$k_1^x=k_3^x=0$ and $k_2^x=I(x)$ for every
$x\in\supp(I)$ of stage $\ge m$.
\end{enumerate}
For $m=n+1$ this holds vacuously in the form \ref{it:flat}.  Assume it at
$m+1$ and suppose \ref{it:flat} holds there, so that $k_3^x=0$ for every
$x\in\supp(I)$ of stage $>m$.  The $a'$-part of the term
$\mathbf{k}$ is
\[
\prod_{x}\zeta_{k_2^x}\bigl(a'(x)\bigr)\cdot
\prod_{x}\bigl[\,a'\text{-part of }\zeta_{k_3^x}(-t_x)\,\bigr] ,
\]
both products being over $x\in\supp(I)$, and the only factors
involving a variable of stage $m$ are the $\zeta_{k_2^x}(a'(x))$ with $x$ of
stage $m$: a factor $\zeta_{k_3^x}(-t_x)$ with $x$ of stage $>m$ has
$k_3^x=0$, while one with $x$ of stage $\le m$ involves only variables of
stage $<m$.  As the variables of stage $m$ are distinct, no re-expansion
occurs among them, and every $\zeta_J$ in the $a'$-part therefore has
\[
\abs{J}_m = \sum_{\substack{x \in \supp(I), \\ \text{stage}(x)=m}} k_2^x \le \abs{I}_m .
\]
Moreover $\abs{J}_{m'}=\abs{I}_{m'}$ for $m'>m$, by \ref{it:flat} at $m+1$.
If the inequality is strict we are in case \ref{it:drop}; if it is an equality
then $k_2^x=I(x)$, hence $k_1^x=k_3^x=0$, for every $x$ of stage $m$, which is
\ref{it:flat} at $m$.  This proves the claim.

Taking $m=1$, a term of \eqref{eq:expand} not in case \ref{it:drop} satisfies
$k_2^x=I(x)$ and $k_1^x=k_3^x=0$ for all $x\in\supp(I)$, so it
equals $\prod_x\zeta_{I(x)}(a'(x))=\zeta_I(a')$, which cancels against the
summand $+\,\zeta_I(a')$ of \eqref{eq:d-mu}; the term $\zeta_I(a)$ has no
$a'$-dependence at all.  Hence every $\zeta_J$ occurring as a rightmost tensor
factor of $d\zeta_I$ has $\mathbf{w}(J)<\mathbf{w}(I)$, which is
\eqref{eq:star}.

The argument is symmetric in $a$ and $a'$: the only property of the $t_x$ it
uses is that they involve only variables of lower stage.  Interchanging the
roles of $a$ and $a'$, and of $k_1^x$ and $k_2^x$, shows in the same way that
every $\zeta_J$ occurring as a leftmost tensor factor of $d\zeta_I$ has
$\mathbf{w}(J)<\mathbf{w}(I)$.  The term that survives at $m=1$ is now
$\zeta_I(a)$, which cancels against the summand $+\,\zeta_I(a)$ of
\eqref{eq:d-mu}.  Since the products $\zeta_J(a)\zeta_K(a')$ form a basis of
$\T^2$, this gives the second assertion.
\end{proof}

\begin{corollary}
\label{cor:tor-span-ii}
Let $\mcm$ be a colimit of Hirsch extensions in setting~\ref{ii}.  Then
$\tor^{\mcm,j}(R,R)=0$ for all $j\ge1$, and $\Span^1(\mcm)$ holds.  This proves
Theorem~\ref{thm:B} in setting~\ref{ii}, over $R=\Z$ and over
$R=\F_p$.
\end{corollary}

\begin{proof}
The vanishing is Theorem~\ref{thm:star-holds} combined with
Proposition~\ref{prop:star-implies}.  By the second assertion of
Theorem~\ref{thm:star-holds}, the map $\zeta_I\mapsto\mathbf{w}(I)$ satisfies
the hypothesis of Proposition~\ref{prop:order-ii}, which gives
$\Span^1(\mcm)$, by defining systems with constant degree functions all of
whose entries have degree $1$.  Then apply the reduction of
\S\ref{subsec:realization}.
\end{proof}

Together with Corollary~\ref{cor:tor-span-i}, this proves
Theorem~\ref{thm:B}.

\begin{remark}
\label{rem:naive-fails}
The refinement in Theorem~\ref{thm:star-holds} is not cosmetic: filtering by
the pair $(\text{top stage},\abs{I})$, ordered lexicographically, does
\emph{not} satisfy \eqref{eq:star}.  Take $\bbX_{1}=\{y\}$, $\bbX_{2}=\{z\}$
and $dz=y\ot y$.  Then \eqref{eq:d-mu} gives
\[
d\zeta_2(z)= -\,z\ot z-y\ot y+y\ot yz+yz\ot y
 -y\ot\zeta_2(y)-\zeta_2(y)\ot y-2\,\zeta_2(y)\ot\zeta_2(y) .
\]
The rightmost factor $yz$, that is $\zeta_J$ with $J(y)=J(z)=1$, has the same
top stage and the same total binomial degree as $\zeta_2(z)$, so the naive
pair does not drop.  In the ordering of Theorem~\ref{thm:star-holds} it does,
since $\mathbf{w}(J)=(1,1)<(0,2)=\mathbf{w}(I)$, the comparison being made at
stage $2$ first.  Nor is the binomial degree of the rightmost factors of
$d\zeta_I$ bounded by $\abs{I}$ in general: a term such as
$-\,y\ot\zeta_2(y)$ has a rightmost factor of stage $1$, whose degree is
governed by $\tau(z)$ and can be arbitrary, which is harmless precisely
because the stage drops.
\end{remark}

\begin{remark}
\label{rem:not-semifree}
Condition \eqref{eq:star} is not a consequence of the tensor-algebra shape
\eqref{eq:Wtensor} alone.  For $A=T_R(Rw)$ with $\abs{w}=1$ and $dw=w\ot w$
one has $d(w^{\ot n})=w^{\ot(n+1)}$ for $n$ odd and $0$ for $n$ even, so
$\varepsilon\colon A\to R$ is a quasi-isomorphism and
$\tor^{A,0}(R,R)=R$, not $R\oplus A^1$; thus $IA$ is not semifree.  Here no
stage can be assigned to $w$, the rightmost factor of $dw$ being $w$ itself:
the proof of Theorem~\ref{thm:star-holds} uses the Hirsch tower exactly at the
assignment of stages, which is what $\mathbf{w}$ records.
\end{remark}

\subsection{Weight-additive defining systems}
\label{subsec:weight-ii}

In this subsection we prove Theorem~\ref{thm:C}.  A matric defining system
$s=\{a_{i,j}\}$ of length $m$ in a weight-graded object is \emph{weight
additive} if there are integers $w_1,\dots,w_m\ge1$ such that each $a_{i,j}$
is weight homogeneous of weight $w_i+w_{i+1}+\cdots+w_j$.  In both cases below
the system is read off by Lemma~\ref{lem:reading} with positions given by the
weight, and its length is the weight of the class.

We first treat tensor algebras.  Let $R$ be a commutative ring, and let
$\mcm=(T(\mm),d)$ be the tensor algebra on a free $R$-module $\mm$
concentrated in degree $1$, with $d(\mm)\subseteq\mm\ot\mm$.  The cases in
view are a colimit of Hirsch extensions in setting~\ref{ii}, where
$\mm=\T^1_R(\bbX)$, and the associative formal model of
\S\ref{subsec:assoc-model}, where $\mm$ is spanned by the generators.  We
assume that $\mcm$ carries a weight grading: a decomposition
\begin{equation}
\label{eq:wt-grading}
\mm=\bigoplus_{v\ge1}\mm^{(v)} ,
\qquad
d\bigl(\mm^{(v)}\bigr)\subseteq\bigl(\mm\ot\mm\bigr)^{(v)} ,
\end{equation}
into free $R$-submodules of finite rank, the superscript denoting the weight.
(We write the weight as a superscript to avoid collision with the filtration
$\mm_{(\alpha)}$ of \eqref{eq:star}.)  Fix once and for all an $R$-basis
$B_v$ of $\mm^{(v)}$ and put $B=\bigcup_{v\ge1}B_v$; for $u\in B$ we write
$\wt(u)$ for its weight.  Since $\mcm^2=\mm\ot\mm$ is free on the products
$u\,u'$ with $u,u'\in B$, every element of $\mcm^2$ is uniquely a sum
$\sum_{u\in B}u\,\theta_u$ with $\theta_u\in\mm$; we call this its
\emph{left expansion}.  Two instances will be used.  First, the structure
constants of the differential: for $u\in B$,
\begin{equation}
\label{eq:lambda-def}
du=\sum_{u'\in B} u'\,\lambda_{u',u} ,
\qquad
\lambda_{u',u}\in\mm^{(\wt(u)-\wt(u'))} ,
\end{equation}
so that $\lambda_{u',u}=0$ unless $\wt(u')<\wt(u)$, the weight grading being
concentrated in weights $\ge1$.  Second, the left expansion of the cocycle to
be realized.  Note that $\mm^{(1)}\subseteq Z^1(\mcm)$, since
$(\mm\ot\mm)^{(1)}=0$.

\begin{lemma}
\label{lem:tensor-resolution}
Let $W$ be the free $R$-module on $1$ and on symbols $e_u$, $u\in B$, all of
degree $0$, and define $D$ on $X=W\ot\mcm$ by $D(1\ot1)=0$ and
\[
D(e_u\ot1)=\ov{1}\ot u+\sum_{u'\in B}\ov{e}_{u'}\ot\lambda_{u',u}\qquad(u\in B).
\]
Then $D^2=0$, $X$ satisfies \ref{r:1} and~\ref{r:2} with $a_{1,e_u}=u$ and
$a_{e_{u'},e_u}=\lambda_{u',u}$, and $H(X)=R$.  If $\omega\in Z^2(\mcm)$ has
left expansion $\omega=\sum_uu\,c_u$, then $\xi=\sum_u\ov{e}_u\ot c_u$
satisfies $D\xi=1\ot\omega$.
\end{lemma}

\begin{proof}
The weight grading plays no role here.  All basis elements of $W$ have degree
$0$, so the bars are signs $-1$, and the
Leibniz rule gives
\[
D^2(e_u\ot1)=1\ot\Bigl(\sum_{u'}u'\lambda_{u',u}-du\Bigr)
+\sum_{u''}e_{u''}\ot\Bigl(\sum_{u'}\lambda_{u'',u'}\lambda_{u',u}-d\lambda_{u'',u}\Bigr).
\]
The first term vanishes by \eqref{eq:lambda-def}.  For the second, apply $d$
to \eqref{eq:lambda-def}: as all entries have degree one,
$0=d(du)=\sum_{u'}\bigl[(du')\lambda_{u',u}-u'\,d\lambda_{u',u}\bigr]
=\sum_{u''}u''\bigl[\sum_{u'}\lambda_{u'',u'}\lambda_{u',u}-d\lambda_{u'',u}\bigr]$,
and uniqueness of left expansions gives
\begin{equation}
\label{eq:lambda-rel}
d\lambda_{u'',u}=\sum_{u'\in B}\lambda_{u'',u'}\lambda_{u',u}\qquad(u'',u\in B).
\end{equation}
In the same way $d\omega=0$ gives
\begin{equation}
\label{eq:c-rel}
dc_{u'}=\sum_{u\in B}\lambda_{u',u}\,c_u\qquad(u'\in B),
\end{equation}
and the Leibniz rule gives
$D\xi=1\ot\sum_uu\,c_u+\sum_{u'}e_{u'}\ot\bigl(\sum_u\lambda_{u',u}c_u-dc_{u'}\bigr)
=1\ot\omega$.  Finally, $e_u\ot\theta\mapsto u\theta$ identifies
$\bigoplus_ue_u\ot\mcm$ with $I\mcm$, by uniqueness of left expansions, and
under this identification $X$ is the mapping cone of the inclusion
$I\mcm\subseteq\mcm$, so that $H(X)=H(\mcm/I\mcm)=R$.
\end{proof}

\begin{proposition}
\label{prop:weight-ii}
Let $\mcm$ be as above and let $\omega\in Z^2(\mcm)$ be weight homogeneous of
weight $w\ge3$, with left expansion
\begin{equation}
\label{eq:omega-exp}
\omega=\sum_{u\in B}u\,c_u ,\qquad c_u\in\mm^{(w-\wt(u))} .
\end{equation}
Set $m=w$, $p_0=p_m=1$, and $p_j=\rank_R\mm^{(j)}$ for $1\le j\le m-1$,
replaced by $1$, with zero rows and columns, if this rank is zero, and
define matrices
\[
\begin{array}{ll}
a_{1,j}=\bigl(u\bigr)_{u\in B_j} ,
 & 1\le j\le m-1 ,\\[3pt]
a_{i,j}=\bigl(\lambda_{u',u}\bigr)_{u'\in B_{i-1},\,u\in B_j} ,
 &2\le i\le j\le m-1 ,\\[3pt]
a_{i,m}=\bigl(c_{u'}\bigr)_{u'\in B_{i-1}} ,
 &2\le i\le m .
\end{array}
\]
Then $s=\{a_{i,j}\}$ is a matric defining system in $\mcm$ of length $m=w$,
with all $d_k=1$, with $a_{i,j}$ weight homogeneous of weight $j-i+1$, and
with $mc(s)=\omega$.  In particular $s$ is weight additive, with $w_1=\dots=w_m=1$.
\end{proposition}

\begin{proof}
Apply Lemma~\ref{lem:reading} to the resolution and the element $\xi$ of
Lemma~\ref{lem:tensor-resolution}, with $S=\{1\}\cup\{e_u:\wt(u)\le w-1\}$,
which is finite since the weight pieces have finite rank, with $m=w$, and with
$\pi(1)=0$ and $\pi(e_u)=\wt(u)$.  The hypotheses hold: $c_u\ne0$ forces
$\wt(u)\le w-1$ by \eqref{eq:omega-exp}, and $\lambda_{u',u}\ne0$ forces
$\wt(u')<\wt(u)$ by \eqref{eq:lambda-def}.  Identifying $J_j$ with $B_j$, or
with a single dummy index if $B_j$ is empty, the system obtained is the one
displayed, and $mc(s)=\omega$, as $\xi$ has no component on $1$.  All entries
lie in $\mm$, hence have degree $1$, so that all $d_k=1$; the entries of
$a_{i,j}$ have weight $\wt(u)-\wt(u')=j-i+1$ for $j<m$, and those of $a_{i,m}$
have weight $w-\wt(u')=m-i+1$.
\end{proof}

\begin{corollary}
\label{cor:weight-ii-span}
Let $\mcm$ be as above.  Then every weight-homogeneous class in $H^2(\mcm)$ of
weight $w\ge3$ is the Massey cocycle class of a weight-additive matric
defining system of length exactly $w$; and every class of weight $2$ is
decomposable.  In particular $\Span^1(\mcm)$ holds; and if $H^2(\mcm)$ vanishes
in weights greater than $k$, then $\Span^1_m(\mcm)$ holds for $m=\max(k,3)$.
\end{corollary}

\begin{proof}
The first assertion is Proposition~\ref{prop:weight-ii}, applied to a weight
homogeneous representative.  For $w=2$, the expansion \eqref{eq:omega-exp} has
$u,c_u\in\mm^{(1)}\subseteq Z^1(\mcm)$, so $\omega$ is a sum of products of
cocycles of degree $1$ and Lemma~\ref{lem:decomposables} applies.  The last
assertions follow by Lemmas~\ref{lem:massey-submodule} and~\ref{lem:pad}, since
$H^2(\mcm)$ is the sum of its weight-homogeneous parts.
\end{proof}

\begin{remark}
\label{rem:weight-ii-vs-tor}
For a colimit of Hirsch extensions in setting~\ref{ii}, the natural weights,
with $\z_I$ of weight $\sum_xI(x)\wt(x)$, do not form a grading in general
(Example~\ref{ex:nonhomog}), and even with a grading, weight $\ge2$ would not
imply membership in $I_{\ge2}$, since $\T^1_R(\bbX)$ contains the binomial
monomials.  Both difficulties disappear in the associative formal model of
\S\ref{subsec:assoc-model}, where $\mm$ is spanned by the generators and the
systems of Proposition~\ref{prop:weight-ii} are model defining systems
(Proposition~\ref{prop:formal-assoc}); binomialization (Lemma~\ref{lem:binom})
carries them to setting~\ref{ii}.  This is how Theorem~\ref{thm:E} is proved.
\end{remark}

The weight grading enters the proof of Proposition~\ref{prop:weight-ii} only
through the positions it assigns to the basis elements.  An ordering in which
leftmost tensor factors drop serves the same purpose, without control of the
length; setting~\ref{ii} provides one (Theorem~\ref{thm:star-holds}).

\begin{proposition}
\label{prop:order-ii}
Let $\mcm=(T(\mm),d)$ be the tensor algebra on a free $R$-module $\mm$
concentrated in degree $1$, with $d(\mm)\subseteq\mm\ot\mm$, no weight grading
being assumed.  Let $B$ be an $R$-basis of $\mm$, with structure constants
$\lambda_{u',u}$ defined by \eqref{eq:lambda-def}, and suppose there is a map
$\nu$ from $B$ to a well-ordered set such that $\lambda_{u',u}\ne0$ implies
$\nu(u')<\nu(u)$.  Then every class in $H^2(\mcm)$ is the Massey cocycle class
of a single matric defining system in $\mcm$ with $p_0=p_m=1$ and constant
degree functions, all of whose entries have degree $1$.
\end{proposition}

\begin{proof}
Let $\omega\in Z^2(\mcm)$, with left expansion $\omega=\sum_uu\,c_u$, and let
$X$ and $\xi$ be as in Lemma~\ref{lem:tensor-resolution}.  Let $S$ be the
smallest set that contains $1$ and the $e_u$ with $c_u\ne0$, and such that
$e_u\in S$ and $\lambda_{u',u}\ne0$ imply $e_{u'}\in S$.  It is finite: each
$du$ has only finitely many nonzero $\lambda_{u',u}$, and $\nu$ strictly
decreases in passing from $u$ to $u'$, so every chain of such passages is
finite, and K\H{o}nig's lemma applies.  Let $\nu_1<\dots<\nu_r$ be the values
of $\nu$ on the $u$ with $e_u\in S$, put $m=\max(r+1,3)$, $\pi(1)=0$, and
$\pi(e_u)=k$ when $\nu(u)=\nu_k$.  Lemma~\ref{lem:reading} applies, and gives a
system all of whose entries lie in $\mm$, hence have degree $1$, with
$mc(s)=\omega$.
\end{proof}

We now turn to degree-one Hirsch towers.  Let $\mcm$ be a degree-one Hirsch
tower over $R$, written $\mcm=\bwedge(x_\alpha:\alpha<\kappa)$ as in
\S\ref{subsec:dp-resolution}, and suppose given weights $\wt(x_\alpha)\ge1$,
extended additively to monomials, such that $d$ preserves the weight.  Weight
the basis of $W$ in Lemma~\ref{lem:dp-resolution} by
$\wt(\gamma_K)=\sum_\alpha K(\alpha)\wt(x_\alpha)$, and $X=W\ot\mcm$ by
$\wt(\gamma_K\ot u)=\wt(\gamma_K)+\wt(u)$.  A right linear map $X\to X$ has
\emph{shift} $s$ if it raises weights by $s$.

\begin{lemma}
\label{lem:weighted-dp}
The differential $D$ of Lemma~\ref{lem:dp-resolution} can be constructed so
that it preserves the weight.  Then each $a_{L,K}$ is weight homogeneous of
weight $\wt(\gamma_K)-\wt(\gamma_L)$, and $a_{L,K}\ne0$ implies
$\wt(\gamma_L)<\wt(\gamma_K)$.
\end{lemma}

\begin{proof}
We follow the transfinite construction in the proof of
Lemma~\ref{lem:dp-resolution}, assuming that $D$ preserves the weight on
$Y=X_{<\alpha}$; the case of a limit ordinal is a union.  The module $Y$ is
the direct sum of its weight components.  In Step~1, let $o$ be right linear
of degree $2$ and shift $s$, with $Do=oD$.  In the recursion defining $h$, the
element $z=o(\gamma_K\ot1)-hD(\gamma_K\ot1)$ has weight $\wt(\gamma_K)+s$ 
once $h$ has shift $s$ on $Y_{<K}$; if $z=D\eta$, then also $z=D\eta'$, where
$\eta'$ is the component of $\eta$ of that weight, since $D$ preserves the
weight, and we put $h(\gamma_K\ot1)=\eta'$.  As $\omega=dx_\alpha$ has weight
$\wt(x_\alpha)$, right multiplication $r_\omega$ has shift $\wt(x_\alpha)$, so
$h_1$ may be chosen of that shift, and inductively $h_k$ of shift
$k\wt(x_\alpha)$, the right side of \eqref{eq:dp-homotopies} having that
shift.  In Step~2, $\ell_x$ has shift $\wt(x_\alpha)$, so $\theta_i$ has shift
$i\wt(x_\alpha)$, and $\zeta\mapsto\zeta^{(k)}$ raises weights by
$k\wt(x_\alpha)$; hence
$D'(\zeta^{(k)})=\sum_{i=0}^k(\theta_i\zeta)^{(k-i)}$ has the weight of
$\zeta^{(k)}$.  Step~3 is unchanged.  Finally, $a_{L,K}$ lies in $\mcm^1$,
whose nonzero homogeneous elements have weight at least $1$.
\end{proof}

The construction and the read-off below were checked by machine, over $\Q$,
on the stages of the $1$-minimal models of free groups of ranks $2$ and $3$
and on random weight-graded towers, including choices of the homotopies for
which $h_k\ne0$ for some $k\ge2$.

\begin{proposition}
\label{prop:weight-i}
Let $\mcm$ be a weight-graded degree-one Hirsch tower as above, and let
$\omega\in Z^2(\mcm)$ be weight homogeneous of weight $w\ge3$.  Then $\omega$ is
cohomologous to the Massey cocycle of a single weight-additive matric
defining system of length exactly $w$, with $w_1=\dots=w_w=1$, all of whose
entries have degree $1$.
\end{proposition}

\begin{proof}
Let $X$ be as in Lemma~\ref{lem:weighted-dp}.  Since $\gamma_0\ot\omega$ is a
cocycle of degree $2$ and weight $w$, there is $\xi\in X^1$ with
$D\xi=\gamma_0\ot\omega$, which we may take of weight $w$ by projecting onto
that weight; write $\xi=\sum_K\ov{\gamma}_K\ot c_K$.  Then $c_K\in\mcm^1$ has
weight $w-\wt(\gamma_K)$, so $c_K\ne0$ forces $\wt(\gamma_K)\le w-1$.  Let $S$
be as in the proof of Proposition~\ref{prop:dp-realize}.  The weight strictly
decreases along $a_{L,K}\ne0$, by Lemma~\ref{lem:weighted-dp}, so every $K\in S$
has $\wt(\gamma_K)\le w-1$.  Put $\pi(K)=\wt(\gamma_K)$; then
$\pi^{-1}(0)=\{0\}$, as every generator has weight at least $1$, and
Lemma~\ref{lem:reading} applies with $m=w$, giving $mc(s)=\omega+dc_0$.  All
entries lie in $\mcm^1$; those of $a_{i,j}$, $j<m$, are the $a_{L,K}$ with
$\wt(\gamma_L)=i-1$ and $\wt(\gamma_K)=j$, of weight $j-i+1$, and those of
$a_{i,m}$ are the $c_L$ with $\wt(\gamma_L)=i-1$, of weight $w-i+1=m-i+1$.
\end{proof}

Propositions~\ref{prop:weight-ii} and~\ref{prop:weight-i} prove
Theorem~\ref{thm:C}\ref{C:1}.  For the model form we specialize to the
weight-graded stages of Lemma~\ref{lem:graded-model}.

The next lemma isolates what weight additivity buys in the graded model of
Lemma~\ref{lem:graded-model}; it applies to any construction of
weight-additive systems.

\begin{lemma}
\label{lem:weight-model}
Let $\mcm_n$ be as in Lemma~\ref{lem:graded-model}, with $n\ge2$, and let $s$
be a weight-additive matric defining system in $\mcm_n$ of length $m\ge3$ all
of whose entries have degree $1$, so that $\abs{mc(s)}=2$.  Then $s$ is a model
defining system, and $[mc(s)]\in\ker H^2(\rho_n)$.
\end{lemma}

\begin{proof}
By
Lemma~\ref{lem:graded-model}\ref{gm:1} every generator of $\mcm_n$ has weight
$\ge1$, those of weight $1$ being the elements of $V_1$, so
$\mcm_n^1=V_1\oplus V_{\ge2}$ with $V_1$ of weight $1$ and $V_{\ge2}$ in
weights $\ge2$.  For $i<j$, weight additivity gives
$\wt(a_{i,j})=\sum_{i\le k\le j}w_k\ge j-i+1\ge2$, so the entries of
$a_{i,j}$ lie in the part of $\mcm_n^1$ of weight $\ge2$, that is, in
$V_{\ge2}\subseteq I_{\ge2}$.  As $\mcm_n$ is a model colimit of Hirsch
extensions by Lemma~\ref{lem:graded-model}\ref{gm:4} and $m\ge3$, the system
$s$ is a model defining system, and the last assertion is
Lemma~\ref{lem:graded-model}\ref{gm:4}.
\end{proof}

\begin{theorem}
\label{thm:span-model}
Let $\k$ have characteristic zero, let $H$ be a cdga over $\k$ with zero
differential and $H^0=\k$, and let $\mcm_n$, $\rho_n$ be as in
Lemma~\ref{lem:graded-model}, with $n\ge2$.  Then every class in
$\ker H^2(\rho_n)$ is the Massey cocycle class of a single \emph{model}
defining system in $\mcm_n$ of length $n+1$.  Consequently
\[
\ker H^2(\rho_n)=\mathcal{S}^{2,\mathrm{mod}}_{n+1}(\mcm_n) ,
\]
so that the pair $(\mcm_n,\rho_n)$ satisfies $\Span^{1,\mathrm{mod}}_{n+1}$,
and every basis of $\ker H^2(\rho_n)$ consists of Massey cocycle classes of
model defining systems of length $n+1$.
\end{theorem}

\begin{proof}
Let $\xi\in\ker H^2(\rho_n)$; by Lemma~\ref{lem:graded-model}\ref{gm:3}, it
is weight homogeneous of weight $n+1\ge3$.  Choose a basis of each $V_k$ and
order the union by stage; then $\mcm_n$ is a weight-graded degree-one Hirsch
tower, all of whose generators have weight at least $1$, those of weight $1$
being the elements of $V_1$ (Lemma~\ref{lem:graded-model}\ref{gm:1}).  By
Proposition~\ref{prop:weight-i}, $\xi$ is the Massey cocycle class of a
weight-additive system of length $n+1$ all of whose entries have degree $1$,
and by Lemma~\ref{lem:weight-model} it is a model defining system.  This
proves Theorem~\ref{thm:C}\ref{C:2}.  The displayed equality follows, the
inclusion $\supseteq$ being Lemma~\ref{lem:graded-model}\ref{gm:4}.
\end{proof}

\section{Formality in setting \texorpdfstring{$\mcc_1$}{C1}}
\label{sect:formality-thm}

We now combine the two halves.  By Lemma~\ref{lem:obs-q}, model Massey
products obstruct $1$-formality.  The model form of the spanning statement,
Theorem~\ref{thm:span-model}, says that over a field of characteristic zero
there are enough of them, and together these give Theorem~\ref{thm:D}.

The next result establishes Theorem~\ref{thm:D}.

\begin{theorem}
\label{thm:formal-q1}
Let $A$ be a cdga over a field $\k$ of characteristic zero, with $H^0(A)=\k$
and $H^1(A)$ finite dimensional.  Then $A$ is $1$-formal if and only if every
model Massey product $\la\mcm,\bs,\ov{f}\ra$ that is defined in $A$, with
$\mcm$ generated in degree one and with Massey cocycles of degree $2$,
contains zero.  In that case, every admissible model Massey product in $A$
with $\mcm$ generated in degree one is defined.
\end{theorem}

\begin{proof}
The ``only if'' direction and the last assertion are Lemma~\ref{lem:obs-q}
with $q=1$.

For the converse, put $H=(H^\ast(A),0)$ and let $\mcm_n$ together with
$\rho^H_n\colon\mcm_n\to H$ be the weight-graded stages of the $1$-minimal
model of $H$ furnished by Lemma~\ref{lem:graded-model}.  Write $K_1$ for the
kernel of the cup product $\bwedge^2H^1(A)\to H^2(A)$, which is the same for
$A$ and for $H$.  We show by induction on $n$ that $\mcm_n$ is also the $n$th
stage of the $1$-minimal model of $A$, and that there is a structural morphism
$\rho^A_n\colon\mcm_n\to A$ with
\begin{equation}
\label{eq:same-kernel}
\ker H^2(\rho^A_n)=\ker H^2(\rho^H_n) .
\end{equation}
Granting this for every $n$, Lemma~\ref{lem:colimit-i} below shows that $A$
is $1$-formal.  (The morphisms produced by the induction need not be
compatible: $\rho^A_{n+1}$ is replaced below by a morphism $f$ whose
restriction to $\mcm_n$ need not be $\rho^A_n$, so the colimit requires a
separate argument.)

For $n=1$ we have $\mcm_1=\bwedge V_1$ with $V_1=H^1(A)$ and $d=0$; choosing
cocycle representatives defines $\rho^A_1$ with $H^1(\rho^A_1)$ the identity,
and $H^2(\rho^A_1)\colon\bwedge^2V_1\to H^2(A)$ is the cup product, so both
sides of \eqref{eq:same-kernel} equal $K_1$.

Assume \eqref{eq:same-kernel} for $n$.  Then the $(n+1)$st stage of either
model is the same Hirsch extension $\mcm_{n+1}=\mcm_n\la V_{n+1}\ra$ with
$V_{n+1}\cong\ker H^2(\rho^A_n)=\ker H^2(\rho^H_n)$, and both morphisms extend
to it, the classes adjoined being killed at either end; fix an extension
$\rho^A_{n+1}$ of $\rho^A_n$.

The space $\ker H^2(\rho^H_{n+1})$ is finite dimensional, since
$\mcm_{n+1}$ is finitely generated, $H^1(A)$ being finite dimensional; let
$\xi_1,\dots,\xi_\ell$ be a basis of it.  By Theorem~\ref{thm:span-model},
each $\xi_j$ is the Massey cocycle class of a model defining system $s_j$ in
$\mcm_{n+1}$, of length $n+2$.  Put $\bs=\{s_1,\dots,s_\ell\}$
and let $\ov{f}(x)=[\rho^A_{n+1}(x)]$ for the generators $x$ of $\mcm_1$,
which are the cocycle generators of $\mcm_{n+1}$.  The model Massey product
$\la\mcm_{n+1},\bs,\ov{f}\ra$ is defined in $A$, witnessed by $\rho^A_{n+1}$,
and its Massey cocycles have degree $2$; by hypothesis it contains zero, so
there is a morphism $f\colon\mcm_{n+1}\to A$ with
\begin{equation}
\label{eq:f-kills}
[f(x)]=\ov{f}(x)\ \text{ for } x\in V_1
\qquad\text{and}\qquad
H^2(f)(\xi_j)=0\quad(1\le j\le\ell) .
\end{equation}

We claim that $f$ satisfies \eqref{eq:same-kernel} in stage $n+1$.  First, $f$
is a structural morphism: the differential of a $1$-minimal model is injective
on $V_{\ge2}$, so $Z^1(\mcm_{n+1})=V_1$ and $H^1(\mcm_{n+1})=H^1(\mcm_1)$,
whence $H^1(f)=H^1(\rho^A_{n+1})$ by \eqref{eq:f-kills}, an isomorphism onto
$H^1(A)$.  Next, the $\xi_j$ being a basis of $\ker H^2(\rho^H_{n+1})$, the
second half of \eqref{eq:f-kills} gives
$\ker H^2(f)\supseteq\ker H^2(\rho^H_{n+1})$.  For the reverse inclusion, let
$\xi\in\ker H^2(f)$ and decompose it by weight as $\xi=\xi_{(2)}+\xi'$, with
$\xi'$ of weight $n+2$, hence in $\ker H^2(\rho^H_{n+1})$
(Lemma~\ref{lem:graded-model}\ref{gm:3}).  Then $H^2(f)\xi'=0$ by what
precedes, so $H^2(f)\xi_{(2)}=0$.  But
$H^2(\mcm_{n+1})_{(2)}=\bwedge^2V_1/K_1$, the coboundaries of weight $2$ being
$d(V_2)=K_1$, and on it $H^2(f)$ is the map induced by the cup product of $A$
under the isomorphism $H^1(f)$, hence injective by the definition of $K_1$.
Therefore $\xi_{(2)}=0$, so that $\ker H^2(f)=\ker H^2(\rho^H_{n+1})$, and
taking $\rho^A_{n+1}=f$ completes the induction.
\end{proof}

\begin{lemma}
\label{lem:colimit-i}
Let $A$ be a cdga over a field $\k$ of characteristic zero, with $H^0(A)=\k$
and $H^1(A)$ finite dimensional, let $H=(H^\ast(A),0)$, and let
$\mcm=\bigcup_n\mcm_n$, with $\rho^H_n\colon\mcm_n\to H$, be the $1$-minimal
model of $H$.  Suppose that for every $n$ there is a morphism
$\phi_n\colon\mcm_n\to A$ inducing the identity on $H^1$ with
$\ker H^2(\phi_n)=\ker H^2(\rho^H_n)$.  Then $A$ is $1$-formal.
\end{lemma}

\begin{proof}
Write $K_n=\ker H^2(\rho^H_n)$, and let $\rho^A\colon\mcm^A\to A$ be the
$1$-minimal model of $A$, with stages $\mcm^A_n$; identify all the $H^1$ with
$H^1(A)$.  For $k\le n$ the restriction of $\phi_n$ to $\mcm_k$ has kernel
$H^2(i)^{-1}(K_n)=K_k$ on $H^2$, so $(\mcm_n,\phi_n)$ is an $n$th stage of a
$1$-minimal model of $A$.  By uniqueness of the stages of $1$-minimal models,
the set $X_n$ of cdga isomorphisms $\theta\colon\mcm_n\to\mcm^A_n$ inducing the
identity on $H^1$ and with $H^2(\theta)(K_n)=\ker H^2(\rho^A_n)$ is nonempty.

For $q=1$ the stages are Chevalley--Eilenberg complexes:
$\mcm_n=C^\ast(\mf g_n)$ and $\mcm^A_n=C^\ast(\mf g^A_n)$ for finite-dimensional
nilpotent Lie algebras, with $\mf g_n=\mf g_{n+1}/\G_{n+1}\mf g_{n+1}$ and
likewise for $A$, the inclusion $\mcm_n\subseteq\mcm_{n+1}$ being dual to the
quotient map \cite{Sullivan}.  Cdga isomorphisms $\mcm_n\to\mcm^A_n$ are dual
to Lie algebra isomorphisms $\mf g^A_n\to\mf g_n$, which preserve the lower
central series; so every $\theta\in X_{n+1}$ restricts to an isomorphism
$\mcm_n\to\mcm^A_n$, which lies in $X_n$ by the kernel computation above.

Let $G_n$ be the group of cdga automorphisms of $\mcm_n$ inducing the identity
on $H^1$ and preserving $K_n$.  Dually, $G_n$ is the group of automorphisms $a$
of $\mf g_n$ inducing the identity on $\mf g_n/\G_2\mf g_n$ and preserving
$K_n$ in the induced action on $H^2(\mf g_n)$; since
$(a-1)(\G_k\mf g_n)\subseteq\G_{k+1}\mf g_n$, it is a unipotent algebraic group
over $\k$.  If $\theta\in X_n$ then $X_n=\theta\circ G_n$, restriction defines
homomorphisms $r_n\colon G_{n+1}\to G_n$ of algebraic groups, and the
restriction maps $X_{n+1}\to X_n$ are equivariant along them.

For $m\ge n$ put $r_{m,n}=r_n\circ\dots\circ r_{m-1}$ and let $\mf u_n$ be the
Lie algebra of $G_n$.  In characteristic zero the exponential map
$\mf u_n\to G_n(\k)$ is bijective and $r_{m,n}(\exp X)=\exp(dr_{m,n}X)$, so
$r_{m,n}(G_m(\k))=\exp(\mf s_{m,n})$ with $\mf s_{m,n}=dr_{m,n}(\mf u_m)$.
These subspaces of $\mf u_n$ decrease with $m$, hence are constant for
$m\ge m(n)$.  The image $Y_{m,n}$ of $X_m\to X_n$ equals
$\bar\theta\circ r_{m,n}(G_m(\k))$ for any $\bar\theta$ in it; so the
$Y_{m,n}$ decrease with $m$ and are constant, say equal to $Y_n$, for
$m\ge m(n)$.  The restriction $Y_{n+1}\to Y_n$ is surjective: given $y\in Y_n$,
choose $m\ge\max\bigl(m(n),m(n+1)\bigr)$ and $x\in X_m$ mapping to $y$; the
image of $x$ in $X_{n+1}$ lies in $Y_{m,n+1}=Y_{n+1}$ and maps to $y$.  Hence
there are $\theta_n\in Y_n$ with $\theta_{n+1}|_{\mcm_n}=\theta_n$ for all $n$.
Their union $\theta\colon\mcm\to\mcm^A$ is an isomorphism, so
$A\xleftarrow{\rho^A\theta}\mcm\xrightarrow{\rho^H}H$ is a roof of
$1$-quasi-isomorphisms and $A$ is $1$-formal.
\end{proof}

\begin{remark}
\label{rem:formal-scope}
The proof uses characteristic zero through the theory of $1$-minimal models
and Lemma~\ref{lem:colimit-i}; the construction of the defining systems in
Theorem~\ref{thm:span-model} is characteristic free.  In setting~\ref{ii} the
proof does not transcribe:
\begin{enumerate}[label=\textup{(\alph*)}, itemsep=1pt]
\item\label{fs:a} model defining systems inside a minimal model may realize
nothing (Example~\ref{ex:heis-strict});
\item\label{fs:b} the weight-graded model of Lemma~\ref{lem:graded-model} has
no naive analogue (Proposition~\ref{prop:degenerate},
Examples~\ref{ex:nonhomog} and~\ref{ex:trivial-ext-ii});
\item\label{fs:c} over $\Z$, the freeness of the kernels and of the modules
$V_{n+1}$ has to be checked.
\end{enumerate}
The route of \S\ref{sect:formality-ii} resolves all three, the last by
Proposition~\ref{prop:formal-assoc}; what remains open is the colimit step over
$\Z$ (Remark~\ref{rem:Z-colimit}).
\end{remark}

\section{Formality in setting \texorpdfstring{$\mcc_2$}{C2}}
\label{sect:formality-ii}

In this section $R=\Z$ or $\F_p$, and $A$ is a binomial cup-one $R$-dga with
$H^0(A)=R$ and $H^1(A)$ finitely generated and free.  For a colimit of Hirsch
extensions $\mcm=(\T_R(\bbX),d)$ we write $\mm=\T^1_R(\bbX)$, so that
$\T_R(\bbX)=T(\mm)$ as a graded algebra, with $R$-basis of $\mm$ the binomial
monomials $\z_I$; generators have stages as in the proof of
Theorem~\ref{thm:star-holds}.  We first show why the proof of
Theorem~\ref{thm:formal-q1} does not transcribe, and then prove
Theorem~\ref{thm:E}.

\subsection{The formal object is degenerate}
\label{subsec:degenerate}

Recall from \cite[Defs.~3.4 and 3.6]{Porter-Suciu-topappl} that in a cup-one
dga $F$ the module $B=R\oplus F^1$ is a commutative ring under
$(r,a)(s,b)=(rs,rb+sa+a\cup_1b)$, with $F^1$ an ideal; that there is a
well-defined linear map $\circ\colon D^2(F)\ot D^2(F)\to D^2(F)$ with
\begin{equation}
\label{eq:circ}
(u\cup v)\circ(w\cup z)=(u\cup_1w)\cup(v\cup_1z) ,
\end{equation}
where $D^2(F)\subseteq F^2$ is the submodule spanned by the products $a\cup b$
with $a,b\in F^1$;
and that the cup-$d$ formula
$d(a\cup_1b)=-a\cup b-b\cup a+da\cup_1b+db\cup_1a-da\circ db$ holds for
$a,b\in F^1$ with $da,db\in D^2(F)$.  Binomial
means that $B$ is a binomial ring ($R=\Z$), respectively that $b^p=b$ for all
$b\in B$ ($R=\F_p$).  In particular, the trivial cup-one structure of
\cite[Ex.~3.7]{Porter-Suciu-topappl} is binomial only when $F^1=0$: if
$0\ne b\in F^1$ and $\cup_1=0$, then $b^p=0\ne b$ in $B$ over $\F_p$, while
over $\Z$ the identity $i!\binom{b}{i}=(-1)^{i-1}(i-1)!\,b$ would make $b$
divisible by every $i$, which is impossible when $F^1$ is free.

\begin{proposition}
\label{prop:degenerate}
Let $F$ be a binomial cup-one $R$-dga with $d=0$ on $F^1$, and $F^1$ free of
finite rank $n$.
\begin{enumerate}[label=\textup{(\arabic*)}, itemsep=2pt]
\item \label{d1}
If $R=\Z$, or $R=\F_p$ with $p$ odd, then $a\cup b=0$ for all
$a,b\in F^1$.
\item \label{d2}
If $R=\F_2$, then $F^1$ has a basis $e_1,\dots,e_n$ with
$e_i\cup e_j=0$ for $i\ne j$.
\end{enumerate}
\end{proposition}

\begin{proof}
\emph{Step 1.}  Since $d=0$ on $F^1$, the cup-$d$ formula gives
$a\cup b=-b\cup a$.  If $R=\Z$ or $p$ is odd,
\cite[Cor.~7.11]{Porter-Suciu-agt} gives $a\cup a=-d\z_2(a)=0$.

\emph{Step 2.}  Let $e,e'\in F^1$ with $e\cup_1e=e$, $e'\cup_1e'=e'$ and
$e\cup_1e'=0$.  By \eqref{eq:circ},
$e\cup e'=(e\cup_1e)\cup(e'\cup_1e')=(e\cup e')\circ(e\cup e')$.  Since $\circ$
is well defined on $D^2(F)$ and $e\cup e'=-e'\cup e$ there,
\[
(e\cup e')\circ(e\cup e')=-(e'\cup e)\circ(e\cup e')
=-(e'\cup_1e)\cup(e\cup_1e')=0 .
\]
Hence $e\cup e'=0$.  This step uses only the first half of Step~1, so it is
valid for all $R$.

\emph{Step 3: $R=\F_p$.}  $B$ is a commutative $\F_p$-algebra of dimension
$n+1$ in which every element is a root of $t^p-t$, which has simple roots in
$\F_p$; hence $B$ is reduced and $B\cong\F_p^{n+1}$.  The augmentation
$B\to B/F^1=R$ is one of the coordinate projections, so the remaining $n$
primitive idempotents $e_1,\dots,e_n$ lie in $F^1$ and form a basis of it.
They satisfy the hypotheses of Step~2 pairwise, so $e_i\cup e_j=0$ for $i\ne j$.
This is (2); for $p$ odd, Step~1 adds $e_i\cup e_i=0$, and (1) follows by
bilinearity.

\emph{Step 4: $R=\Z$.}  $D^2(F)$ is a finitely generated abelian group, so it
suffices to show $D^2(F)\ot\Z_p=0$ for every prime $p$, where $\Z_p$ denotes the
$p$-adic integers.  For $b\in B$ we have
$b^p-b\equiv b(b-1)\cdots(b-p+1)=p!\binom{b}{p}\equiv0\pmod{pB}$, so, as in
Step~3, $B/pB\cong\F_p^{n+1}$ compatibly with the augmentation.  Since
$B\ot\Z_p$ is $p$-adically complete, these idempotents lift to orthogonal
idempotents $\epsilon_0,\dots,\epsilon_n$ of $B\ot\Z_p$ with sum $1$; each
$\epsilon_i(B\ot\Z_p)$ is free with reduction $\F_p$, hence equals
$\Z_p\epsilon_i$.  Numbering so that the augmentation sends $\epsilon_0$ to $1$,
the $\epsilon_1,\dots,\epsilon_n$ form a $\Z_p$-basis of $F^1\ot\Z_p$.  The
operations $\cup,\cup_1,\circ$ extend $\Z_p$-linearly and \eqref{eq:circ}
persists, so Step~2 gives $\epsilon_i\cup\epsilon_j=0$ for $i\ne j$.  Writing
$\epsilon_i=\sum_kc_kh_k$ over a $\Z$-basis $(h_k)$ of $F^1$, Step~1 gives
$\epsilon_i\cup\epsilon_i=\sum_kc_k^2\,h_k\cup h_k
+\sum_{k<l}c_kc_l(h_k\cup h_l+h_l\cup h_k)=0$.  Hence
$D^2(F)\ot\Z_p=0$.
\end{proof}

\begin{corollary}
\label{cor:degenerate}
If $A$ is joined by a zig-zag of $1$-quasi-isomorphisms in
setting~\ref{ii} to an object with zero differential, then all cup products
$H^1(A)\ot H^1(A)\to H^2(A)$ vanish when $R=\Z$ or $\F_p$ with $p$ odd, and
are diagonal in a suitable basis when $R=\F_2$.  In particular the cochain
algebra of $S^1\times S^1$ is not $1$-formal in this sense over $\Z$.  Thus,
whatever cup-one product $H^\ast(A)$ may inherit
\textup{(}cf.\ \cite[Question~3.9]{Porter-Suciu-topappl}\textup{)},
$(H^\ast(A),0)$ is not a binomial cup-one dga once some product of two classes
in $H^1(A)$ is nonzero, for $R=\Z$ or $\F_p$ with $p$ odd.
\end{corollary}

\subsection{Weights and the trivial extension}
\label{subsec:weights-ii}

For $x\in\bbX$ write $\delta_x$ for its indicator function, and recall the
formula \eqref{eq:d-mu} for the differential of $p\in\mm$.

\begin{lemma}
\label{lem:bilinear}
Let $x,y\in\bbX$ be generators of stage $1$.  The coefficient of $x\ot y$ in
$dp$ is $p(\delta_x)+p(\delta_y)-p\bigl(\mu(\delta_x,\delta_y)\bigr)$.
\end{lemma}

\begin{proof}
Write $F(a,a')$ for the right side of \eqref{eq:d-mu}.  Every term of
$\tau(z)$ has a factor in $a$ and a factor in $a'$, so $\mu(a,0)=a$ and
$\mu(0,a')=a'$, whence $F(a,0)=F(0,a')=0$.  The coefficient of
$\z_{\delta_x}(a)\z_{\delta_y}(a')$ is the mixed finite difference
$F(\delta_x,\delta_y)-F(\delta_x,0)-F(0,\delta_y)+F(0,0)=F(\delta_x,\delta_y)$.
\end{proof}

\begin{example}
\label{ex:nonhomog}
Let $\mcm_2=\T_\Z(x_1,x_2,z)$ with $dz=x_1\ot x_2$, and give $x_i$ weight $1$,
$z$ weight $2$, and $\z_I$ weight $\sum_xI(x)\wt(x)$.  Then
\begin{align*}
d(x_2z)&=-x_2\ot z-z\ot x_2+x_1x_2\ot x_2+2\,x_1\ot\z_2(x_2)+x_1\ot x_2 ,\\
d\z_2(z)&=-z\ot z+x_1\ot x_2z+x_1z\ot x_2-2\,\z_2(x_1)\ot\z_2(x_2)\\
&\qquad-\z_2(x_1)\ot x_2-x_1\ot\z_2(x_2)-x_1\ot x_2 .
\end{align*}
The element $x_2z$ has weight $3$, but $d(x_2z)$ has a term of weight $2$; and
$d\z_2(z)$ has terms of weights $2$, $3$ and $4$.  The source is the identity
$\z_2(-t)=\z_2(t)+t$ in \eqref{eq:d-mu}, together with $\cup_1$-products such
as $x_2\cup_1x_2=2\z_2(x_2)+x_2$, which drop weight.  The formula of
Remark~\ref{rem:naive-fails}, with $dz=y\ot y$, exhibits the same phenomenon:
it contains $-y\ot y$ and $-y\ot\z_2(y)-\z_2(y)\ot y$, of weights $2$ and $3$,
in $d\z_2(z)$, of weight $4$.  In setting~\ref{ii} the natural weight is
therefore only a filtration.  At weight $3$ one can restore homogeneity by
replacing $x_iz$ with $x_iz-z$, but we know of no general construction of a
grading.  (These formulas, and those of the next two examples, were checked by
exact computation in $\T_\Z(\bbX)$ from \eqref{eq:d-mu}.)
\end{example}

\begin{example}
\label{ex:trivial-ext-ii}
Let $w$ be a stage-$2$ generator with $dw=x_1\ot x_2-x_3\ot x_4$, representing
the relation $e_1e_2=e_3e_4$ in a cohomology algebra in which $e_1e_2\ne0$.  If
$dw=\sum_{x,y}c_{xy}\,x\ot y$, then $\mu(\delta_x,\delta_y)(w)=-c_{xy}$, so by
Lemma~\ref{lem:bilinear} the $V_1\ot V_1$-component of $d\z_2(w)$ is
$-\sum_{x,y}\binom{c_{xy}+1}{2}\,x\ot y$, which here is
\[
-\tbinom{2}{2}\,x_1\ot x_2-\tbinom{0}{2}\,x_3\ot x_4=-x_1\ot x_2 ,
\]
not $-dw$.  So the algebra map $f$ with $f(x_i)=e_i$ that kills every other
basis element $\z_I$ of $\mm$ satisfies $f(dw)=0$ but
$f(d\z_2(w))=-e_1e_2\ne0$.  Similarly, for $dw=2\,x_1\ot x_2$ with
$2e_1e_2=0\ne e_1e_2$ one gets $f(d\z_2(w))=-3e_1e_2\ne0$.  The proof of
Lemma~\ref{lem:trivial-ext} checks $f\circ d=0$ only on $\bbX$, which suffices
only when the target is a binomial cup-one dga, and then, by
Proposition~\ref{prop:degenerate}, the conclusion is vacuous.
\end{example}

\begin{example}
\label{ex:heis-strict}
In $\mcm_2$ of Example~\ref{ex:nonhomog}, the cocycles
\[
\omega_1=x_1\ot z-\z_2(x_1)\ot x_2 ,\qquad
\omega_2=z\ot x_2-x_1\ot\z_2(x_2)
\]
represent a $\Z$-basis of $H^2(\mcm_2)\cong\Z^2$; they are the Massey products
$\la x_1,x_1,x_2\ra$ and $\la x_1,x_2,x_2\ra$, and they are the classes killed
in the next stage of the $1$-minimal model of $S^1\vee S^1$.  Here
$Z^1(\mcm_2)=\Z x_1\oplus\Z x_2$ and $I_{\ge2}\cap\mm=\Z z$.  In a model
defining system of length $\ge3$ every term of $mc(s)$ has a factor that is a
strictly upper-triangular entry, so
$mc(s)\in\spn\{x_i\ot z,\ z\ot x_i,\ z\ot z\}$.  The differentials of these five
elements are $-x_i\ot x_1\ot x_2$, $x_1\ot x_2\ot x_i$ and
$x_1\ot x_2\ot z-z\ot x_1\ot x_2$, which are linearly independent.  Hence
$mc(s)=0$: no model defining system in $\mcm_2$ realizes a nonzero class, and
the conclusion of Lemma~\ref{lem:model-choice} fails in setting~\ref{ii}.
\end{example}

Thus the ingredients of the proof of Theorem~\ref{thm:formal-q1},
Lemmas~\ref{lem:graded-model}, \ref{lem:trivial-ext}
and~\ref{lem:model-choice}, have no direct analogue in setting~\ref{ii},
whereas Proposition~\ref{prop:weight-ii} uses only that $\mcm$ is a
weight-graded tensor algebra.  We therefore build the formal model among dgas,
where it is such a tensor algebra, and bring the defining systems back to
setting~\ref{ii} afterwards.

\subsection{The associative formal model}
\label{subsec:assoc-model}

By a \emph{quasi-free} dga we mean $(T(W),d)$, the tensor algebra on a free
$R$-module $W$ concentrated in degree $1$, with $d(W)\subseteq W\ot W$.  Maps
of dgas out of $T(W)$ are determined by arbitrary linear maps on $W$, and are
chain maps as soon as they commute with $d$ on $W$.

\begin{lemma}
\label{lem:assoc-ext}
Let $(T(W),d)$ be quasi-free with $W$ of finite rank, let $U$ be free of finite
rank in degree $1$ with basis $(u_l)$, and let $\delta\colon U\to Z^2(T(W))$ be
linear with $U\to H^2(T(W))$ injective.  Extend $d$ to $T(W\oplus U)$ by
$d|_U=\delta$.  Then:
\begin{enumerate}[label=\textup{(\arabic*)}, itemsep=2pt]
\item $H^1(T(W\oplus U))=H^1(T(W))=Z^1(T(W))$;
\item every $2$-cocycle has the form
$\omega=\omega_0+\sum_la_l\ot u_l+\sum_lu_l\ot b_l$ with $\omega_0\in T^2(W)$,
$a_l,b_l\in Z^1(T(W))$ and
$d\omega_0=\sum_l(a_l\ot\delta u_l-\delta u_l\ot b_l)$; and there is an exact
sequence
\[
\begin{tikzcd}[column sep=20pt]
0\ar[r]& H^2(T(W))/[\delta U]\ar[r]&  H^2(T(W\oplus U))\ar[r, "\kappa"] 
&\mck \ar[r]&0 ,
\end{tikzcd}
\]
where $\kappa[\omega]=\bigl((a_l)_l,(b_l)_l\bigr)$ and, writing
$Z=Z^1(T(W))$, the module $\mck\subseteq Z^{\oplus U}\oplus Z^{\oplus U}$
consists of the families with
\[
\textstyle\sum_l\bigl([a_l][\delta u_l]-[\delta u_l][b_l]\bigr)=0
\quad\text{in } H^3(T(W)) .
\]
In particular $\mck$ is a submodule of a free module of finite rank.
\end{enumerate}
\end{lemma}

\begin{proof}
A $1$-cochain $\beta+\sum_lr_lu_l$ ($\beta\in W$) has differential
$d\beta+\sum_lr_l\delta u_l$; if this vanishes then $\sum_lr_l[\delta u_l]=0$,
so $r=0$.  This gives (1).  Write a $2$-cochain as
$\omega=\omega_0+\sum_la_l\ot u_l+\sum_lu_l\ot b_l+\sum_{k,l}c_{kl}u_k\ot u_l$.
The components of $d\omega$ in $T^2(W)\ot U$, $U\ot T^2(W)$ and $T^3(W)$ are
\[
\sum_l\Bigl(da_l+\sum_kc_{kl}\delta u_k\Bigr)\ot u_l, \quad
-\sum_ku_k\ot\Bigl(db_k+\sum_lc_{kl}\delta u_l\Bigr), \quad 
d\omega_0-\sum_la_l\ot\delta u_l+\sum_l\delta u_l\ot b_l .
\]
If $\omega$ is a cocycle, the first gives $\sum_kc_{kl}[\delta u_k]=0$, hence
$c_{kl}=0$ and $da_l=0$; likewise $db_k=0$; the third is the stated equation.
Coboundaries $d(\beta+\sum_lr_lu_l)$ lie in $T^2(W)$.  Hence $\kappa$ is well
defined, its kernel consists of the classes of cocycles $\omega_0\in T^2(W)$
modulo $d(W)+\delta(U)$, and its image is $\mck$ by the stated equation.
\end{proof}

Let $H$ be a graded $R$-algebra with $H^0=R$ and $H^1$ free of finite rank
(below, $H=H^\ast(A)$), put $V_1=H^1$, and let $\tilde K_1$ be the kernel of
the multiplication $V_1\ot V_1\to H^2$.

\begin{construction}
\label{con:formal-assoc}
Put $\mcn_1=(T(V_1),0)$, with $V_1$ of weight $1$, and let
$\epsilon_1\colon\mcn_1\to(H,0)$ be the algebra map extending the identity of
$V_1$.  Given a weight-graded quasi-free $\mcn_n=T(V_{\le n})$ and a dga map
$\epsilon_n$ which is the identity on $V_1$ and zero on $V_{\ge2}$, let
$K_n=\ker H^2(\epsilon_n)$.  By Proposition~\ref{prop:formal-assoc} below
\textup{(}at stage $n$\textup{)}, $K_n$ is free with a weight-homogeneous basis
$(\xi_j)$; choose weight-homogeneous cocycle representatives $\omega_j$, let
$V_{n+1}$ be free on symbols $v_j$ of weight $\wt(\xi_j)$, set $dv_j=\omega_j$,
and extend $\epsilon_n$ by zero on $V_{n+1}$.  Put $\mcn=\bigcup_n\mcn_n$ and
$\epsilon=\bigcup_n\epsilon_n$.  We call $\mcn$ the \emph{associative formal
model} of $H$.
\end{construction}

\begin{proposition}
\label{prop:formal-assoc}
Let $R$ be a principal ideal domain, e.g.\ $\Z$ or $\F_p$.  For every $n\ge1$:
\begin{enumerate}[label=\textup{(\alph*)}, itemsep=2pt]
\item\label{fa:a}
$d$ is weight homogeneous, $\epsilon_n$ is a dga map, and
$H^1(\mcn_n)=Z^1(\mcn_n)=V_1$.
\item\label{fa:b}
$K_1=\tilde K_1$, of weight $2$.  For $n\ge2$,
$H^2(\mcn_n)_{(2)}=V_1\ot V_1/\tilde K_1$, which $\epsilon_n$ maps injectively
to $H^2$, and $K_n=\bigoplus_{w\ge3}H^2(\mcn_n)_{(w)}=H^2(\mcn_n)_{(n+1)}$.
\item\label{fa:c}
$K_n$ is free of finite rank.
\item\label{fa:d}
$V_k$ is concentrated in weight $k$; in particular the generators of weight
$1$ are those of $V_1$, and those of weight $\ge2$ are those of stage $\ge2$.
\item\label{fa:e}
$\epsilon\colon\mcn\to(H,0)$ is a $1$-quasi-isomorphism.
\item\label{fa:f}
For $n\ge2$, every basis element $\xi_j$ of $K_n$ is $[mc(s)]$ for a matric
defining system $s$ in $\mcn_n$ of length $n+1$ whose diagonal entries have
entries in $V_1$ and whose strictly upper-triangular entries have entries in
the span of the generators of stage $\ge2$.
\end{enumerate}
\end{proposition}

\begin{proof}
All assertions are proved together by induction on $n$; \ref{fa:d} for
$V_{\le n}$ is used in \ref{fa:a} and \ref{fa:b} at stage $n$, and yields
\ref{fa:d} for $V_{n+1}$.  Homogeneity of $d$ holds by construction.  The map
$\epsilon_n$ commutes with $d$ on generators: on $V_1$ trivially, and on
$v\in V_{\ge2}$ because $\epsilon_n(dv)$ is either an element of $\tilde K_1$
mapped to $H^2$ (for $v\in V_2$), or, if $\wt(v)\ge3$, a sum of products having
a factor of weight $\ge2$, which lies in $V_{\ge2}$ by \ref{fa:d}.  The
statement about $H^1$ follows from Lemma~\ref{lem:assoc-ext}(1) by induction,
since the classes $[dv_j]=\xi_j$ are linearly independent.

For \ref{fa:b}: $H^2(\mcn_1)=V_1\ot V_1$ and $H^2(\epsilon_1)$ is the
multiplication, so $K_1=\tilde K_1$.  For $n\ge2$, the degree-$2$ elements of
weight $2$ form $V_1\ot V_1$, all cocycles, and the coboundaries of weight $2$
form $d(V_2)=\tilde K_1$, since $V_2$ is the only part of $V$ of weight $2$.  A
degree-$2$ element of weight $\ge3$ has a tensor factor in $V_{\ge2}$, so
$\epsilon_n$ kills it.  As $H^2(\mcn_n)$ is weight graded, $K_n$ is the sum of
$\ker(V_1\ot V_1/\tilde K_1\to H^2)=0$ and all weight pieces of weight
$\ge3$; that these are concentrated in weight $n+1$ is shown next.

For \ref{fa:c} and \ref{fa:d}, apply Lemma~\ref{lem:assoc-ext} with
$W=V_{\le n}$ and $U=V_{n+1}$, so that $[\delta U]=K_n$.  The map induced by
$\epsilon_{n+1}$ on $H^2(\mcn_n)/K_n$ is injective, so $\kappa$ is injective on
$K_{n+1}$.  Thus $K_{n+1}$ embeds in $\mck$, hence is finitely generated and
torsion free, hence free; the base case $K_1=\tilde K_1\subseteq V_1\ot V_1$ is
clear.  Moreover $H^2(\mcn_n)/K_n$ is concentrated in weight $2$, and $\kappa$
preserves weight, with $a_l,b_l\in Z^1=V_1$ of weight $1$; so $K_{n+1}$ is
concentrated in weights $1+\wt(u)$, $u\in V_{n+1}$, that is, in weight $n+2$
if $V_{n+1}$ has weight $n+1$.  Since $V_2$ has weight $2$, induction gives
\ref{fa:d} and the last equality of \ref{fa:b}.

For \ref{fa:e}: $H^1(\epsilon)$ is the identity of $V_1$, and a class in
$H^2(\mcn)=\operatorname{colim}_nH^2(\mcn_n)$ killed by $\epsilon$ comes from
$K_n$ for some $n$, and dies in $\mcn_{n+1}$.

For \ref{fa:f}: $\mcn_n=T(\mm)$ with $\mm=V_{\le n}$ satisfies the standing
hypotheses of \S\ref{subsec:weight-ii}, with weight pieces free of finite rank,
so Proposition~\ref{prop:weight-ii} applies to a weight-homogeneous
representative of $\xi_j$, of weight $n+1$.  Its system has diagonal entries
in $\mm^{(1)}=V_1$ and strictly upper-triangular entries that are weight
homogeneous of weight $\ge2$ in $\mm$, hence $R$-combinations of generators of
stage $\ge2$ by \ref{fa:d}.
\end{proof}

For $H^1$ of rank $2$ and $H^2=0$, for instance, the ranks of
$V_1,\dots,V_5$ are $2,4,8,16,32$, matching the PBW count of binomial
monomials in the $1$-minimal model of the free group (checked by machine,
together with a case with $H^2=\Z/2$).

\begin{remark}
\label{rem:assoc-bigraded}
Give each generator in $V_k$ lower degree $k-1$, and each monomial the sum of
the lower degrees of its factors, that is, its weight minus its tensor length.
Since $d$ preserves weight and is quadratic on generators, it lowers the lower
degree by one; and by Proposition~\ref{prop:formal-assoc}\ref{fa:b}
and~\ref{fa:e}, $H^{\le2}(\mcn)$ is concentrated in lower degree $0$, where
$\epsilon$ is bijective in degree $1$ and injective in degree $2$.  Thus
$\mcn$ is a degree-one, $1$-truncated version of the bigraded tensor model
of $H$ constructed by El~Haouari \cite[\S2.1]{El-H}, the associative
counterpart of the bigraded model of Halperin and Stasheff
\cite{Halperin-Stasheff}.  There $H$ is a connected graded algebra, the differential
is homogeneous of lower degree $-1$, and $\rho\colon(T(V),d)\to(H,0)$ induces an
isomorphism $H_0(T(V),d)\cong H$, with $H_+(T(V),d)=0$
\cite[Prop.~2.1.1]{El-H}.
\end{remark}

\subsection{Binomialization}
\label{subsec:binomialization}

\begin{construction}
\label{con:binom}
Let $\wdt\bbX$ be a basis of $V=\bigoplus_kV_k$ adapted to stages, with
$\wdt\bbX_k$ a basis of $V_k$ and $\wdt\bbX^n=\bigcup_{k\le n}\wdt\bbX_k$, and
let $\wdt\mcn_n=\T_R(\wdt\bbX^{n})$, with differential defined on a generator
$\tilde x$ of stage $k$ by the same element
$d\tilde x\in T^2(R\wdt\bbX^{k-1})\subseteq\T^2_R(\wdt\bbX^{k-1})$ as in
$\mcn_n$, and extended to $\T_R(\wdt\bbX^{n})$ as in
\cite[Thm.~7.3]{Porter-Suciu-agt}.
\end{construction}

\begin{lemma}
\label{lem:binom}
For every $n$:
\begin{enumerate}[label=\textup{(\arabic*)}, itemsep=2pt]
\item\label{bn:1}
$\wdt\mcn_n$ is a finite model colimit of Hirsch extensions in
setting~\ref{ii}, with first stage $\wdt\mcn_1=\T_R(\wdt\bbX_{1})$ of zero
differential on generators.
\item\label{bn:2}
The tensor algebra $T(R\wdt\bbX^{n})$ is a sub-dga of $\wdt\mcn_n$, equal to
$\mcn_n$.
\item\label{bn:3}
For any binomial cup-one dga $A$, restriction is a bijection from binomial
cup-one morphisms $\wdt\mcn_n\to A$ to dga morphisms $\mcn_n\to A$.
\item\label{bn:4}
The systems of Proposition~\ref{prop:formal-assoc}\ref{fa:f} are model
defining systems in $\wdt\mcn_n$, and for such systems $\bs$ and any map
$\bar f$ on the generators of $\wdt\mcn_1$ the model Massey product
$\la\wdt\mcn_n,\bs,\bar f\ra$ in $A$ equals the set of tuples
$\bigl([\phi(mc(s_i))]\bigr)_i$, with $\phi\colon\mcn_n\to A$ a dga morphism
satisfying $[\phi(x)]=\bar f(x)$ for the generators $x$ of $\mcn_1$.
\end{enumerate}
\end{lemma}

\begin{proof}
By \cite[Thm.~6.6]{Porter-Suciu-agt} it suffices to check $d^2=0$ on
generators.  There $d$ acts on $d\tilde x\in T(R\wdt\bbX)$ by the Leibniz rule,
i.e.\ as in $\mcn_n$, where $d^2=0$.  The same observation shows that
$T(R\wdt\bbX)$ is closed under $d$, with the differential of $\mcn_n$, which
gives \ref{bn:2}, and that $d\tilde x$ is a cocycle of the previous stage.  So
$\wdt\mcn_n$ is a finite colimit of Hirsch extensions.  For a generator of
stage $\ge3$, each term of $d\tilde x$ has a factor of weight $\ge2$, i.e.\ of
stage $\ge2$ by Proposition~\ref{prop:formal-assoc}\ref{fa:d}; hence
$d\tilde x\in I_{\ge2}$; and $d\tilde x\ne0$ for generators of stage
$\ge2$, since $Z^1(\mcn_n)=V_1$ by
Proposition~\ref{prop:formal-assoc}\ref{fa:a}.  This completes \ref{bn:1}.  For \ref{bn:3}: a
binomial morphism $F$ restricts to a dga morphism.  Conversely, a dga morphism
$\phi$ determines a binomial algebra map $F$ with the same values on
$\wdt\bbX$ \cite[Lem.~6.2]{Porter-Suciu-agt}, and
$F(d\tilde x)=\phi(d\tilde x)=d\phi(\tilde x)$ because $d\tilde x$ lies in
$T(R\wdt\bbX)$, where $F$ and $\phi$ agree; so $F$ is a chain map by
\cite[Lem.~6.3]{Porter-Suciu-agt}.  For \ref{bn:4}: the strictly
upper-triangular entries lie in $R\wdt\bbX_{\ge2}\subseteq I_{\ge2}$ and the
length is at least $3$.  Since $mc(s_i)\in\mcn_n$, the value sets coincide by
\ref{bn:3}, the condition of lying over $\bar f$ involving only the
generators of $\wdt\mcn_1$, which by \ref{bn:1} are the cocycle generators of
$\wdt\mcn_n$.
\end{proof}

The model colimits $\wdt\mcn_n$ are not minimal: for instance
$\tilde y-\z_2(x)$ is a new $1$-cocycle when $d\tilde y=-x\ot x$.  This is
harmless, since Definition~\ref{def:model-mp} does not ask for minimality.

\begin{example}
\label{ex:heis-mp}
Let $A=C^\ast(N;\Z)$, where $N$ is the Heisenberg nilmanifold; thus
$H^1=\Z e_1\oplus\Z e_2$, and all products of two classes of degree $1$
vanish.  Let
$\mcm'=\T_\Z(a,b,c,z_1,z_2)$ with $dz_1=a\ot b$ and $dz_2=b\ot c$, and let $s$
have diagonal $(a,b,c)$ and $a_{1,2}=z_1$, $a_{2,3}=z_2$, so that
$mc(s)=a\ot z_2+z_1\ot c$; this is a model defining system.  Take the marking
$a\mapsto e_1$ and $b,c\mapsto e_2$.  Since $z_1,z_2$ are free generators, the
value set of $\la\mcm',\{s\},\bar f\ra$ is the classical Massey product
$\la e_1,e_2,e_2\ra$, a single nonzero class, represented in the $1$-minimal
model by $\omega_2$ of Example~\ref{ex:heis-strict}.  So a model Massey product
detects that $A$ is not $1$-formal, although by Example~\ref{ex:heis-strict} none
on the minimal model does.  The point is the noninjective marking: the
primitive $-\z_2(x_2)$ of $x_2\ot x_2$ is replaced by a free generator.
\end{example}

\subsection{A lifting lemma}
\label{subsec:lifting-ii}

Let $\Delta=C^\ast(\Delta^1;R)$, with basis $t_0,t_1,u$ and $dt_0=-u=-dt_1$, as
in \cite[Ex.~3.4]{Porter-Suciu-agt}.  A \emph{homotopy} between dga maps
$f_0,f_1\colon\mcm\to E$ is a dga map $\Phi\colon\mcm\to E\ot\Delta$ with
$\ev_i\Phi=f_i$, where $\ev_i\colon E\ot\Delta\to E$ is the restriction to the
$i$th endpoint; homotopic maps induce the same map in cohomology.

\begin{lemma}
\label{lem:assoc-lift}
Let $\mcm$ be a colimit of Hirsch extensions in setting~\ref{ii}, let
$\psi\colon B\to E$ be a $1$-quasi-isomorphism of $R$-dgas, and
$f\colon\mcm\to E$ a dga map.  Then there is a dga map $g\colon\mcm\to B$
with $\psi g\simeq f$.
\end{lemma}

\begin{proof}
Let $P=B\times_E(E\ot\Delta)$, formed via $\psi$ and $\ev_0$, with projection
$r\colon P\to B$, $j(b)=(b,\psi(b)\ot1)$, $q(b,\gamma)=\ev_1\gamma$, and
$\Gamma(b,\gamma)=\gamma$.  Then $rj=\mathrm{id}$; $r$ is surjective with
kernel $E\ot\ker(\ev_0)$, which is acyclic, so $r$ is a quasi-isomorphism;
$\Gamma$ is a homotopy from $\psi r$ to $q$, so $q$ is a
$1$-quasi-isomorphism; and $q$ is surjective, since $e=q(0,e\ot t_1)$.  The
long exact sequence of $0\to\ker q\to P\to E\to0$ gives $H^2(\ker q)=0$.

By the second assertion of Theorem~\ref{thm:star-holds}, the basis
$\{\z_I\}$ of $\mm$ can be well-ordered, refining $\mathbf w$, so that
$d\z_I\in T(\mm_{<I})$ for each $I$.  Define $\hat g(\z_I)\in P^1$ by
transfinite induction: choose $b$ with
$q(b)=f(\z_I)$.  Then $\hat g(d\z_I)-db$ is a cocycle, since $\hat g$ is
already a chain map on $T(\mm_{<I})$, and it lies in $\ker q$; so it equals
$dc$ with $c\in(\ker q)^1$.  Put $\hat g(\z_I)=b+c$.  Then $q\hat g=f$, and
$g=r\hat g$ satisfies $\psi g\simeq f$ via $\Gamma\hat g$.
\end{proof}

\begin{corollary}
\label{cor:eps-prime}
Let $\rho\colon\mcm\to A$ be a binomial $1$-quasi-isomorphism from a colimit
of Hirsch extensions.  If the underlying dga of $A$ is $1$-formal, then there
is a dga map $\epsilon'\colon\mcm\to(H^\ast(A),0)$ which is a
$1$-quasi-isomorphism.
\end{corollary}

\begin{proof}
Walk $\rho$ along a zig-zag of dga $1$-quasi-isomorphisms from $A$ to
$(H^\ast(A),0)$: compose along forward arrows, and lift along backward arrows
by Lemma~\ref{lem:assoc-lift}.  At each step the map is a
$1$-quasi-isomorphism.
\end{proof}

\subsection{Proof of Theorem~\ref{thm:E}}
\label{subsec:proof-E}

\begin{definition}
\label{def:1formal-ii}
A binomial cup-one $R$-dga $A$ is \emph{$1$-formal} if its underlying dga is
joined to $(H^\ast(A),0)$ by a zig-zag of dga $1$-quasi-isomorphisms.
\end{definition}

By Corollary~\ref{cor:degenerate}, requiring the zig-zag to lie in
setting~\ref{ii} would force the cup products on $H^1$ to vanish (to be
diagonal, if $R=\F_2$).  For $R=\F_p$, Definition~\ref{def:1formal-ii} is a
$1$-truncated counterpart of the $p$-formality of El~Haouari \cite{El-H}: a
simply connected space $X$ is $p$-formal if its minimal tensor model over
$\F_p$ admits a dga quasi-isomorphism to $(H^\ast(X;\F_p),0)$
\cite[D\'ef.~1.4.1]{El-H}, and a dga is $p$-formal if it has the same
$\F_p$-homotopy type as its cohomology \cite[D\'ef.~2.3.1]{El-H}.  El~Haouari
characterizes $p$-formality of spaces by the Adams--Hilton model
\cite[Th\'eor\`eme~1.4.3]{El-H} and, following Halperin and Stasheff
\cite{Halperin-Stasheff}, constructs bigraded and filtered tensor models and
an obstruction theory for $p$-formality \cite[\S2]{El-H}; compare
Remark~\ref{rem:assoc-bigraded}.  His results on spaces assume simple
connectivity, which makes $1$-formality automatic, so they do not bear
directly on Theorem~\ref{thm:formal-ii}.
The next result establishes Theorem~\ref{thm:E} from the Introduction.

\begin{theorem}
\label{thm:formal-ii}
Let $A$ be a binomial cup-one $R$-dga, $R=\Z$ or $\F_p$, with $H^0(A)=R$ and
$H^1(A)$ finitely generated and free, and let $\mcn$, $\epsilon$ be the
associative formal model of $H^\ast(A)$.
\begin{enumerate}[label=\textup{(\arabic*)}, itemsep=2pt]
\item\label{Dii:1}
If $A$ is $1$-formal, then every model Massey product that is defined in $A$
and whose Massey cocycles have degree $2$ contains zero.
\item\label{Dii:2}
Conversely, if every model Massey product that is defined in $A$ and whose
Massey cocycles have degree $2$ contains zero, then for each $n\ge1$ there is
a dga morphism
$\phi_n\colon\mcn_n\to A$ inducing the identity on $H^1$ with
$\ker H^2(\phi_n)=\ker H^2(\epsilon_n)$.  If $R=\F_p$, or if $\mcn=\mcn_N$ for
some $N$, then $A$ is $1$-formal.
\end{enumerate}
\end{theorem}

\begin{proof}[Proof of \ref{Dii:1}]
Suppose the model Massey product $\la\mcm',\bs,\bar f\ra$ is defined in
$A$, and let $f\colon\mcm'\to A$ be a witness.  Let $\rho\colon\mcm_A\to A$ 
be the $1$-minimal model \cite[Thm.~9.8]{Porter-Suciu-agt}, and let $\epsilon'$ 
be the dga $1$-quasi-isomorphism $\mcm_A\to(H^\ast(A),0)$ of 
Corollary~\ref{cor:eps-prime}.  By property~\ref{L} there is a 
binomial $g\colon\mcm'\to\mcm_A$ with $\rho g\simeq f$.  In particular, 
$[\rho g(x)]=[f(x)]=\bar f(x)$ for the cocycle generators $x$ of $\mcm'$, 
so $\rho g$ lies over $\bar f$.

Define a binomial morphism $g'$ by induction on the stage, with $g'=g$ on
stage-$1$ generators.  For a generator $z'$ of stage $\ge2$, we want
$g'(z')\in\ker\epsilon'^1$ with $dg'(z')=g'(dz')$.  For stage $2$,
$g'(dz')=g(dz')=dg(z')$ is exact.  For stage $\ge3$, $dz'\in I'_{\ge2}$ is a sum
of products each containing a generator $z''$ of stage $\ge2$, necessarily of
lower stage than $z'$; so $g'(dz')$ lies in the ideal generated by elements of
$\ker\epsilon'^1$.  Hence $\epsilon'g'(dz')=0$, and $g'(dz')$, a cocycle, is
exact because $H^2(\epsilon')$ is injective.  In either case choose a
primitive and adjust it by an element of $Z^1(\mcm_A)$, on which
$\epsilon'^1$ is bijective, so that it lies in $\ker\epsilon'^1$.  The
binomial extension and the chain property are automatic by
\cite[Lems.~6.2 and 6.3]{Porter-Suciu-agt}.

Since $g'=g$ on $\mcm'_1$, which by condition~\ref{mc:1} of
Definition~\ref{def:model-colimit} contains all the cocycle generators of
$\mcm'$, the morphism $\rho g'$ lies over $\bar f$.  Each
$mc(s_i)$ is a sum of products each containing a strictly upper-triangular
entry, which lies in $R\bbX'_{\ge2}$; so $\epsilon'g'(mc(s_i))=0$, whence
$[g'(mc(s_i))]=0$ and $[\rho g'(mc(s_i))]=0$ for all $i$.
\end{proof}

\begin{proof}[Proof of \ref{Dii:2}, stage by stage]
Identify $V_1=H^1(A)$.  Call a dga morphism $\phi\colon\mcn_n\to A$
\emph{good} if it induces the identity on $H^1$ and satisfies
$\ker H^2(\phi)=K_n$.  If $\phi$ is good, so is its restriction to
$\mcn_{n-1}$, whose kernel is $H^2(i)^{-1}(K_n)=K_{n-1}$.

For $n=1$, any choice of cocycle representatives is good, by
Proposition~\ref{prop:formal-assoc}\ref{fa:b}.  Let $\phi_n$ be good.  Since
$[dv]\in K_n$ for $v\in V_{n+1}$, $\phi_n$ extends to some
$\phi'\colon\mcn_{n+1}\to A$.  Let $(\xi_j)$ be a weight-homogeneous basis of
$K_{n+1}$, realized as $[mc(s_j)]$ by
Proposition~\ref{prop:formal-assoc}\ref{fa:f}.  By
Lemma~\ref{lem:binom}\ref{bn:4}, $\la\wdt\mcn_{n+1},\bs,\bar f\ra$, with $\bar f$
induced by the binomial extension of $\phi'$, is a model Massey product defined
in $A$; by hypothesis it contains zero.  Hence there is a dga morphism
$\psi\colon\mcn_{n+1}\to A$ inducing the identity on $H^1$ with
$H^2(\psi)\xi_j=0$ for all $j$, so $K_{n+1}\subseteq\ker H^2(\psi)$.
Conversely, if $\xi=\xi_2+\xi_{\ge3}\in\ker H^2(\psi)$ with $\xi_2$ of weight
$2$, then $H^2(\psi)\xi_2=0$, so $\xi_2=0$ by the injectivity in
Proposition~\ref{prop:formal-assoc}\ref{fa:b}.  Thus $\psi$ is good; put
$\phi_{n+1}=\psi$.  (It need not extend $\phi_n$.)
\end{proof}

\begin{proof}[Proof of \ref{Dii:2}, the colimit]
If $\mcn=\mcn_N$, then $\phi_N$ and $\epsilon_N$ are $1$-quasi-isomorphisms and
form a roof.  Let $R=\F_p$.  Call two maps $\mcn_n\to A$ \emph{elementarily
homotopic} if they are joined by a homotopy, let $\sim$ be the equivalence
relation this generates, and let $\mcg_n$ be the set of $\sim$-classes of good
maps.  Restriction induces maps $\mcg_{n+1}\to\mcg_n$, and each $\mcg_n$ is
nonempty by the first part of the proof.

\emph{Homotopy extension.}  If $F\colon\mcn_{k+1}\to A$ and
$\Phi\colon\mcn_k\to A\ot\Delta$ satisfy $\ev_0\Phi=F|_{\mcn_k}$, then $\Phi$
extends to $\bar\Phi$ with $\ev_0\bar\Phi=F$.  Indeed, for $v\in V_{k+1}$
choose $b$ with $\ev_0b=F(v)$; then $\Phi(dv)-db$ is a cocycle in the acyclic
$\ker\ev_0$, so it equals $dc$ there, and we put $\bar\Phi(v)=b+c$.  The same
holds with $\ev_1$ in place of $\ev_0$.

\emph{Finiteness.}  Two maps $T(V_1)\to A$ inducing the same map on $H^1$ are
elementarily homotopic, by the formula of \cite[Lem.~7.12]{Porter-Suciu-agt}.
Given $\phi$ on $\mcn_k$, every class over $[\phi]$ contains an extension of
$\phi$, by homotopy extension.  Two extensions $F,F'$ with $[F(v)-F'(v)]=0$ in
$H^1(A)$ for all basis elements $v$ of $V_{k+1}$ are elementarily homotopic
via $\phi\ot1$ on $\mcn_k$ and $F(v)t_0+F'(v)t_1-c_vu$ on $V_{k+1}$, where
$dc_v=F(v)-F'(v)$.  Hence each fiber of $\mcg_{k+1}\to\mcg_k$ has at most
$\abs{H^1(A)}^{\rank V_{k+1}}$ elements, and every $\mcg_n$ is finite.

By K\H{o}nig's lemma there are classes $c_n\in\mcg_n$ with $c_{n+1}\mapsto c_n$.
Choose $\phi_1\in c_1$.  Given $\phi_n\in c_n$, pick $F\in c_{n+1}$.  Then
$F|_{\mcn_n}\sim\phi_n$ through a chain of elementary homotopies, and applying
homotopy extension along the chain yields $\phi_{n+1}\sim F$ with
$\phi_{n+1}|_{\mcn_n}=\phi_n$; it is good, since goodness depends only on
cohomology.  The union $\phi\colon\mcn\to A$ has $H^1(\phi)$ bijective and
$H^2(\phi)$ injective, so
$A\xleftarrow{\,\phi}\mcn\xrightarrow{\epsilon}(H^\ast(A),0)$ is a roof of dga
$1$-quasi-isomorphisms.
\end{proof}

\begin{remark}
\label{rem:Z-colimit}
Over $\Z$ the sets $\mcg_n$ are infinite and K\H{o}nig's lemma is unavailable;
nor does the argument of Lemma~\ref{lem:colimit-i} apply, since it rests on
the exponential map of a unipotent group over a field of characteristic zero.
Whether compatible good maps exist over $\Z$ whenever they exist on each stage
is open.
\end{remark}

\section{Model Massey products over \texorpdfstring{$\Q$}{Q} that detect
non-\texorpdfstring{$1$}{1}-formality}
\label{sec:non1fQ}

In this section we give a cdga $E$ over $\Q$, generated in degree one, whose
non-$1$-formality is detected by a model Massey product formed from two triple
products that share an entry, although each of the two corresponding usual
triple products contains zero.  It illustrates Theorem~\ref{thm:D}; a simply
connected counterpart, detecting nonformality, is in
\cite[\S8]{Porter-Suciu-sc}.  The section ends with the Iwasawa manifold, on
which no usual Massey product $\la u_1,\dots,u_n\ra$ with all $u_i\in H^1$ is
an obstruction (Example~\ref{ex:iwasawa}).

Let $E=\Lambda(x_1,x_2,x_3,y_1,z_1,z_2)$ be the free cdga over $\Q$ on six
generators of degree~$1$, with differential
\begin{equation}
\label{eq:xyz-equations}
dx_1=dx_2=dx_3=0,\qquad dy_1=x_1x_2,\qquad dz_1=x_1y_1+x_1x_3,\qquad
dz_2=y_1x_2 .
\end{equation}
Since $E^0=\Q$ and $d$ is injective on the span of $y_1,z_1,z_2$, the group
$H^1(E)=Z^1(E)$ is spanned by $x_1,x_2,x_3$, and $d(E^1)$ is spanned by
$x_1x_2$, $x_1y_1+x_1x_3$ and $y_1x_2$.  Hence the classes $[x_1x_3]$ and
$[x_2x_3]$ are linearly independent in $H^2(E)$, while
\begin{equation}
\label{eq:E-relations}
[x_1x_2]=0,\qquad [x_1y_1]=-[x_1x_3],\qquad [y_1x_2]=0 .
\end{equation}

Let $\mcm$ be the colimit of Hirsch extensions over $\Q$ with generators
$a_1,a_2$ of stage~$1$ and $a_{12}$ of stage~$2$, all of degree~$1$, and
differentials $da_1=da_2=0$ and $da_{12}=a_1a_2$.  Let $s_1$ and $s_2$ be the
defining systems
\begin{equation}
\label{ds:non1f}
s_1 =
\begin{array}{c c c }
a_1 & 0 & \\
    & a_1 & a_{12}\\
    &     & a_2
\end{array}
\qquad\text{and}\qquad
s_2 =
\begin{array}{c c c }
a_1 & a_{12} & \\
    & a_2    & 0\\
    &        & a_2
\end{array}
\end{equation}
with Massey cocycles $mc(s_1)=a_1a_{12}$ and $mc(s_2)=a_{12}a_2$.  Set
$\bs=\{s_1,s_2\}$, and let $\ov{f}$ be given on the cocycle generators of
$\mcm$ by $a_i\mapsto[x_i]$ for $i=1,2$.

Since $\mcm$ has two stages and its
second-stage generator has nonzero differential, it is a model colimit of
Hirsch extensions; and the strictly upper-triangular entries of $s_1$ and
$s_2$ are $0$ and $a_{12}$, which lie in $I_{\ge2}$.  Thus
$\la\mcm,\bs,\ov{f}\ra$ is a model Massey product, with $\mcm$ generated in
degree one and Massey cocycles of degree~$2$.

\begin{proposition}
\label{prop:non1formalQ}
The usual Massey products $\la[x_1],[x_1],[x_2]\ra$ and
$\la[x_1],[x_2],[x_2]\ra$ in $H^\ast(E)$ contain zero, and so does each of
the generalized Massey products $\la\mcm,\{s_1\},\ov{f}\ra$ and
$\la\mcm,\{s_2\},\ov{f}\ra$; but the model Massey product
$\la\mcm,\bs,\ov{f}\ra$ does not contain zero.  Hence, by
Lemma~\ref{lem:obs-q}, $E$ is not $1$-formal.
\end{proposition}

\begin{proof}
The defining system for $\la[x_1],[x_1],[x_2]\ra$ with $a_{1,2}=0$ and
$a_{2,3}=y_1+x_3$ has Massey cocycle $x_1(y_1+x_3)=dz_1$, and the one for
$\la[x_1],[x_2],[x_2]\ra$ with $a_{1,2}=y_1$ and $a_{2,3}=0$ has Massey
cocycle $y_1x_2=dz_2$; so both usual triple products contain zero.

Since $H^1(E)=Z^1(E)$, a morphism $f\colon\mcm\to E$ lies over $\ov{f}$ if
and only if $f(a_i)=x_i$ for $i=1,2$ and $f(a_{12})$ is a primitive of
$x_1x_2$, that is,
\[
f(a_{12})=y_1+\alpha_1x_1+\alpha_2x_2+\alpha_3x_3
\qquad (\alpha_1,\alpha_2,\alpha_3\in\Q).
\]
Then
\[
f(mc(s_1))=x_1y_1+\alpha_2x_1x_2+\alpha_3x_1x_3
\quad\text{and}\quad
f(mc(s_2))=y_1x_2+\alpha_1x_1x_2+\alpha_3x_3x_2 ,
\]
so by \eqref{eq:E-relations}
\[
\la\mcm,\bs,\ov{f}\ra=\bigl\{\bigl((\alpha_3-1)[x_1x_3],\
\alpha_3[x_3x_2]\bigr) : \alpha_3\in\Q\bigr\}.
\]
The first coordinate vanishes for $\alpha_3=1$ and the second for
$\alpha_3=0$, so each of $\la\mcm,\{s_1\},\ov{f}\ra$ and
$\la\mcm,\{s_2\},\ov{f}\ra$ contains zero; since $[x_1x_3]$ and $[x_3x_2]$ are
nonzero, the two coordinates never vanish together.  The last assertion
follows from Lemma~\ref{lem:obs-q}, as $\la\mcm,\bs,\ov{f}\ra$ is a model
Massey product with $\mcm$ generated in degree one and Massey cocycles of
degree~$2$.
\end{proof}

\begin{remark}
\label{rem:non1fQ-fourfold}
As for the simply connected example of
\cite[\S8]{Porter-Suciu-sc}, the coupling is also visible to
a usual Massey product of higher order: $\la[x_1],[x_1],[x_2],[x_2]\ra$ is
not defined in $E$.  A defining system for it has $a_{1,1}=a_{2,2}=x_1$,
$a_{3,3}=a_{4,4}=x_2$, $a_{1,2}=\sum_i\beta_ix_i$, $a_{3,4}=\sum_i\delta_ix_i$,
and $a_{2,3}=y_1+\sum_i\gamma_ix_i$, and by \eqref{eq:E-relations} the classes
of $x_1a_{2,3}+a_{1,2}x_2$ and $x_1a_{3,4}+a_{2,3}x_2$ are
$(\gamma_3-1)[x_1x_3]+\beta_3[x_3x_2]$ and $\delta_3[x_1x_3]+\gamma_3[x_3x_2]$,
which cannot vanish together.  Since $[x_1]^2=[x_1][x_2]=[x_2]^2=0$, this
product, viewed as a model Massey product with $\mcm$ generated in degree one
(\S\ref{subsec:obs-q}), is admissible; so Lemma~\ref{lem:obs-q}\ref{obs:1}
gives a second proof that $E$ is not $1$-formal.  What
the model Massey product adds is that the obstruction appears as a value set
that misses zero, the form in which it is complete by Theorem~\ref{thm:D}.
\end{remark}

\begin{example}
\label{ex:iwasawa}
In this example no usual Massey product $\la u_1,\dots,u_n\ra$ with all
$u_i\in H^1$ is an obstruction.  Let $A$ be the minimal model over $\Q$ of the Iwasawa manifold,
that is, the cdga $\bwedge(x_1,\dots,x_4,y,y')$ of
Example~\ref{ex:iwasawa-matric}.

Let $n\ge3$, and let $u_1,\dots,u_n\in H^1(A)$ satisfy $u_iu_{i+1}=0$ for
$1\le i<n$.  As $A^0=\Q$, each $u_i$ has a unique representative
$a_i\in Z^1(A)$, and $a_ia_{i+1}\in d(A^1)$.  As shown in
Example~\ref{ex:iwasawa-matric}, a product of two elements of degree $1$ that
lies in $d(A^1)$ is zero.  So $a_ia_{i+1}=0$, and the system with diagonal
entries $a_1,\dots,a_n$ and zeros above the diagonal is a defining system, with
Massey cocycle zero.  Thus every admissible product $\la u_1,\dots,u_n\ra$ is
defined and contains zero, and Lemma~\ref{lem:obs-q} yields nothing when applied
to these products.  Over $\R$ this is due to
Milivojevi\'{c}~\cite[Cor.~2.2]{Milivojevic}.

Now take $\mcm=A$, which is a model colimit of Hirsch extensions.  Let $s$ be
the model defining system~\eqref{ds:iwasawa}, with $mc(s)=x_1y-x_4y'$, and let
$\ov{f}$ be given by $x_i\mapsto[x_i]$.  The morphisms $f\colon\mcm\to A$ lying
over $\ov{f}$ are given by $f(x_i)=x_i$, $f(y)=y+\alpha$, and $f(y')=y'+\beta$,
with $\alpha,\beta\in Z^1(A)$ arbitrary, so
\[
\la\mcm,\{s\},\ov{f}\ra=\bigl\{[x_1y-x_4y'+x_1\alpha-x_4\beta] :
\alpha,\beta\in Z^1(A)\bigr\} .
\]
As $d(A^1)$ is contained in the subalgebra generated by $x_1,\dots,x_4$, none of
these classes is zero.  Hence $A$ is not $1$-formal, by Lemma~\ref{lem:obs-q};
and in Theorem~\ref{thm:D} the model Massey products cannot be replaced by
usual Massey products $\la u_1,\dots,u_n\ra$ with all $u_i\in H^1$, of
whatever length.

Over $\Q(\ii)$, the cocycle $\varphi_1\varphi_3$ of
Example~\ref{ex:iwasawa-matric}, with real part $mc(s)$, represents a class in
the usual Massey product $\la[\varphi_1],[\varphi_1],[\varphi_2]\ra$, which does
not contain zero \cite[\S2]{Milivojevic}.  So the matrices in $s$ do over $\Q$
what the extension of scalars does in \cite{Milivojevic}.  The class $[x_1y-x_4y']$ is also the one
detected by a determinant Massey product in
\cite[Exs.~2.5 and~2.11]{Flynn}, and $s$ is, up to a change of basis, the
defining system attached to that product in \cite[Prop.~4.9]{Flynn}.
\end{example}


\begin{thebibliography}{12}
\newcommand{\doi}[1]
{\texttt{\href{http://dx.doi.org/#1}{doi:#1}}}
\renewcommand{\MR}[1]
{\href{http://www.ams.org/mathscinet-getitem?mr=#1}{MR#1}}

\bibitem{Artal-Guerville-ViuSos}
E.~Artal Bartolo, B.~Guerville-Ball\'{e}, and J.~Viu-Sos,
\emph{Fundamental groups of real arrangements and torsion in the lower
central series quotients},
Exp. Math. \textbf{29} (2020), no.~1, 28--35.

\bibitem{Babenko-Taimanov}
I.K.~Babenko and I.A.~Ta\u{\i}manov,
\emph{Massey products in symplectic manifolds},
Sb. Math. \textbf{191} (2000), no.~8, 1107--1146.

\bibitem{Cartan}
H.~Cartan,
\emph{S\'{e}minaire Henri Cartan, 7e ann\'{e}e: 1954/55.
Alg\`{e}bres d'Eilenberg--MacLane et homotopie},
Secr\'{e}tariat math\'{e}matique, Paris, 1956.

\bibitem{Dwyer-1975}
W.G.~Dwyer,
\emph{Homology, Massey products and maps between groups},
J. Pure Appl. Algebra \textbf{6} (1975), 177--190.

\bibitem{Eisenbud}
D.~Eisenbud,
\emph{Homological algebra on a complete intersection, with an 
application to group representations}, 
Trans. Amer. Math. Soc. \textbf{260} (1980), no.~1, 35--64.

\bibitem{Ekedahl-2002} 
T.~Ekedahl,
{\em On minimal models in integral homotopy theory}, 
Homology Homotopy Appl. \textbf{4} (2002), no.~2, part 1, 191--218.

\bibitem{El-H}
M.~El~Haouari,
{\em $p$-Formalit\'{e} des espaces},
J. Pure Appl. Algebra \textbf{78} (1992), no.~1, 27--47.

\bibitem{Felix-I}
Y.~F\'elix, S.~Halperin, and J.-C.~Thomas,
{\emph{Rational homotopy theory}},
Graduate Texts in Mathematics, vol. 205,
Springer-Verlag, New York, 2001.

\bibitem{Felix-II}
Y.~F\'elix, S.~Halperin, and J.-C.~Thomas,
{\emph{Rational homotopy theory. II}},
World Scientific Publishing Co. Pte. Ltd.,
Hackensack, NJ, 2015.

\bibitem{Fenn-Sjerve-1987}
R.~Fenn and D.~Sjerve,
\emph{Massey products and lower central series of free groups},
Canad. J. Math. \textbf{39} (1987), no.~2, 322--337.

\bibitem{Flynn}
O.~Flynn-Connolly, J.M.~Moreno-Fern\'{a}ndez, and F.~Muro,
{\emph{Determinant Massey products}},
preprint \arxi{2611.25690v1}.

\bibitem{Gadish}
N.~Gadish,
\emph{Letter-braiding: bridging combinatorial group theory and topology},
preprint \arxiv{2308.13635v4}.

\bibitem{Gugenheim-May}
V.K.A.M.~Gugenheim and J.P.~May,
\emph{On the theory and applications of differential torsion products},
Mem. Amer. Math. Soc., no.~142, Amer. Math. Soc., Providence, RI, 1974.

\bibitem{Halperin-Stasheff}
S.~Halperin and J.~Stasheff,
{\em Obstructions to homotopy equivalences},
Adv. in Math. \textbf{32} (1979), 233--279.

\bibitem{Horel-crelle24}
G.~Horel,
\emph{Binomial rings and homotopy theory},
J. Reine Angew. Math. \textbf{813} (2024), 283--305.

\bibitem{Horel-ahl25}
G.~Horel,
\emph{$E_2$-formality via obstruction theory},
Ann. H. Lebesgue \textbf{8} (2025), 699--720.

\bibitem{May-1966}
J.P.~May,
\emph{The cohomology of augmented algebras and generalized 
Massey products for DGA-algebras},
Trans. Amer. Math. Soc. \textbf{122} (1966), 334--340.

\bibitem{May-1969}
J.P.~May,
\emph{Matric Massey products},
J. Algebra \textbf{12} (1969), 533--568.

\bibitem{Milivojevic}
A.~Milivojevi\'{c},
\emph{On the behavior of Massey products under field extension},
J. Pure Appl. Algebra \textbf{228} (2024), no.~7, Paper No.~107645, 11~pp.

\bibitem{Porter}
R.~Porter,
\emph{Milnor's $\overline{\mu}$-invariants and Massey products},
Trans. Amer. Math. Soc. \textbf{257} (1980), no.~1, 39--71.

\bibitem{Porter-Suciu-ejm}
R.D.~Porter and A.I.~Suciu, 
{\em Homology, lower central series, and hyperplane arrangements},
Eur. J. Math. \textbf{6} (2020), no.~3, 1039--1072.

\bibitem{Porter-Suciu-topappl}
R.D.~Porter and A.I.~Suciu,
{\em Differential graded algebras, Steenrod cup-one 
products, binomial operations, and Massey products}, 
Topology Appl. \textbf{313} (2022),  Paper No.~107987, 37~pp. 

\bibitem{Porter-Suciu-agt}
R.D.~Porter and A.I.~Suciu, 
{\em Cup-one algebras and $1$-minimal models}, 
Algebr. Geom. Topol. \textbf{26} (2026), no.~1, 65--134.

\bibitem{Porter-Suciu-2026}
R.D.~Porter and A.I.~Suciu, 
{\em Groups associated to $1$-minimal models for binomial
$\cup_1$-algebras}, preprint \arxi{2606.29398v1}.

\bibitem{Porter-Suciu-sc}
R.D.~Porter and A.I.~Suciu,
\emph{Model Massey products and formality of simply connected cdgas},
preprint.

\bibitem{Porter-Suciu-gmp}
R.D.~Porter and A.I.~Suciu,
\emph{Generalized Massey products and nilpotent quotients},
preprint.

\bibitem{Rybnikov}
G.~Rybnikov,
\emph{On the fundamental group of the complement of a complex hyperplane
arrangement},
Funct. Anal. Appl. \textbf{45} (2011), no.~2, 137--148;
\arxiv{math.AG/9805056v2}.

\bibitem{Salvatore}
P.~Salvatore,
\emph{Non-formality of planar configuration spaces in characteristic $2$},
Int. Math. Res. Not. IMRN \textbf{2020}, no.~10, 3100--3129.

\bibitem{Shamash}
J.~Shamash,
\emph{The Poincar\'e series of a local ring},
J. Algebra \textbf{12} (1969), no.~4, 453--470.

\bibitem{Suciu-Wang-2019}
 A.I.~Suciu and H.~Wang,
{\emph{Formality properties of finitely generated groups 
and Lie algebras}},
Forum Mathematicum \textbf{31} (2019), no. 4, 867--905.
 
\bibitem{Sullivan}
D.~Sullivan,
{\emph{Infinitesimal computations in topology}}, Inst. Hautes \'Etudes Sci.
Publ. Math. (1977), no.~47, 269--331. 

\bibitem{Turaev}
V.G.~Turaev,
\emph{The Milnor invariants and Massey products},
Zap. Nauchn. Sem. Leningrad. Otdel. Mat. Inst. Steklov. (LOMI) \textbf{66}
(1976), 189--203; English transl., J. Soviet Math. \textbf{12} (1979), 128--137.

\bibitem{Massey}
H.~Uehara and W.S.~Massey,
{\emph{The Jacobi identity for Whitehead products}},
in: {\em Algebraic geometry and topology. A symposium
in honor of S. Lefschetz}, pp.~361--377, 
Princeton University Press, Princeton, NJ, 1957.

\end{thebibliography}
\end{document}